\documentclass[11pt,a4paper]{article}

\usepackage[T1]{fontenc}
\usepackage[utf8]{inputenc}
\usepackage{lmodern}

\input{glyphtounicode}
\usepackage{amsmath,amssymb,amsthm,mathtools}
\usepackage[a4paper,margin=23.5mm]{geometry}
\usepackage{enumitem,needspace,etoolbox,tikz,xurl,placeins}
\usetikzlibrary{arrows.meta,calc,angles,quotes}

\definecolor{Qink}{HTML}{172938}
\definecolor{Qrule}{HTML}{4E6170}
\definecolor{Qone}{HTML}{006A74}
\definecolor{Qtwo}{HTML}{A84618}
\definecolor{Qfog}{HTML}{D1DDE4}
\usepackage[expansion=false]{microtype}
\usepackage[hidelinks,unicode,hyperfootnotes=false,bookmarksnumbered]{hyperref}

\hypersetup{
  pdftitle={Isoperimetry and Uniformization of Triangulated Cone Surfaces},
  pdfauthor={},
  pdflang={en},
  pdfkeywords={cone surfaces, isoperimetric inequalities, spherical triangles, uniformization, conformal type}}

\allowdisplaybreaks[1]
\setlist[enumerate]{label=\textup{(\roman*)},leftmargin=2.6em,itemsep=0.2em,topsep=0.3em}
\theoremstyle{plain}
\newtheorem{theorem}{Theorem}[section]
\newtheorem{lemma}[theorem]{Lemma}
\newtheorem{proposition}[theorem]{Proposition}
\newtheorem*{conjecture}{Interpolation conjecture}

\theoremstyle{definition}
\newtheorem{example}[theorem]{Example}
\theoremstyle{remark}
\newtheorem*{remark}{Remark}

\numberwithin{equation}{section}
\BeforeBeginEnvironment{conjecture}{\Needspace{7\baselineskip}}
\BeforeBeginEnvironment{areaquestion}{\Needspace{5\baselineskip}}
\BeforeBeginEnvironment{question}{\Needspace{6\baselineskip}}
\BeforeBeginEnvironment{theorem}{\Needspace{11\baselineskip}}
\BeforeBeginEnvironment{lemma}{\Needspace{7\baselineskip}}
\BeforeBeginEnvironment{proposition}{\Needspace{8\baselineskip}}
\BeforeBeginEnvironment{example}{\Needspace{7\baselineskip}}
\BeforeBeginEnvironment{proof}{\Needspace{3\baselineskip}}

\newcommand{\D}{\mathbb D}
\newcommand{\C}{\mathbb C}
\newcommand{\eps}{\varepsilon}
\newcommand{\Rs}{R_*}
\newcommand{\dd}{\mathrm{d}}
\DeclareMathOperator{\Area}{area}
\DeclareMathOperator{\len}{length}
\DeclareMathOperator{\Lip}{Lip}

\newcommand{\Sph}{\mathbb S^2}

\newcommand{\dist}{\operatorname{dist}}
\newcommand{\en}{\mathcal E}
\newcommand{\paperdoi}[1]{\href{https://doi.org/#1}{DOI: \nolinkurl{#1}}}

\makeatletter
\renewcommand{\@maketitle}{%
  \newpage\null\vskip 1.4em%
  \begin{center}%
    {\Large\bfseries\@title\par}%
    \ifx\@author\@empty\else
      \vskip 1.5em%
      {\normalsize\lineskip .5em\begin{tabular}[t]{c}\@author\end{tabular}\par}%
    \fi
  \end{center}%
  \par\vskip .7em}

\makeatother

\title{Isoperimetry and Uniformization of\\
Triangulated Cone Surfaces}

\author{ Jia Jie Zheng$^1$\\[0.6em]
\small $^1$School of Science, Zhejiang Sci-Tech University, Hangzhou 310018, China\\
[0.3em]
\footnotesize E-mail: 
\href{mailto:17770269983@163.com}{17770269983@163.com}.}
\date{}

\begin{document}

\maketitle
\setlength{\abovedisplayskip}{8pt plus 2pt minus 3pt}
\setlength{\belowdisplayskip}{8pt plus 2pt minus 3pt}
\setlength{\abovedisplayshortskip}{3pt plus 2pt}
\setlength{\belowdisplayshortskip}{5pt plus 2pt minus 1pt}

\begin{abstract}
We resolve the Bonk--Eremenko interpolation problem for spherical cone
surfaces and for individual triangles. Let $1<q\le3$ and
$b(q)=\arccos(\cot(\pi q/6)/\sqrt3)$. A complete simply connected
noncompact surface with a locally finite spherical triangulation, total
vertex angles at least $2\pi q$ and tile circumradii at most $b(q)-\eps$,
$\eps>0$, is conformally equivalent to the disk. The threshold is sharp for each $q$ and requires no uniform lower
bound on the individual angles. For $q<3$, a single change of side
lengths attains the optimal ratio $1/q$ of Euclidean to spherical
angles over all triangles of circumradius at most $b(q)$.
Throughout $1<q\le3$, the conformal uniformization from the hyperbolic
disk has Lipschitz constant at most $C\eps^{-p}$ with absolute $C,p$.
The best uniform constant in $A\le I L$ has order $\eps^{-1}$.
Even arbitrarily small tile areas and total angles at least $6\pi$
are compatible with parabolic type.
Two triangulations of one surface show that the angle and perimeter
conditions in Oh's positive curvature criterion are separately necessary.
\end{abstract}


\section{Introduction}\label{sec:intro}

Bonk and Eremenko proposed interpolating their angle distortion
estimates for spherical triangles to obtain a criterion for the conformal
type of triangulated surfaces \cite[Remark~1]{BE}. We resolve both
the triangle and the surface problems. For $1<q<3$, the same equilateral
triangles determine the sharp circumradius threshold for the surface
and the optimal angle ratio for a prescribed radius bound. We also obtain a
polynomial bound for the Lipschitz constant of the uniformization,
with one exponent for the entire parameter range.

Let $S$ be a complete, simply connected, noncompact cone surface without
boundary, with a locally finite triangulation $\mathcal T$ by closed
triangles. Two distinct triangles are disjoint or meet in a common side
or a set of common vertices. Distinct edges may have the same endpoints.
Each tile is isometric to a triangle on the unit sphere bounded by short
great-circle arcs, with all angles in $(0,\pi)$. We use the intrinsic
metric obtained by gluing along sides of equal length and the associated
conformal structure \cite[pp.~555--558]{BE}, \cite{Huber,Troyanov}.
In the Euclidean case the tiles are Euclidean triangles and we drop the
completeness assumption.

Write $V(\mathcal T)$ for the vertex set, $\Theta_v$ for the total angle
at $v$, and $|T|$ and $R(T)$ for the area and circumradius of a tile $T$.
Set
\begin{equation}\label{eq:b}
 b(q)=\arccos\!\left(\frac{\cot(\pi q/6)}{\sqrt3}\right),\qquad 1<q\le3 .
\end{equation}
For $1<q<3$, the equilateral spherical triangle with angles $\pi q/3$
has circumradius $b(q)$. Its area $\pi(q-1)$ is exactly half the angle
excess at a vertex of total angle $2\pi q$.

In their work on the spherical Bloch constant, Bonk and Eremenko
\cite[Theorem~1.4]{BE} proved that $S$ admits a quasiconformal
homeomorphism onto the disk with Lipschitz inverse if $\Theta_v\ge4\pi$
at every vertex and $\sup_T R(T)<b(2)=\arctan\sqrt8$. The same conclusion
holds if the two bounds are replaced by $6\pi$ and $b(3)=\pi/2$,
respectively. Oh \cite[(1.8)]{Oh}
formulated the corresponding conjecture on conformal type.

\begin{conjecture}[Bonk--Eremenko]
Suppose the tiles of $S$ are spherical. If for some $1<q\le3$ and
$\eps>0$ we have
\begin{equation}\label{eq:hyp}
 \Theta_v\ge 2\pi q\quad(v\in V(\mathcal T)),\qquad
 R(T)\le b(q)-\eps\quad(T\in\mathcal T),
\end{equation}
then $S$ is of hyperbolic type, that is, conformally equivalent to the
unit disk $\D$.
\end{conjecture}

Oh \cite[Theorem~1.5 and Corollary~1.9]{Oh} proved this conjecture
under a uniform positive lower bound on the individual triangle angles.
The following theorem removes this restriction and gives a bound
depending only on the radius gap $\eps$.

A disk $D\subset S$ will mean a relatively compact Jordan domain with
rectifiable boundary. Its area, perimeter and inradius in the original
metric are denoted by
\[
 A=A(D)=\Area(D),\qquad L=L(D)=\len(\partial D),
 \qquad r=r(D)=\max_{x\in\overline D}d_S(x,\partial D).
\]
We equip $\D$ with the hyperbolic metric $2|\dd z|/(1-|z|^2)$.

\begin{theorem}[Spherical interpolation and isoperimetry]\label{thm:BE}
Suppose that the tiles are spherical and that \eqref{eq:hyp} holds
for some $1<q\le3$ and $\eps>0$. There is a conformal homeomorphism
$g:\D\to S$. Every conformal embedding of $\D$ into $S$ has Lipschitz
constant bounded in terms of $\eps$ alone. There are absolute constants
$c,C>0$ such that, with $\alpha=c\eps$ and $\beta=C/\eps$, every
rectifiable Jordan disk satisfies
\begin{equation}\label{eq:main}
 L\ge\alpha A+\frac{2\pi}{\beta}(1-e^{-\beta r}),
 \qquad L^2\ge 4\pi A-A^2 .
\end{equation}
\end{theorem}

In particular, $g^{-1}$ has the properties required in
\cite[Theorem~1.4]{BE} with dilatation one. Bonk and Eremenko
\cite[Remark~2]{BE} also asked whether $A\le CL$ holds in the original
metric in the spherical cases $q=2,3$ and in the Euclidean setting of
Theorem~\ref{thm:flat} below. For those cases the linear inequality
follows by combining \cite{BE,BEH}, as explained in Section~\ref{sec:parallels}. Estimate \eqref{eq:main} covers the full
spherical range $1<q\le3$, includes a positive inradius term and gives
the coefficient $c\eps$ of the area uniformly in $q$.

For a spherical triangle $T$ with sides $\ell_i$ and angles $\theta_i$,
write $\widehat\alpha_i$ for the corresponding angles of the Euclidean
triangle with sides $F(\ell_i)$. We consider strictly increasing
subadditive functions $F:[0,\pi]\to[0,\infty)$ with $F(0)=0$ that
give nondegenerate Euclidean triangles for the indicated class of $T$.
Bonk and Eremenko \cite[Theorems~1.5 and~1.6]{BE} obtained angle ratios
strictly above $1/2$ and $1/3$ for radius bounds strictly below $b(2)$
and $b(3)$, respectively. We determine the optimum at every fixed
radius bound.

\begin{theorem}[Optimal angle ratio and Euclidean comparison]\label{mob:main}
For each $0<R_0<\pi/2$ we have
\begin{equation}\label{mob:opt}
 \max_F\ \inf_{R(T)\le R_0}\ \min_{1\le i\le3}
 \frac{\widehat\alpha_i}{\theta_i}
 =\frac1{q_0},\qquad
 q_0=\frac6\pi\arctan\frac1{\sqrt3\cos R_0}.
\end{equation}
The transformation in \eqref{mob:cut} with $q=q_0$ and $\gamma=10^{-4}$
attains the maximum and satisfies $0<F'(0+)<\infty$. For this $F$,
equality at one vertex holds precisely for the equilateral triangle of
circumradius $R_0$.

If $S$ satisfies \eqref{eq:hyp}, put $R_0=b(q)-\eps$ and
$\mu=\pi/2-R_0$. The transformed tiles form a Euclidean cone surface
$S_0$ with total angles at least $2\pi q/q_0$. There is a homeomorphism
$\Phi:S\to S_0$ with
\begin{equation}\label{mob:best}
 \max\{\Lip(\Phi),\Lip(\Phi^{-1}),K(\Phi)\}\le C\mu^{-2},
\end{equation}
where $K(\Phi)$ is the essential supremum of the ratio of the two
singular values of the differential in the face metrics.
\end{theorem}

In the surface case $b(q_0)=R_0<b(q)$, so $1/q_0-1/q$ is the
largest possible uniform gain over $1/q$. The estimate \eqref{mob:best}
involves the distance $\mu$ to the hemispherical threshold. The two
radius gaps satisfy
\begin{equation}\label{lipmu}
 \mu=\frac{\pi}{2}-b(q)+\eps,\qquad
 \frac{\pi}{6\sqrt3}(3-q)\le\mu-\eps\le\frac{\pi}{4}(3-q).
\end{equation}
The polynomial bound below is uniform even when $\mu\to0$ and
$\mu/\eps\to\infty$.

To study the optimal constants near the threshold, let $\mathcal S_\eps$
consist of the spherical surfaces satisfying \eqref{eq:hyp} for some
$1<q\le3$. Define
\begin{equation}\label{opt}
 I(\eps)=\sup_{S\in\mathcal S_\eps}\sup_{D\subset S}\frac{A(D)}{L(D)},\qquad
 B(\eps)=\sup_{S\in\mathcal S_\eps}\Lip(g_S),
\end{equation}
where $g_S:\D\to S$ is a conformal homeomorphism. Restricting the
suprema to surfaces satisfying \eqref{eq:hyp} with $q=3$ gives
$I_3(\eps)$ and $B_3(\eps)$. Since disk automorphisms are hyperbolic
isometries, $\Lip(g_S)$ is independent of the choice of $g_S$. For
every holomorphic map $f:\D\to S$, Schwarz--Pick \cite{BM} applied
to $g_S^{-1}\circ f$ gives $\Lip(f)\le\Lip(g_S)$.

\begin{theorem}[Sharp isoperimetric order and uniform polynomial bound]\label{rate}
There are absolute constants $c,C,p>0$ such that for $0<\eps<\pi/2$
\begin{equation}\label{lipn}
 B_3(\eps)\le B(\eps)\le C\eps^{-p}.
\end{equation}
For all sufficiently small $\eps>0$ we also have
\begin{align}
 c\eps^{-1}&\le I_3(\eps)\le I(\eps)\le C\eps^{-1},\label{ison}\\
 c\eps^{-\sigma}&\le B_3(\eps),\qquad
 \sigma=0.6166765\ldots>3/5 .\label{lip3}
\end{align}
The series defining $\sigma$ is given in Proposition~\ref{low}.
\end{theorem}

A single family at $q=3$ gives both lower bounds. In particular,
\[
 \log B_3(\eps)\asymp\log B(\eps)\asymp\log(1/\eps)
 \qquad(\eps\downarrow0).
\]
The optimal powers for $B_3$ and $B$ remain unknown, as does the
question whether $B_3(\eps)$ and $B(\eps)$ are comparable.

The circumradius hypothesis also bounds the area of each tile.
Indeed, \eqref{eq:kappa} gives
\[
 \sup_{T\in\mathcal T}|T|\le(1-\eps/\pi)\pi(q-1)<\pi(q-1).
\]
For $q=2,3$, Bonk and Eremenko \cite[Remark~3]{BE} considered
retaining the total angle bound and replacing the radius hypothesis by
$\sup_T|T|<\pi(q-1)$. They expected that a quasiconformal homeomorphism
onto the disk with Lipschitz inverse need no longer exist. We show that
even an arbitrarily small upper bound on the tile areas cannot force
hyperbolic conformal type.

\begin{theorem}[Area bounds and the endpoint]\label{negative}
For every $m>0$ there is an open simply connected complete spherical
cone surface conformally equivalent to $\C$ with a locally finite
spherical tiling satisfying
\begin{equation}\label{neg}
 \Theta_v\ge6\pi,\quad
 \inf_{T,\,v\in V(T)}\angle_vT>0,\quad
 \sup_T|T|<m,\quad
 R(T)<\pi/2,\quad\sup_T R(T)=\pi/2 .
\end{equation}
Here $V(T)$ is the vertex set of $T$. The surface contains a sequence
of disks $D_j$ with $L(D_j)\to0$ and $\inf_j A(D_j)>0$.
\end{theorem}

Taking $m<\pi$ gives a single counterexample to both area criteria.
The disks $D_j$ also rule out any linear isoperimetric inequality on
this surface. The angle bound in \eqref{neg} may depend on $m$.

Oh \cite[Theorem~1.5 and the discussion after Example~1.6]{Oh}
asked whether, in positive curvature, one can omit the uniform angle
bound \textup{(R1)} or the perimeter bound \textup{(R2)} from his
criterion. On one complete parabolic surface the original triangulation
satisfies all his hypotheses except \textup{(R2)}, and a subdivision
satisfies all except \textup{(R1)}. The subdivision requires clusters
of at most two tiles. For the spherical cone surfaces considered here,
\textup{(R1)} can be omitted if each cluster consists of one tile and
the other conditions are retained
(Propositions~\ref{prop:oh-two} and~\ref{prop:oh-single}).

The circumradius threshold is sharp throughout the interpolation range. For each
$1<q<3$, Example~\ref{ex:critical} gives a parabolic surface with
$\Theta_v=2\pi q$ at every vertex and $R(T)=b(q)$ on every tile.
At $q=3$ the equilateral model degenerates. Theorem~\ref{negative}
shows that even the strict inequality $R(T)<\pi/2$ on every tile
cannot replace a uniform gap.

If we retain $R(T)\le R_*<\pi/2$, infinitely many tiles may exceed
a prescribed area bound. Our criterion controls the total excess of
a finite family by the weight of its boundary in the dual graph.
Each common side gives an edge $e=TU$ between the two incident tiles,
with weight $\min\{|T|,|U|\}$. For a finite family
$\mathcal F\subset\mathcal T$, let $\partial\mathcal F$ consist of
the edges with exactly one endpoint in $\mathcal F$, counted with
multiplicity.

\begin{theorem}[Weighted area criterion]\label{thm:general}
Suppose the tiles are spherical, $\Theta_v\ge 2\pi$ at every vertex,
and $R(T)\le\Rs<\pi/2$ for every tile. Assume that there are constants
$m>0$ and $\Lambda\ge0$ such that
\begin{equation}\label{eq:cut}
 \sum_{T\in\mathcal F}(|T|-m)\le
 \Lambda\sum_{e=TU\in\partial\mathcal F}\min\{|T|,|U|\}
 \qquad\text{for every finite }\mathcal F\subset\mathcal T .
\end{equation}
Suppose also that for some $d>2m$ the total deficit satisfies
\begin{equation}\label{eq:deficit}
 \Delta=\sum_v \bigl(d-(\Theta_v-2\pi)\bigr)_+<d+2\pi,
 \qquad x_+=\max\{x,0\}.
\end{equation}
Set $\delta=2\pi-(\Delta-d)_+>0$. There exist $\alpha,\beta>0$
such that every rectifiable Jordan disk satisfies
\begin{equation}\label{eq:general}
 L\ge \alpha A+\frac{\delta}{\beta}\bigl(1-e^{-\beta r}\bigr),
 \qquad L^2\ge 4\pi A-A^2.
\end{equation}
There is a conformal homeomorphism $g:\D\to S$ with finite Lipschitz constant.
The constants $\alpha,\beta$ and a bound for $\Lip(g)$
depend only on $\Rs,m,\Lambda,d,\Delta$.
\end{theorem}

When $\Lambda=0$, \eqref{eq:cut} is equivalent to the pointwise
condition $|T|\le m$. In Example~\ref{ex:large}, condition
\eqref{eq:cut} holds with $\Lambda>0$, infinitely many tiles have
area greater than $m$, and the infimum of the angles is zero.
No choice of $q$ makes \eqref{eq:hyp} hold for that tiling, so
Theorem~\ref{thm:general} applies beyond the pointwise radius criterion.

For Euclidean triangulations, Bonk and Eremenko
\cite[Proposition~1.7]{BE} proved that $S$ is conformally equivalent
to $\D$. Our isoperimetric inequality retains the inradius term in
this setting and likewise requires no completeness assumption.

\begin{theorem}[Euclidean triangles]\label{thm:flat}
Suppose the tiles are Euclidean, $R(T)\le R_0$ for all tiles and
$\Theta_v\ge 2\pi q$ for all vertices, where $R_0<\infty$ and $q>1$.
There are constants $\alpha,\beta>0$ depending only on $R_0,q$ such
that every rectifiable Jordan disk satisfies
\begin{equation}\label{eq:flat}
 L\ge \alpha A+\frac{2\pi}{\beta}\bigl(1-e^{-\beta r}\bigr),
 \qquad L^2\ge 4\pi A .
\end{equation}
\end{theorem}

\Needspace{10\baselineskip}
\section{Area, boundary length and angle distortion on one triangle}\label{sec:area}

A spherical triangle of circumradius $R<\pi/2$ lies in its convex
circumscribed cap and has diameter at most $2R$. The extremal
assertion below is a special case of \cite[Lemma~7.2]{BE99}.
We give a proof that makes the dependence on $R$ explicit.

\begin{lemma}\label{lem:trianglearea}
A spherical triangle of circumradius $R<\pi/2$ satisfies
\begin{equation}\label{eq:M}
 |T|\le M(R):=2\pi-6\arctan(\sqrt{3}\cos R).
\end{equation}
Equality holds precisely for an equilateral triangle.
\end{lemma}
\begin{proof}
Let $2x_1,2x_2,2x_3$ be the successive central angles of the three
arcs cut out by the vertices on the circumcircle in its Euclidean plane.
Thus $x_i>0$ and $\sum x_i=\pi$. Put $h=\cos R$ and define
\begin{equation}\label{eq:anglearea}
 \phi(x)=\arg(\cos x+ih\sin x),\qquad 0\le x\le\pi,
\end{equation}
with values in $[0,\pi]$.

At a vertex choose orthonormal axes in the circle plane, the first
tangent to the circle in the forward direction and the second pointing
towards its center. For the following and preceding gaps $2x$ and $2y$,
the corresponding unit chord directions are $(\cos x,\sin x)$ and
$(-\cos y,\sin y)$. The differential of radial projection
$X\mapsto X/|X|$ at the vertex is orthogonal projection onto the tangent
plane of the sphere. It preserves the first axis and scales the second
by $h$, with the images still orthogonal. The chords project to
great-circle arcs. Thus the angle at the vertex equals
$\pi-\phi(x)-\phi(y)$, which is positive by $x+y<\pi$ and
$\phi(\pi-x)=\pi-\phi(x)$. By spherical excess,
\[
 \Area(T)=2\pi-2\sum_{i=1}^3\phi(x_i).
\]
If $0<x<y$ and $x+y<\pi$, then $\sin x<\sin y$, so
\[
 \phi'(x)=\frac{h}{1-(1-h^2)\sin^2x}<\phi'(y).
\]
It follows by moving $x$ and $y$ towards each other at equal speed that
replacing an unequal pair by its mean decreases the sum of the values
of $\phi$. On the boundary of the closed simplex the sum of the three
values is $\pi$, whereas at the equal triple it is
$3\arctan(\sqrt{3}h)<\pi$. Hence the minimum is attained at the equal
triple, proving the formula.
\end{proof}

Put $x=\pi q/6$. For $1<q<3$, the triple-angle identity gives
\[
 1+\tan^2 b(q)=3\tan^2 x=1-\frac{\cos(3x)}{\cos^3x}.
\]
Thus \eqref{eq:b} agrees with the expression in \cite[Remark~1]{BE}.
Since $\sqrt3\cos b(q)=\cot x$, we have
\begin{equation}\label{eq:threshold}
 M(b(q))=2\pi-6\arctan(\cot x)=\pi(q-1),
\end{equation}
including $q=3$ by continuity. We have $M(0)=0$, and
\[
 M'(R)=\frac{6\sqrt{3}\sin R}{1+3\cos^2 R}
\]
is increasing on $[0,\pi/2]$. Since nondegenerate tiles require
$0<\eps<b(q)\le\pi/2$, convexity gives
\begin{equation}\label{eq:kappa}
 \begin{aligned}
 M(b(q)-\eps)
 &\le \left(1-\frac{\eps}{b(q)}\right) M(b(q))
 \le \left(1-\frac{2\eps}{\pi}\right)\pi(q-1)\\
 &\le \kappa\pi(q-1),\qquad
 \kappa=1-\frac{\eps}{\pi}\in[1/2,1).
 \end{aligned}
\end{equation}
At each vertex the angle excess is at least $2\pi(q-1)$.
The factor $\kappa<1$ leaves a strict margin if we can charge at most
two full face areas to each interior vertex and bound the remaining
area by a multiple of the perimeter.

The next estimate applies in both geometries. In the spherical case
suppose $R(T)\le\Rs<\pi/2$, and in the Euclidean
case suppose $R(T)\le R_0$. Set
\begin{equation}\label{eq:H}
 H=\begin{cases}
       \tan\Rs & \text{for spherical tiles},\\
       R_0     & \text{for Euclidean tiles},
    \end{cases}
 \qquad K=4H,\qquad C_0=K+H=5H.
\end{equation}
Let $P\subset T$ be a closed piecewise smooth Jordan disk in a tile.
Decompose its boundary into a finite collection $\mathcal I$ of
segments on the sides of $T$ and the remaining arcs of total length
$e(P)$. Write $\ell(I)$ for the length of a segment $I$.

\begin{lemma}\label{lem:parent}
Let $0\le w_T\le1$. For any $I_0\in\mathcal I$ we have
\begin{equation}\label{eq:parent}
 w_T\Area(P)\le K\left(\sum_{I\in\mathcal I\setminus\{I_0\}}\ell(I)-\ell(I_0)\right)
       +C_0 e(P).
\end{equation}
If $\mathcal J\subset\mathcal I$ contains at most two segments, then
\begin{equation}\label{eq:two}
 w_T\Area(P)\le H\left(e(P)+\sum_{I\in\mathcal I\setminus\mathcal J}\ell(I)\right).
\end{equation}
\end{lemma}

\begin{proof}
For a vertex $A$ of a tile let $(r,\theta)$ be oriented polar
coordinates centered at $A$ in the model surface. Use the one-form
\begin{equation}\label{eq:form}
 \beta_A=\begin{cases}
    (1-\cos r)\,\dd\theta & \text{on the sphere},\\
    \tfrac12 r^2\,\dd\theta & \text{in the plane}.
 \end{cases}
\end{equation}
It is smooth at $A$. In the spherical case this follows from the
expression $(A\times X)\cdot\dd X/(1+A\cdot X)$ in compatible coordinates.
The antipode does not belong to the tile. In the plane the expression in
centered Cartesian coordinates is $(x\,\dd y-y\,\dd x)/2$.
In both cases $\dd\beta_A$ is the area form and $\beta_A$ vanishes on
radial segments. Its norm is $\tan(r/2)$ or $r/2$, respectively, so
$|\beta_A|\le H$ by the diameter bound.

To prove \eqref{eq:two}, choose $A$ incident to both sides supporting
the selected segments. If there is only one such side, take either
endpoint, and if there are none, take any vertex. Stokes' theorem
applied to $w_T\beta_A$ gives the desired estimate.

Label the side containing $I_0$ by $AB$ and the opposite vertex
by $C$. Choose the labels so that the side lengths satisfy
\[
 b=d(A,C)\ge a=d(B,C),\qquad c=d(A,B).
\]
Orient this tile locally so that $A,B,C$ are in positive order. The
boundary of $P$ traverses every side arc in the positive direction of
the tile. Set $f=\min\{r,c\}$ and use
\[
 \omega=w_T\beta_A-K\,\dd f .
\]
Here the differential of $f$ is taken along each boundary arc.
The function is Lipschitz, so the integral of its differential around
the boundary vanishes. Stokes' theorem for $\beta_A$ gives
$\int_{\partial P}\omega=w_T\Area(P)$.
The value of $\omega$ on the positive unit tangent is $-K$ along
$I_0$ and at most $K$ on both radial sides. Its absolute value on
the arcs of total length $e(P)$ is at most $C_0$.

It remains to bound $\omega$ along $BC$. Let $X=X(s)$ traverse this side at
unit speed from $B$ to $C$, and put $\varphi=\angle AXC$ as in Figure~\ref{fig:side}. Then $r'=-\cos\varphi$
and
\[
 |\beta_A(X')|=|\beta_A|\sin\varphi.
\]
For $r>c$ the bound follows from $H\le K$. We will show that for $r\le c$
\begin{equation}\label{eq:side}
 |\beta_A|\le 2H\sin\varphi .
\end{equation}

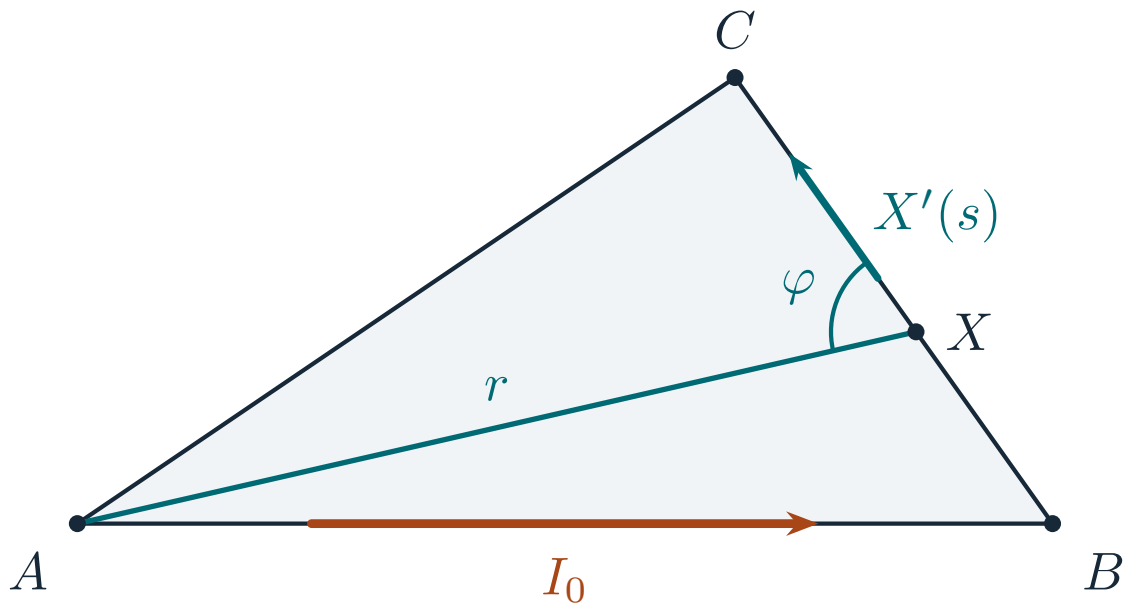
\begin{figure}[htbp]
\centering
\begin{tikzpicture}[x=1cm,y=1cm,>=Stealth,thick,line cap=round,line join=round,
    font=\small,text=Qink]
  \coordinate (A) at (0,0);
  \coordinate (B) at (6.45,0);
  \coordinate (C) at (4.35,2.95);
  \coordinate (X) at ($(B)!.43!(C)$);
  \fill[Qfog!32] (A)--(B)--(C)--cycle;
  \draw[Qink] (A)--(B)--(C)--cycle;
  \draw[Qone,line width=1pt] (A)--node[midway,above=1pt] {$r$} (X);
  \draw[Qtwo,line width=1.65pt,-{Stealth[length=6pt]}]
    ($(A)!.24!(B)$)--node[midway,below=2pt,text=Qtwo] {$I_0$} ($(A)!.76!(B)$);
  \draw[Qone,line width=1.35pt,-{Stealth[length=5pt]}]
    ($(B)!.55!(C)$)--node[midway,right=3pt] {$X'(s)$} ($(B)!.83!(C)$);
  \pic[draw=Qone,angle radius=16pt,angle eccentricity=1.48,
    "$\varphi$" {text=Qone}] {angle=C--X--A};
  \foreach \p/\pos in {A/below left,B/below right,C/above,X/right}
    {\fill[Qink] (\p) circle(1.6pt) node[\pos=1.5pt] {$\p$};}
\end{tikzpicture}
\caption{The chosen segment $I_0\subset AB$ and the angle
$\varphi=\angle AXC$ as $X$ moves from $B$ to $C$.}
\label{fig:side}
\end{figure}

In the spherical case, write $R=R(T)$ and $B_0=\angle ABC$. The chord triangle has
circumradius $\sin R$ and its plane has distance $\cos R$ from the
origin. View $A,B,C$ as unit vectors. The absolute triple product is
$2\cos R$ times the area of the chord triangle. Expressing the area as
the product of its side lengths divided by four times its circumradius gives
\[
 \begin{aligned}
 |\det(A,B,C)|
 &=2\cos R\,\frac{(2\sin(a/2))(2\sin(b/2))(2\sin(c/2))}{4\sin R}\\
 &=4\cot R\,\sin(a/2)\sin(b/2)\sin(c/2).
 \end{aligned}
\]
The orthogonal projections $A-(A\cdot B)B$ and $C-(C\cdot B)B$ onto
the tangent space at $B$ have lengths $\sin c$ and $\sin a$, respectively,
and form the angle $B_0$. Thus
\[
 \sin B_0=\frac{|\det(A,B,C)|}{\sin a\sin c}
 =\frac{\cot R\,\sin(b/2)}{\cos(a/2)\cos(c/2)}.
\]
The sine law in $ABX$ gives $\sin\varphi=\sin c\,\sin B_0/\sin r$.
Consequently
\[
 \frac{\tan(r/2)}{\sin\varphi}
 =\frac{1-\cos r}{\sin c\,\sin B_0}
 =\frac{\sin^2(r/2)\cos(a/2)\tan R}
        {\sin(c/2)\sin(b/2)}.
\]
Since $r\le c\le a+b\le2b$, we have
\[
 \sin(r/2)\le\sin(c/2),\qquad
 \sin(r/2)\le2\sin(r/4)\le2\sin(b/2).
\]
Multiplying the two bounds proves \eqref{eq:side}.

In the Euclidean case, the sine law in $ABC$ and $ABX$ gives
\[
 \sin\varphi=\frac{c\sin B_0}{r}
         =\frac{cb}{2R(T)r}\ge\frac{r}{4R(T)},
 \qquad B_0=\angle ABC,
\]
because $r\le c$ and $r\le a+b\le2b$. Since $|\beta_A|=r/2$, this
proves \eqref{eq:side} in the plane as well.

In either geometry, when $r\le c$,
\[
 w_T|\beta_A(X')|\le 2H\sin^2\varphi
 =2H(1-r')(1+r')\le K(1+r').
\]
Where $r<c$ we subtract $Kr'$ to obtain $\omega(X')\le K$.
On $\{r=c\}$ the derivative of $r$ vanishes almost everywhere, so the
same bound holds. Integrating over all arcs proves \eqref{eq:parent}.
\end{proof}

\subsection{Transforming side lengths and comparing angles}

Fix $1<q<3$ and put
\[
 h=\cos b(q),\qquad B=\sin b(q),\qquad
 p=\frac{4h}{q(1+3h^2)}=\frac{2\sin(\pi q/3)}{\sqrt3\,q},\qquad
 k=\frac2{\sqrt3}\left(\frac1p-1\right).
\]
Since $\sin y/y$ is strictly decreasing on $(0,\pi)$, we have
$0<p<1$ and hence $k>0$. For a spherical side of length $\ell$,
write $s=\sin(\ell/2)/B$ for the normalized chord length. 

The choice of $p$ is forced by the equilateral triangle. Suppose a transformation
$\psi$ of normalized chord lengths is differentiable at $s_0=\sqrt3/2$
and gives an angle ratio of at least $1/q$ for all triangles with $R=b(q)$. Take chord triangles
with angles $2x,\pi/2-x,\pi/2-x$. By \eqref{eq:anglearea} and the Euclidean
half-angle formula we must have
\[
 \arcsin\frac{\psi(\sin 2x)}{2\psi(\cos x)}
 \ge\frac1q\arctan\frac{\tan x}{h}.
\]
At $x=\pi/6$ both sides equal $\pi/6$, so their derivatives coincide.
Since $(\sin2x)'=1$ and $(\cos x)'=-1/2$ there, this yields
\[
 \frac{s_0\psi'(s_0)}{\psi(s_0)}=\frac{4h}{q(1+3h^2)}=p.
\]
This necessary condition motivates the choice $1/(1+ks_0)=p$. We first
transform each normalized chord length by
\[
 f(s)=\frac{s}{1+ks}.
\]
The function $f$ is strictly increasing and concave, with $f(0)=0$.
In particular it is subadditive, so the transformed lengths are the
sides of a nondegenerate Euclidean triangle.

Let $T$ be a spherical triangle of circumradius $R\le b(q)$, and put
$t=\sin R/B$ and $H=\cos R=\sqrt{1-B^2t^2}$. On its circumcircle,
let $2x_i$ be the central angle subtended by the arc joining the
endpoints of the $i$th side and avoiding the opposite vertex. Thus
$x_1+x_2+x_3=\pi$ and $s_i=t\sin x_i$. The angles $x_i$ are the
interior angles of the chordal triangle. Write $\theta_i$ for the
spherical angles of $T$ and $\alpha_i$ for the angles of the
transformed Euclidean triangle. Set
\[
 \phi_H(y)=\arg(\cos y+iH\sin y)\in[0,\pi],\quad 0\le y\le\pi .
\]
Then $\theta_1=\pi-\phi_H(x_2)-\phi_H(x_3)$. Indeed, in the plane
of the circumcircle choose the tangent and the inward radial
direction at the first vertex as coordinate axes. The two unit
chord directions there are $(\cos x_2,\sin x_2)$ and
$(-\cos x_3,\sin x_3)$. Orthogonal projection onto the tangent plane
of the sphere preserves the tangential component and multiplies the
radial component by $H$, giving the stated identity.

\begin{lemma}\label{mob:reduce}
Suppose that for $0<x<\pi/2$ we have
\begin{equation}\label{mob:end}
 q\arcsin\frac{\sin x(1+k\cos x)}{1+2k\sin x\cos x}
 \ge\arctan\frac{\tan x}{h}.
\end{equation}
Then $q\alpha_i\ge\theta_i$, with strict inequality if $R<b(q)$.
Moreover, if $x_i\ge a$ and $R\le b(q)-\eps$, where $0<a<\pi$
and $0<\eps<b(q)$, then $q\alpha_i/\theta_i$ has a lower bound
strictly greater than one depending only on $q,a,\eps$.
\end{lemma}
\begin{proof}
It suffices to take $i=1$. Interchanging the other two indices if
necessary, write
\[
 x_1=2x,\qquad x_2=\pi/2-x+z,\qquad x_3=\pi/2-x-z,
 \qquad 0\le z<\pi/2-x.
\]
Let $S=\sin x$, $C=\cos x$ and $Y=\cos z$, so that $S<Y\le1$.
Since
\[
 \phi'_H(y)=\frac H{1-(1-H^2)\sin^2 y},\quad
 \sin^2x_2-\sin^2x_3=\sin(2x)\sin(2z)\ge0,
\]
we have $\partial_z\theta_1=\phi'_H(x_3)-\phi'_H(x_2)\le0$.
Taking $z=0$ gives
\[
 \theta_1\le 2\arctan\frac{\tan x}H.
\]
The minimum of $\alpha_1$ also occurs at $z=0$. To see this, put
$u=kt$, $b_2=\cos(x-z)$ and $b_3=\cos(x+z)$. Then
\[
 b_2+b_3=2CY,\qquad b_2b_3=Y^2-S^2,\qquad b_2-b_3=2S\sin z .
\]
Write $E=1+2uSC$ and
$D=(1+ub_2)(1+ub_3)=1+2uCY+u^2(Y^2-S^2)$.
The transformed sides are proportional to
$2SC/E,b_2/(1+ub_2),b_3/(1+ub_3)$. The last two quantities have
difference $2S\sin z/D$ and product $(Y^2-S^2)/D$. By the cosine law,
\begin{align*}
 \frac{\sin^2(\alpha_1/2)}{S^2}
 &=\frac{C^2D^2-E^2(1-Y^2)}{E^2 D (Y^2-S^2)}\\
 &=\frac1D+\frac{C^2}{E^2}
       \frac{D-E}{Y^2-S^2}\left(1+\frac ED\right)\\
 &=\frac1D+\frac{C^2}{E^2}u
       \left(\frac{2C}{Y+S}+u\right)\left(1+\frac ED\right).
\end{align*}
As $D$ increases with $Y$, the last expression decreases with $Y$.
Setting $Y=1$ yields
\[
 \alpha_1\ge2\arcsin W(t),\qquad
 W(t)=\frac{S(1+ktC)}{1+2ktSC}.
\]

It remains to prove that $G(t)=q\arcsin W(t)-\arctan(\tan x/H)$
is nonnegative on $[0,1]$ and positive on $[0,1)$. Writing
$U(t)=\arctan(\tan x/H)$, we have
\[
 U'(t)=\frac{B^2t\tan x}{H(H^2+\tan^2x)},\qquad
 W'(t)=\frac{kSC(1-2S)}{(1+2ktSC)^2}.
\]
Thus $U$ is strictly increasing and convex. If $S\ge1/2$, then
$G$ is strictly decreasing and the claim follows from $G(1)\ge0$.
If $S<1/2$, then $W<1/2$ and
\[
 \frac{(\arcsin W)''}{(\arcsin W)'}
 =-\frac{4kSC}{1+2ktSC}+\frac{WW'}{1-W^2}
 \le-\frac{4kSC}{1+2ktSC}+\frac{2kSC}{3(1+2ktSC)^2}<0 .
\]
Hence $G$ is concave. Since $G(0)=(q-1)x>0$ and $G(1)\ge0$, it
follows that $G(t)\ge(1-t)(q-1)x$.
At $x=\pi/2$ the continuous extension gives $G(t)=(q-1)\pi/2$.
Consequently $G$ has a positive minimum on the compact rectangle
$[a/2,\pi/2]\times[0,\sin(b(q)-\eps)/B]$. The uniform bound follows
from $q\alpha_1-\theta_1\ge2G$ and $\theta_1\le\pi$.
\end{proof}

\begin{proposition}\label{mob:critical}
For every $1<q<3$, inequality \eqref{mob:end} holds on $0<x<\pi/2$,
with equality precisely at $x=\pi/6$.
\end{proposition}

\begin{proof}
Write $S=\sin x$, $C=\cos x$ and put
\[
 \begin{aligned}
 A&=1+\frac{\sqrt3}{2}k=\frac{q(1+3h^2)}{4h},& E&=1+2kSC,\\
 V&=1-2S^2+2S^3,& W&=(1-S+kSC)(1+S+3kSC).
 \end{aligned}
\]
Here $h=\cos b(q)$ and $k$ is as in Lemma~\ref{mob:reduce}.
Let $J(x)$ be the left side of \eqref{mob:end} minus the right side.
The identities
\[
 E^2-S^2(1+kC)^2=W,\qquad
 \frac{d}{dx}\frac{S(1+kC)}{E}=\frac{C+kV}{E^2}
\]
give
\[
 \mathcal R=\frac{E\sqrt W}{C+kV},\qquad
 J'(x)=\frac{q}{\mathcal R}-\frac{h}{h^2+(1-h^2)S^2}.
\]
All denominators are positive since $V=1-2S^2(1-S)\ge19/27$.
Set
\[
 D=4S^2-1,\qquad U=\frac{\mathcal R/A-1}{D},\qquad
 \lambda=\frac{1-h^2}{1+3h^2}.
\]
Since $\mathcal R=A$ at $S=1/2$, the quotient $U$ extends analytically
across that point. By the choice of $A$,
\begin{equation}\label{mob:sign}
 J'(x)=
 \frac{hA}{\mathcal R\bigl(h^2+(1-h^2)S^2\bigr)}
 D(\lambda-U).
\end{equation}

We claim that $U$ is strictly decreasing for every $k>0$. We first
show how this implies the proposition. We have $J(0)=0$ by continuity.
At $x=\pi/6$ the argument of the arcsine is $1/2$ and
$\arctan(1/(\sqrt3 h))=\pi q/6$, so $J(\pi/6)=0$ as well.
By Rolle's theorem and \eqref{mob:sign}, $U=\lambda$ at some
$x_0\in(0,\pi/6)$. Strict decrease gives uniqueness. Thus $J'$ is
positive on $(0,x_0)$, negative on $(x_0,\pi/6)$ and positive on
$(\pi/6,\pi/2)$. This proves the asserted inequality and the equality
statement.

To prove the claim we give a finite polynomial calculation. In the
rest of this proof $t$ denotes the increasing variable
\[
 t=\frac{\tan(x/2)}{1-\tan(x/2)}\in(0,\infty),\qquad
 n=2t(1+t),\quad c=1+2t,\quad d=1+n.
\]
Thus $S=n/d$ and $C=c/d$. Introduce the polynomials
\begin{align*}
 E_0&=d^2+2knc, & W_0&=E_0^2-n^2(d+kc)^2,\\
 B_0&=cd^3+kd(d^3-2n^2), & H_0&=4n^2-d^2.
\end{align*}
Indeed $E_0=d^2E$, $W_0=d^4W$, $B_0=d^4(C+kV)$ and $H_0=d^2D$,
where $d-n=1$ was used in $B_0$. In particular
$\mathcal R=E_0\sqrt{W_0}/B_0$.
Primes on polynomials now mean differentiation in $t$. Define
\begin{align*}
 H_1&=dH_0'-2d'H_0=16nc,\qquad Q=4H_1^2 B_0^4 W_0,\\
 L&=2H_1 E_0 W_0 B_0
     -H_0d\bigl(2E_0' W_0 B_0+E_0 W_0' B_0-2E_0 W_0 B_0'\bigr).
\end{align*}
Since $dD/dt=H_1/d^3$, differentiating the quotient for $U$ gives
\begin{equation}\label{mob:derivative}
 -2AB_0^2\sqrt{W_0}\,d^3 D^2\,\frac{dU}{dt}
   =L-2AH_1B_0^2\sqrt{W_0}.
\end{equation}
We shall check that $L>0$ and that
\begin{equation}\label{mob:certificate}
 Z=\frac{4L^2-(4+3k^2+4\sqrt3\,k)Q}{(2t+1-\sqrt3)^2}
\end{equation}
is a polynomial positive for $t,k>0$. The numerator in
\eqref{mob:certificate} is $4(L^2-A^2Q)$. Thus the right side of
\eqref{mob:derivative} equals
\[
 \frac{(2t+1-\sqrt3)^2 Z}
 {4\bigl(L+2AH_1B_0^2\sqrt{W_0}\bigr)}.
\]
Also $H_0=(2n+d)(2t+1-\sqrt3)(2t+1+\sqrt3)/2$.
Substitution of $D=H_0/d^2$ and cancellation away from $2t+1=\sqrt3$ give
\[
 \frac{dU}{dt}=
 -\frac{d\cdot Z}{2AB_0^2\sqrt{W_0}\,(2n+d)^2(2t+1+\sqrt3)^2
             \bigl(L+2AH_1B_0^2\sqrt{W_0}\bigr)}.
\]
The right side is continuous
and strictly negative also at $2t+1=\sqrt3$. Since $U$ extends analytically,
the identity holds there as well.

For completeness we give the coefficient check for $L$ and $Z$.
For each $j$, the table lists all $i$ for which the coefficient of
$t^ik^j$ is positive. Both ends of each interval are included.
All unlisted coefficients vanish.
\begin{center}
\begin{tabular}{c|cc}
 $j$ & $L$ & $Z$\\ \hline
 $0$ & $1$--$20$ & $\varnothing$\\
 $1$ & $0$--$21$ & $1$--$39$\\
 $2$ & $0$--$24$ & $0$--$42$\\
 $3$ & $1$--$23$ & $0$--$43$\\
 $4$ & $2$--$22$ & $0$--$46$\\
 $5$ & $\varnothing$ & $1$--$45$\\
 $6$ & $\varnothing$ & $2$--$44$\\
 $7$ & $\varnothing$ & $3$--$43$\\
 $8$ & $\varnothing$ & $6$--$42$
\end{tabular}
\end{center}
Here are explicit recurrences for reproducing the table with integers.
For a polynomial $F$ write $F_{ij}=[t^ik^j]F$, with missing entries
set equal to zero. Starting with $n,c,d$ as above, use
\[
 (FG)_{ij}=\sum_{a=0}^i\sum_{b=0}^j F_{ab}G_{i-a,j-b},
 \qquad (F')_{ij}=(i+1)F_{i+1,j}.
\]
These operations give $L$ of bidegree $(24,4)$ and $Q$ of bidegree
$(45,6)$. For each $j=0,\ldots,8$ form the row of pairs
\[
 r_i=\bigl(4(L^2)_{ij}-4Q_{ij}-3Q_{i,j-2},\ -4Q_{i,j-1}\bigr),
 \qquad 0\le i\le48,
\]
where $(a,b)$ represents $a+b\sqrt3$. To divide a row of degree at
most $m$ by $2t+1-\sqrt3$, first multiply the row by $2^{m+1}$.
This positive factor clears all denominators in the following operations.
For $i=m,m-1,\ldots,1$ put
\[
 (a,b)=r_i/2,\qquad z_{i-1}=(a,b),\qquad
 r_{i-1}\ \longleftarrow\ r_{i-1}+(-a+3b,a-b).
\]
The last assignment subtracts the pair for $(1-\sqrt3)(a+b\sqrt3)$.
The remainder $r_0$ is $(0,0)$ in each row. Replace the row by
$(z_0,\ldots,z_{m-1})$ and repeat once, using $m=48$ for the first
division and $m=47$ for the second. The second remainders also vanish.
The output entries represent the coefficients of $Z$ up to a common
positive factor. For opposite signs of $a$ and $b$, comparison of
$a^2$ with $3b^2$ gives the sign of $a+b\sqrt3$ exactly.
This yields the displayed ranges and proves the claim.
The accompanying script \texttt{BE\_Certificate.py} checks the recurrences, remainders and signs using integer arithmetic.
\end{proof}

To control the affine distortion of arbitrarily thin triangles with
all three chords short, we replace $f$ by a linear function near zero.
Fix $\gamma=10^{-4}$, put $d=\gamma h$
and define
\begin{equation}\label{mob:cut}
 f_d(s)=\frac{s}{1+k\max\{s,d\}},\qquad
 F(\ell)=2B f_d\!\left(\frac{\sin(\ell/2)}B\right).
\end{equation}
The function $f_d$ is linear on $[0,d]$ and agrees with $f$ on
$[d,\infty)$. Its left and right derivatives at $d$ are
$(1+kd)^{-1}$ and $(1+kd)^{-2}$, respectively. Hence $f_d$ and
$F$ are strictly increasing, concave and subadditive on their
respective domains $[0,\infty)$ and $[0,\pi]$, with $F'(0+)=(1+kd)^{-1}>0$.
In particular, $s_3<s_1+s_2$ implies
$f_d(s_3)<f_d(s_1+s_2)\le f_d(s_1)+f_d(s_2)$, so the transformed
triangle is nondegenerate.

\begin{lemma}\label{mob:truncate}
For every $1<q<3$ and $R\le b(q)$ the angles $\widehat\alpha_i$ of the
Euclidean triangle with side lengths \eqref{mob:cut} satisfy
$q\widehat\alpha_i\ge\theta_i$. Equality at any one vertex holds precisely
for the equilateral triangle with $R=b(q)$.
If $R\le b(q)-\eps$, then for some
$\delta(q,\eps)>0$ we have
\[
 \frac{\widehat\alpha_i}{\theta_i}\ge\frac1q+\delta(q,\eps)
\]
for every such triangle and all three indices $i$.
\end{lemma}

\begin{proof}
We first verify the cutoff estimates. There are absolute
constants $c_0,C_0>0$ such that
\begin{equation}\label{mob:constants}
 kh+B^2\le C_0(q-1),\qquad
 \min\{q,qh(1+k)\}\ge1+c_0(q-1).
\end{equation}
Indeed, $kh=(2/\sqrt3)(q(1+3h^2)/4-h)$ and $B^2=1-h^2$ are smooth
on $[1,3]$ and vanish at $q=1$. Since $1+k\ge1/p$,
\[
 qh(1+k)\ge\frac{qh}p
 =\frac{q^2(1+3h^2)}4
 =\left(\frac q{2\sin(\pi q/6)}\right)^2 .
\]
The last expression equals one at $q=1$ and has positive derivative
on $[1,3]$, as $\sin y-y\cos y>0$ for $0<y\le\pi/2$. We can take $C_0=6$ and $c_0=1/25$. Indeed,
$|h'|\le 2\pi/(3\sqrt3)<5/4$, so
$(kh+B^2)'\le(2/\sqrt3)(1+5/4)+5/2<6$.
Also, for $y=\pi q/6$ we have $q/(2\sin y)\ge1$ and
\[
 \frac{\dd}{\dd q}\left(\frac q{2\sin y}\right)^2
 \ge\frac{\sin y-y\cos y}{\sin^2 y}
 \ge\frac12-\frac{\pi\sqrt3}{12}>\frac1{25}.
\]
Thus the choice $\gamma=10^{-4}$ gives
\begin{equation}\label{mob:gamma}
 \begin{gathered}
 (1+kd)^2\le 1+\tfrac12c_0(q-1),\quad
 kd\le 2(\cos(\pi/16)-\cos(\pi/8)),\\
 \frac{3kd}{2\sin(\pi/16)}+\frac{\pi B^2d}{h}\le\frac\pi{16}(q-1).
 \end{gathered}
\end{equation}
Indeed, $kd+B^2d/h\le6\gamma(q-1)$, so $(1+kd)^2-1\le3kd$.
Also $kd\le12\gamma<3/64\le4\sin(3\pi/32)\sin(\pi/32)$.
Since $\sin(\pi/16)\ge1/8$, the last left side is at most $72\gamma(q-1)$.

Order the chords so that $s_1\le s_2\le s_3$, hence
$x_1\le x_2\le x_3$. Before distinguishing cases, normalize each triangle by its longest
side and put $a=s_1/s_3$, $b=s_2/s_3$, $a'=f_d(s_1)/f_d(s_3)$ and
$b'=f_d(s_2)/f_d(s_3)$. Since $f_d(s)/s$ is nonincreasing, $a'\ge a$
and $b'\ge b$. For later use we record the comparison
\begin{equation}\label{mob:middle}
 \widehat\alpha_2\ge\min\{x_2,\pi/4\}.
\end{equation}
Indeed, if $\widehat\alpha_2<\pi/4$, then
$\widehat\alpha_1+\widehat\alpha_2<\pi/2$, so $(a')^2+(b')^2<1$.
On the rectangle $[a,a']\times[b,b']$ the function
$(1+a^2-b^2)/(2a)$ is decreasing in each variable, its partial
derivatives being $(a^2+b^2-1)/(2a^2)$ and $-b/a$. The cosine law
therefore gives $\cos\widehat\alpha_2\le\cos x_2$.

If $s_1\ge d$, then $x_i\ge\arcsin d$ for
every $i$ and Lemma~\ref{mob:reduce} applies directly.
We may therefore suppose that $s_1<d$.

\smallskip\noindent
\textbf{The largest angle.}
Since $f_d/f$ is nondecreasing, after normalizing the longest side
of each triangle to one, the two adjacent sides can only decrease
under the cutoff. For adjacent sides $a,b\le1$, the cosine of the
largest angle is $(a^2+b^2-1)/(2ab)$. Its partial derivative with
respect to $a$ is $(a^2-b^2+1)/(2a^2b)>0$, and the other partial
derivative is positive as well. Thus $\widehat\alpha_3\ge\alpha_3$,
and the claim follows from $x_3\ge\pi/3$ and Lemma~\ref{mob:reduce}.

\smallskip\noindent
\textbf{The smallest angle.}
By concavity of $f_d$ and $s_2\ge s_1$,
\[
 f_d(s_3)-f_d(s_2)\le\frac{f_d(s_1)}{s_1}(s_3-s_2).
\]
The half-angle identity gives
\begin{align*}
 \sin^2\frac{\widehat\alpha_1}2
 &=\frac{f_d(s_1)^2-(f_d(s_3)-f_d(s_2))^2}{4f_d(s_2)f_d(s_3)}\\
 &\ge \left(\frac{1+k\max\{s_2,d\}}{1+kd}\right)^2\sin^2\frac{x_1}2 .
\end{align*}
Let $\eta=(1+k\max\{s_2,d\})/(1+kd)\ge1$.
The preceding estimate gives $\eta\sin(x_1/2)\le1$.
By convexity, $\arcsin(\eta y)\ge\eta\arcsin y$ for $0\le y\le1/\eta$.
Thus $\widehat\alpha_1\ge\eta x_1\ge x_1(1+ks_2)/(1+kd)$,
including the case $s_2<d$.
Put $v=\min\{1,s_2+d\}$. If $x_2\le y\le x_2+x_1$, then
$\sin y\le \sin x_2+\sin(y-x_2)\le \sin x_2+\sin x_1$, so $t\sin y\le v$.
Since $H\le\sqrt{1-B^2t^2\sin^2 y}$, integration of $\phi'_H$ gives
\[
 \theta_1=\phi_H(x_2+x_1)-\phi_H(x_2)
 \le\frac{x_1}{\sqrt{1-B^2 v^2}}.
\]
The function $v\mapsto q(1+kv)\sqrt{1-B^2v^2}$ is log-concave on
$[0,1]$, so its minimum occurs at an endpoint. Using
$1+kv\le(1+ks_2)(1+kd)$, we obtain
\[
 \frac{q\widehat\alpha_1}{\theta_1}
 \ge\frac{q(1+kv)\sqrt{1-B^2v^2}}{(1+kd)^2}
 \ge\frac{1+c_0(q-1)}{1+c_0(q-1)/2}>1 .
\]

\smallskip\noindent
\textbf{The middle angle.}
Since $s_1<d$, we have
\[
 0\le a'-a=\frac{s_1}{s_3}\frac{k(\max\{s_3,d\}-d)}{1+kd}\le kd .
\]
If $x_2\le\pi/8$, then $x_1+x_2\le\pi/4$. On $[0,\pi/4]$ we have
$\phi'_H\le2H/(1+H^2)\le1$, hence $\theta_2\le x_2$.
By \eqref{mob:middle}, $\widehat\alpha_2/\theta_2\ge1$.

If $x_2\ge\pi/8$, the cosine law gives
\[
 \cos\widehat\alpha_2=\frac{1-(b')^2}{2a'}+\frac{a'}2
 \le\cos x_2+\frac{kd}2\le\cos(\pi/16).
\]
Both middle angles are less than $\pi/2$, so
$\widehat\alpha_2\ge x_2-kd/(2\sin(\pi/16))$.
On the other hand, $Hy\le\phi_H(y)\le y$ on $[0,\pi/2]$.
If $x_1+x_2>\pi/2$, then $\phi'_H\le1/H$ and $x_2\le\pi/2$ give
\[
 \phi_H(x_1+x_2)\le x_1+x_2+(H^{-1}-1)x_1.
\]
This also holds if $x_1+x_2\le\pi/2$. Since $1-H\le B^2t^2$,
$H\ge h$ and $x_1\le(\pi/2)\sin x_1$, it follows that
\[
 \theta_2=\phi_H(x_1+x_2)-\phi_H(x_1)
 \le x_2+\frac{2B^2 t^2 x_1}h
 \le x_2+\frac{\pi B^2 d}h .
\]
Consequently \eqref{mob:gamma} yields
\[
 q\widehat\alpha_2-\theta_2\ge(q-1)x_2-
 \frac{3kd}{2\sin(\pi/16)}-\frac{\pi B^2 d}h
 \ge\frac\pi{16}(q-1).
\]
Since $\theta_2<\pi$, the gain in $\widehat\alpha_2/\theta_2$ is at least
$(q-1)/(16q)$. Taking the minimum of the positive gains above gives the
asserted $\delta(q,\eps)$, as $d$ depends only on $q$.

For equality it remains to consider the uncut comparison, used for all
angles when $s_1\ge d$ and for the largest angle otherwise. Equality there
requires $t=1$ by Lemma~\ref{mob:reduce}, $x=\pi/6$ by
Proposition~\ref{mob:critical}, and $z=0$ since $D$ is strictly increasing
in $Y$ for $kt>0$ in the proof of Lemma~\ref{mob:reduce}. Thus all
$x_i=\pi/3$ and $s_i=\sqrt3/2>d$. Conversely this triangle is unchanged
in shape by the cutoff and gives equality at every vertex.
\end{proof}

\Needspace{13\baselineskip}

\section{The weighted dual graph and integral curvature}\label{sec:graph}

In the spherical metric the integral curvature of a disk $D$ whose
boundary avoids the vertices is $A(D)-\sum_{v\in D}(\Theta_v-2\pi)$.
A short boundary can cross arbitrarily many thin triangles. We cut a
transverse polygonal disk along the tile edges and count cycles in the
dual graph of the pieces. If $R(T)\le R_*<\pi/2$ and $|T|\le m$, the
unweighted estimate below gives
\[
 A(D)\le 2m\bigl(N(D)-1\bigr)_+ +5\tan R_*\,L(D),
\]
where $N(D)$ counts the interior vertices. The factor $2$ allows a
direct comparison with the angle excess. Under \eqref{eq:hyp},
\eqref{eq:kappa} gives $2m<2\pi(q-1)\le\Theta_v-2\pi$ for a suitable $m$.

\subsection{A weighted estimate for the pieces of a disk}

By local finiteness and the intersection condition, every interior point
of an edge has a disk neighborhood in which the only part of the
one-skeleton is a segment of that edge. The segment separates the disk
into two sides. Since $S$ has no boundary and the tile interiors are
disjoint, exactly one tile lies on either side. Thus every edge belongs
to exactly two distinct tiles.

Let $N=N(D)$ be the number of tile vertices in the interior of $D$,
including those of total angle $2\pi$. We allow the area of each tile to
be weighted independently.

\begin{lemma}\label{lem:weighted}
Suppose $m>0$ and $0\le w_T\le1$, with $w_T|T|\le m$ for every $T$.
Suppose $\partial D$ is piecewise smooth and avoids the vertices,
all its corners lie off the tile edges, and every intersection with
a tile edge is transverse. Then
\begin{equation}\label{eq:weighted}
 \sum_{T\in\mathcal T}w_T\,|D\cap T|
 \le 2m(N-1)_++C_0L .
\end{equation}
\end{lemma}

\begin{figure}[htbp]
\centering
\begin{tikzpicture}[x=1cm,y=1cm,>=Stealth,font=\small,
    line cap=round,line join=round,text=Qink]
  \foreach \dx in {0,8.1}{
    \begin{scope}[xshift=\dx cm]
      \draw[Qink,line width=.9pt] (0,0)--(1.6,1)--(3.2,0)--(1.6,-1)--cycle
        (0,0)--(3.2,0);
      \foreach \y in {-1,1}\fill[Qink] (1.6,\y) circle(2.1pt);
      \foreach \x in {0,3.2}
        \path[fill=Qone,draw=white,line width=.6pt] (\x,0) circle(3.4pt);
    \end{scope}}
  \draw[Qtwo,line width=1pt,dashed] (3.34,0)--(4.25,0)--(5.15,.65)
    (4.25,0)--(5.15,-.65);
  \foreach \x/\y in {4.25/0,5.15/.65,5.15/-.65}
    \path[draw=Qtwo,fill=white,line width=1pt] (\x,\y) circle(2.5pt);
  \draw[Qrule,->,line width=.9pt] (5.75,0)--(7.55,0);
  \node[below=4pt] at (1.6,-1) {$G$};
  \node[below=4pt] at (9.7,-1) {$G_0$};
\end{tikzpicture}
\caption{Deleting leaves preserves $E-F+1=2$. The two marked
vertices of $G_0$ have degree three and each contributes one to
the sum in \eqref{eq:degree}.}
\label{fig:pruning}
\end{figure}
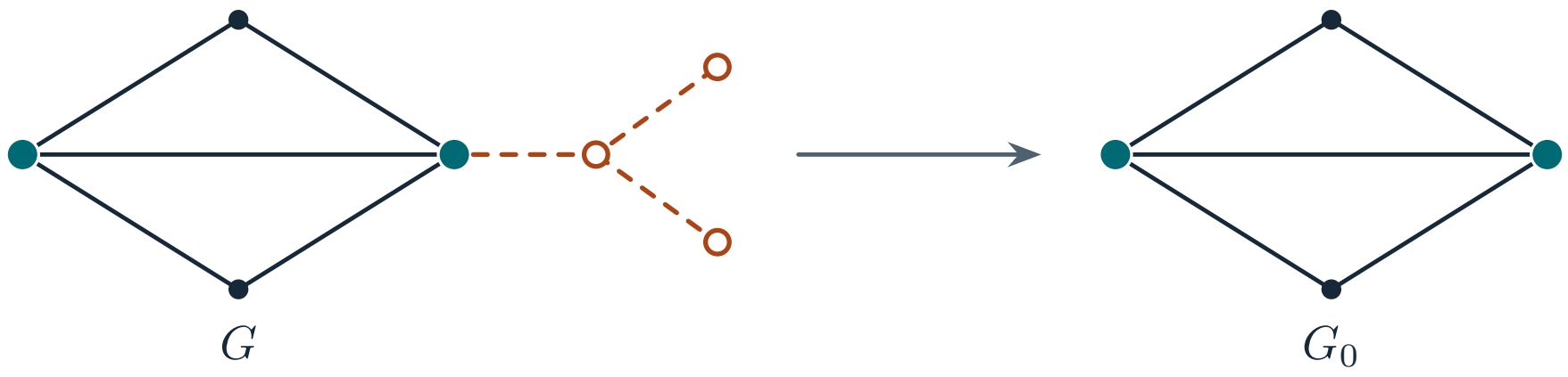

\begin{proof}
By compactness and local finiteness, $\overline D$ meets only finitely
many tile edges. Its boundary meets each such edge in a compact set
of isolated points, by transversality. Hence there are finitely many
crossings. Cutting $D$ along the edges gives the closures of the
components of $D\cap\operatorname{int}T$, which we call pieces.
A single tile $T$ may give rise to several pieces.

Each piece is a closed Jordan disk. Indeed, near a transverse crossing
the intersection $D\cap\operatorname{int}T$ occupies a single sector.
The boundary of $D$ avoids the vertices of $T$, and its corners lie
off $\partial T$. Thus the boundary of the intersection consists of
finitely many pairwise disjoint piecewise smooth Jordan curves.
Identify the open simply connected surface $S$ with the plane.
The sets $S\setminus D$ and $S\setminus\operatorname{int}T$ are connected
and meet outside a compact set, so their union is connected. An inner
boundary curve of any component of the intersection would separate a
hole from the unbounded part of this union. Hence each piece has just
one boundary curve and Lemma~\ref{lem:parent} applies.

Form the dual multigraph $G$ with one node per piece and one edge
for each segment of a tile edge inside $D$, joining the pieces on its
two sides. Paths in $D$ joining interior points of pieces can avoid
the vertices of the tiling and cross its edges transversely, so $G$
is connected. Write $F$ and $E$ for its numbers of nodes and edges,
counting parallel edges separately. Mark the crossings on $\partial D$
or, if there are none, a single auxiliary point. The $B$ marked points
determine $B$ boundary arcs. Euler's formula for the resulting
subdivision of $\overline D$ gives
\begin{equation}\label{eq:cycle}
 1=(N+B)-(E+B)+F=N-E+F,\qquad E-F+1=N.
\end{equation}
For each piece $P$ let $w(P)$ be the weight of its tile and put
$l_P=\len(\partial P\cap\partial D)$. Each open boundary arc belongs
to just one piece, and the tile edges have zero area. Thus
\[
 \sum_P l_P=L(D),\qquad
 \sum_P w(P)\Area(P)=\sum_{T\in\mathcal T}w_T|D\cap T|.
\]

Repeatedly remove a node of degree one together with its unique
remaining edge until no such node remains. Denote the set of removed
pieces by $\mathcal R$ and the remaining graph by $G_0$. Each removal
preserves connectivity and decreases both the edge count and the node
count by one. For $P\in\mathcal R$ take the segment corresponding to
its unique remaining edge at removal as $I_0$ in \eqref{eq:parent}.
All its other interior segments lead to pieces removed earlier.

A segment $I$ joining two removed pieces contributes $-K\ell(I)$ at
the first removal and $+K\ell(I)$ at the second. In \eqref{eq:parent}
the coefficient $K$ is independent of the tile weight, so these terms
cancel exactly. Segments joining removed pieces to surviving ones
contribute only negative terms. Writing $J_0$ for their total length
and summing gives
\begin{equation}\label{eq:forest}
 \sum_{P\in\mathcal R}w(P)\Area(P)
 \le C_0\sum_{P\in\mathcal R}l_P-KJ_0.
\end{equation}

If $N=0$, then $G$ is a tree by \eqref{eq:cycle}. The only surviving
piece $P$ has interior segments of total length $J_0$. Taking
$\mathcal J=\varnothing$ in \eqref{eq:two} and using \eqref{eq:forest}
gives
\[
 \sum_T w_T|D\cap T|
 \le C_0(L(D)-l_P)-KJ_0+H(l_P+J_0)
 \le C_0 L(D),
\]
since $H\le K\le C_0$.

If $N>0$, write $F_0,E_0$ for the numbers of nodes and edges of
$G_0$. Since $E_0-F_0=E-F=N-1\ge0$, the graph still has edges and
its minimum degree is at least two. Each node of degree at least
three contributes at least one to the following sum. Counting both
ends of each edge gives
\begin{equation}\label{eq:degree}
 \#\{x\in G_0:\deg_{G_0}(x)\ge3\}
 \le\sum_{x\in G_0}(\deg_{G_0}(x)-2)=2E_0-2F_0=2N-2 .
\end{equation}
In particular, every surviving node has degree two if $N=1$.
Figure~\ref{fig:pruning} illustrates the case $N=2$.

At each node $P$ of degree two in $G_0$, take the two surviving
segments as $\mathcal J$ in \eqref{eq:two}. The other interior
segments lead to removed pieces. Writing $J_P$ for their total length
gives $w(P)\Area(P)\le H(l_P+J_P)$. Each segment counted by $J_0$ has
only one surviving endpoint in the graph, so
$\sum_{\deg_{G_0}P=2}J_P\le J_0$. At nodes of degree at least three
we use $w(P)\Area(P)\le w_T|T|\le m$. By \eqref{eq:forest} and
\eqref{eq:degree},
\[
 \begin{aligned}
 \sum_T w_T|D\cap T|
 &\le C_0\sum_{P\in\mathcal R}l_P-KJ_0
       +H\sum_{\deg_{G_0}P=2}(l_P+J_P)+2m(N-1)\\
 &\le C_0L(D)-(K-H)J_0+2m(N-1)\\
 &\le C_0L(D)+2m(N-1).
 \end{aligned}
\]
This proves \eqref{eq:weighted} in both cases.
\end{proof}

\FloatBarrier
\subsection{A trace estimate and integral curvature}\label{subsec:trace}

Condition \eqref{eq:cut} concerns whole tiles, whereas the boundary
of a disk may cut a tile into several pieces. To estimate the difference
between the area fractions of a disk in two adjacent tiles, we compare
each fraction with the fraction of their common side inside the disk.

A transverse polygonal disk is a disk with geodesic sides whose
boundary satisfies the transversality conditions of
Lemma~\ref{lem:weighted}. For such a disk set
\[
 x_T=\frac{\Area(D\cap T)}{|T|},\qquad
 y_e=\frac{\len(D\cap e)}{\len(e)},\qquad
 l_T=\len(\partial D\cap\operatorname{int}T).
\]
Here $e$ denotes both a side and the corresponding dual edge.
The fraction $y_e$ is the same on either side of $e$.

\begin{lemma}\label{lem:trace}
For a spherical tile $T$ and any of its sides $e$,
\begin{equation}\label{eq:trace}
 |T|\,|x_T-y_e|\le J l_T,\qquad
 J=\tan\Rs+\frac{1}{2\cos^2\Rs}\frac{2\Rs}{\sin(2\Rs)}.
\end{equation}
This estimate requires no positive lower bound on the altitude or the length of $e$.
\end{lemma}
\begin{proof}
Let $e=AB$ be positively oriented and $P$ its opposite vertex.
Write $c=\len(e)$ and let $X(s)$ parametrize $e$ by arclength.
Choose coordinates compatible with the orientation of $T$. Then
$h=P\cdot(X\times X')$ is positive and constant along this great-circle arc.
The polar form at $P$ vanishes on the two other sides. On $e$ its density is
\begin{equation}\label{eq:density}
 p(s)=\beta_P(X'(s))=\frac{h}{1+P\cdot X(s)}
 \le \frac{h}{2\cos^2\Rs},\qquad \int_0^c p(s)\,\dd s=|T|.
\end{equation}
The bound follows from $1+P\cdot X(s)=2\cos^2(d(P,X(s))/2)$ and
$d(P,X(s))\le2R_*$. The integral identity follows from Stokes' theorem
since $\dd\beta_P$ is the area form and $\beta_P$ vanishes on $AP$ and
$BP$. Set $f=0$ on $AP\cup BP$ and put
\begin{equation}\label{eq:primitive}
 f(X(s))=\int_0^s\bigl(p(t)-|T|/c\bigr)\,\dd t .
\end{equation}
Equation \eqref{eq:density} gives $f(A)=f(B)=0$. Both $p$ and its
mean $|T|/c$ lie in $[0,h/(2\cos^2R_*)]$. Integrating from either
endpoint gives
\[
 \left|p(s)-\frac{|T|}{c}\right|\le\frac{h}{2\cos^2R_*},\qquad
 |f(X(s))|\le\frac{h\min\{s,c-s\}}{2\cos^2 R_*}.
\]

For $Y\in AP$, use $Y\cdot(A\times P)=0$ and
$X(s)=A\cos s+X'(0)\sin s$ to obtain
\[
 \begin{aligned}
 d(X(s),Y)&\ge |X(s)-Y|
 \ge\frac{|(X(s)-Y)\cdot(A\times P)|}{\sin d(A,P)}\\
 &=\frac{h\sin s}{\sin d(A,P)}\ge h\sin s .
 \end{aligned}
\]
Likewise $d(X(s),Y)\ge h\sin(c-s)$ for $Y\in BP$. Put $u=s$ or
$u=c-s$, respectively. For $u>0$, nondegeneracy gives $h>0$ and hence
\[
 \frac{|f(X(s))-f(Y)|}{d(X(s),Y)}
 \le\frac{hu}{2\cos^2R_*\,h\sin u}
 \le\frac{1}{2\cos^2R_*}\frac{2R_*}{\sin(2R_*)}
 =J-\tan R_* .
\]
Indeed, $0<u\le c\le2R_*<\pi$ and $u/\sin u$ is increasing since
$(\sin u-u\cos u)'=u\sin u\ge0$. For $u=0$ both function values vanish.
On $AB$ itself the spherical distance is the absolute difference of the arclength
parameters, and $h\le1$. Thus the bound holds on
all of $\partial T$. By the McShane extension theorem \cite{McShane},
$f$ extends to $T$ with the same Lipschitz constant.

On each piece of $D\cap T$ apply Stokes' theorem only to the smooth
form $\beta_P$. Give each segment $I$ on a side of $T$ the orientation
induced by the positively oriented boundary of its piece. On $e$ this
is the direction from $A$ to $B$, so \eqref{eq:primitive} gives
\[
 \int_I\beta_P=\frac{|T|}{c}\ell(I\cap e)+f(I_+)-f(I_-),
\]
where the subscripts $-$ and $+$ denote the initial and terminal
points. The total length contributed on $e$ is $cy_e$. The increments
of $f$ telescope around each piece, so their sum on the tile edges is
the negative of their sum on the remaining oriented arcs $\sigma$.
A closed arc contributes zero increment. Consequently
\[
 \begin{aligned}
 |D\cap T|-|T|y_e
 &=\sum_\sigma\left(\int_\sigma\beta_P-f(\sigma_+)+f(\sigma_-)\right),\\
 |T|\,|x_T-y_e|
 &\le\sum_\sigma\bigl(\tan R_*+J-\tan R_*\bigr)\ell(\sigma)
 =Jl_T .
 \end{aligned}
\]
Here we used $|\beta_P|\le\tan R_*$ and
$d(\sigma_-,\sigma_+)\le\ell(\sigma)$. This proves \eqref{eq:trace}.
\end{proof}

\Needspace{9\baselineskip}

\begin{proposition}\label{prop:total}
Assume the spherical radius bound and the weighted condition
\eqref{eq:cut} of Theorem~\ref{thm:general}. Put $W=1+3\Lambda$.
For every transverse polygonal disk,
\begin{equation}\label{eq:total}
 A(D)\le 2m(N(D)-1)_++C_*L(D),\qquad
 C_*=W C_0+3\Lambda J .
\end{equation}
\end{proposition}

\begin{proof}
For a finite family of tiles $\mathcal F$ write
\[
 P(\mathcal F)=\sum_{e=TU\in\partial\mathcal F}\min\{|T|,|U|\}.
\]
Applying \eqref{eq:cut} directly to the level sets of $x_T$ and
integrating would produce $m x_T$, with possibly unbounded weight
$m/|T|$. To control this weight put
\[
 p_T=\min\{m,W|T|\},\qquad
 \mathcal B=\{T\in\mathcal F:W|T|<m\}.
\]
Each new boundary edge created by deleting $\mathcal B$ joins a
retained tile to a deleted tile $T$ and has weight at most $|T|$.
Each deleted tile has just three sides, so
\[
 P(\mathcal F\setminus\mathcal B)\le P(\mathcal F)+3\sum_{T\in\mathcal B}|T|.
\]
Apply \eqref{eq:cut} to $\mathcal F\setminus\mathcal B$ and use
$1-W=-3\Lambda$ to obtain
\[
 \begin{aligned}
 \sum_{T\in\mathcal F}(|T|-p_T)
 &=\sum_{T\in\mathcal F\setminus\mathcal B}(|T|-m)
       -3\Lambda\sum_{T\in\mathcal B}|T|\\
 &\le\Lambda P(\mathcal F\setminus\mathcal B)
       -3\Lambda\sum_{T\in\mathcal B}|T|
 \le\Lambda P(\mathcal F).
 \end{aligned}
\]

Take $\mathcal F_t=\{T:x_T>t\}$, $0<t<1$. Since $\overline D$ is
compact and the tiling is locally finite, only finitely many tiles
satisfy $x_T>0$. We may therefore integrate term by term. For each
tile and each edge, respectively, we have
\[
 \begin{aligned}
 \int_0^1\mathbf{1}_{\{T\in\mathcal F_t\}}\,\dd t&=x_T,\\
 \int_0^1\mathbf{1}_{\{e\in\partial\mathcal F_t\}}\,\dd t
 &=\int_0^1\left|\mathbf{1}_{\{x_T>t\}}-\mathbf{1}_{\{x_U>t\}}\right|\,\dd t
 =|x_T-x_U|\qquad(e=TU).
 \end{aligned}
\]
For a common side $e=TU$, comparison with $y_e$ and \eqref{eq:trace}
give
\[
 \begin{aligned}
 \min\{|T|,|U|\}\,|x_T-x_U|
 &\le |T|\,|x_T-y_e|+|U|\,|x_U-y_e|\\
 &\le J(l_T+l_U).
 \end{aligned}
\]
The sum is now over the dual graph of whole tiles. Each unoriented
edge is counted once, with parallel edges counted separately. Each
tile has three sides and only finitely many points of $\partial D$
lie on tile edges. Hence
\[
 \sum_{e=TU}(l_T+l_U)=\sum_T\sum_{e\subset\partial T}l_T
 =3\sum_Tl_T=3L(D).
\]
Combining these identities yields
\begin{align}
 \sum_T (|T|-p_T)x_T
 &\le \Lambda\int_0^1 P(\mathcal F_t)\,\dd t\notag\\
 &=\Lambda\sum_{e=TU}\min\{|T|,|U|\}\,|x_T-x_U|\notag\\
 &\le \Lambda J\sum_{e=TU}(l_T+l_U)=3\Lambda J L(D).\label{eq:layer}
\end{align}
Put $w_T=p_T/(W|T|)$. Since $p_T\le W|T|$ and $p_T\le m$, we have
$0\le w_T\le1$ and $w_T|T|\le m/W$. By Lemma~\ref{lem:weighted}
with $m/W$ in place of $m$,
\[
 \begin{aligned}
 \sum_T p_Tx_T
 &=W\sum_Tw_T|D\cap T|
 \le W\left(\frac{2m}{W}(N(D)-1)_++C_0L(D)\right)\\
 &=2m(N(D)-1)_++WC_0L(D).
 \end{aligned}
\]
Adding \eqref{eq:layer} gives \eqref{eq:total}, since
\[
 A(D)=\sum_T|T|x_T=\sum_Tp_Tx_T+\sum_T(|T|-p_T)x_T
 .
\]
\end{proof}

When $\Lambda=0$ we have $C_*=C_0$. In the Euclidean case each side
has length at most $2R_0$, so $|T|\le(2R_0)^2/2=2R_0^2$.
Take $m=2R_0^2$ and apply \eqref{eq:weighted} with all weights one
to obtain \eqref{eq:total} with $C_*=5R_0$.

We now apply the area estimate to a finite union of disks.
Let $U=\bigcup_{j=1}^s D_j$ be a finite union of transverse polygonal
disks with pairwise disjoint closures. Write $N_j=N(D_j)$, so that
$N(U)=\sum_jN_j$. If $p$ components contain vertices, then
\[
 \sum_j(N_j-1)_+=\sum_{N_j>0}(N_j-1)=N(U)-p\le(N(U)-1)_+,
\]
since $p\ge1$ for $N(U)>0$ and $p=0$ for $N(U)=0$. Area and boundary
length are additive here, so summing \eqref{eq:total} gives
\[
 A(U)-C_*L(U)\le2m(N(U)-1)_+.
\]
In the spherical case take $k=1$ and use $d,\Delta$ from
\eqref{eq:deficit}. In the Euclidean case take $k=0$, $d=2\pi(q-1)$
and $\Delta=0$. In both cases $d>2km$. Summing over the vertices
of the entire union gives
\[
 \begin{aligned}
 \nu(U):=\sum_{v\in U}(\Theta_v-2\pi)
 &\ge dN(U)-\sum_{v\in U}\bigl(d-(\Theta_v-2\pi)\bigr)_+\\
 &\ge dN(U)-\Delta.
 \end{aligned}
\]
If $N(U)>0$, then
\[
 \frac d{2m}\bigl(A(U)-C_*L(U)\bigr)
 \le d(N(U)-1)\le\nu(U)+\Delta-d .
\]
If $N(U)=0$, the left side is nonpositive and $\nu(U)=0$. Thus in
either case
\[
 \frac d{2m}\bigl(A(U)-C_*L(U)\bigr)\le\nu(U)+(\Delta-d)_+.
\]
Rearranging gives
\[
 kA(U)-\nu(U)
 \le(\Delta-d)_+-\left(\frac d{2m}-k\right)A(U)+\frac{dC_*}{2m}L(U).
\]
Replacing the length coefficient by its maximum with $2$ gives
\begin{equation}\label{eq:curv-bound}
 kA(U)-\nu(U)\le 2\pi-\delta-aA(U)+bL(U),
\end{equation}
where
\begin{equation}\label{eq:choice}
 a=\frac{d}{2m}-k>0,\qquad b=\max\left\{2,\frac{d C_*}{2m}\right\},
 \qquad \delta=2\pi-(\Delta-d)_+>0 .
\end{equation}
In particular the constant term is independent of the number of components.

\subsection{A distance weight near the critical radius}

We first verify \eqref{lipmu} for the entire range $1<q\le3$.
Writing $x=(3-q)/2$, we have
$\mu-\eps=\arcsin(\tan(\pi x/3)/\sqrt3)$.
The lower bound follows from $\tan y,\arcsin y\ge y$ on their respective
intervals. Convexity on $0\le x\le1$ gives $\tan(\pi x/3)\le\sqrt3\,x$
and $\arcsin x\le\pi x/2$, proving the upper bound.

Suppose the tiles are spherical and satisfy \eqref{eq:hyp} with
$11/4\le q\le3$ and $0<\eps<b(q)$. Set
\[
 \eta=3-q,\qquad \mu=\pi/2-b(q)+\eps,\qquad
 H=\cot\mu,\qquad m=(\pi-\eps)(q-1).
\]
In this subsection assume $\mu\le1/100$. Then $H\le1/\mu$, $\eps\le\mu$ and
\begin{equation}\label{mu}
 \mu-\eps=\arcsin\!\left(\frac{\tan(\pi\eta/6)}{\sqrt3}\right)
 \ge\frac{\pi\eta}{6\sqrt3}.
\end{equation}
Lemma~\ref{lem:trianglearea} and \eqref{eq:kappa} give $|T|\le m$
for every tile, and $m\ge7(\pi-1)/4>\pi+1/2$.

Write $n_v$ for the degree of a vertex in the entire triangulation,
counting incident edges with multiplicity. Since every face angle is
less than $\pi$, we have $n_v\ge6$. Let $\mathcal B$ consist of the
vertices of degree at least seven together with all their neighbors.
Define
\begin{equation}\label{F}
 \begin{gathered}
 d(x)=\dist(x,\mathcal B),\qquad w(x)=1+\frac1{\mu+d(x)},\\
 F(\gamma)=\int_\gamma w\,\dd s,\qquad F_D=F(\partial D),\qquad
 \nu_{\mathcal B}(D)=\sum_{v\in D\cap\mathcal B}\Theta_v .
 \end{gathered}
\end{equation}
If $\mathcal B$ is empty, take $d=+\infty$ and $w=1$. We use $c,C$
for positive absolute constants whose values may vary.

We first describe the geometry away from $\mathcal B$. At a vertex
of degree six the six deficits from $\pi$ are positive and their sum
is at most $2\pi\eta$. For a face at this vertex use the notation of
Section~\ref{sec:area}, with $H_T=\cos R(T)\ge\sin\mu\ge2\mu/\pi$.
Write $\theta_v$ for its spherical angle at $v$. If $x_j$ is the
chord angle opposite either incident side, then
\[
 \phi_{H_T}(x_j)\le\pi-\theta_v\le2\pi\eta
 \le12\sqrt3\,\mu<\pi/4.
\]
Consequently $x_j<\pi/2$ and $\tan x_j\le\tan(12\sqrt3\,\mu)/H_T\le C$.
There is an absolute $\delta_0>0$ such that $x_j\le\pi/2-\delta_0$,
so the side length $\ell_j$ satisfies
$\sin(\ell_j/2)=\sin R(T)\sin x_j\le\cos\delta_0$.
In particular both endpoints of every edge longer than $\pi-2\delta_0$
belong to $\mathcal B$.

If all three vertices have degree six, then
$2\delta_0\le x_i\le\pi/2-\delta_0$ for every $i$. Also
$|T|\ge2\pi-6\pi\eta>\pi$, so $R(T)$ is bounded away from zero by
\eqref{eq:M}. All three sides are thus bounded away from both $0$
and $\pi$. The distance of each vertex to the opposite closed side
is bounded below as well. Indeed the parameters $R,x_1,x_2,x_3$
lie in a compact set on allowing $R=\pi/2$, and the minor arcs
depend continuously on their endpoints. Even in the limiting great
circle each such arc avoids the opposite vertex, since $2x_i<\pi$.
For $v\notin\mathcal B$ these estimates hold throughout its six
incident faces. A path leaving their union must reach an opposite
side or another vertex. Before that time the radial distance from
$v$ in the incident faces is continuous and changes by at most the
path length. Thus for some absolute $r_*>0$, $B_S(v,4r_*)$ lies in
this star and contains no other vertex. In particular the only
vertices in $\{d<4r_*\}$ belong to $\mathcal B$.

\begin{lemma}\label{charge}
For every transverse polygonal Jordan disk $D$, with
$\nu(D)=\sum_{v\in D}(\Theta_v-2\pi)$, one has
\begin{equation}\label{ac}
 \nu(D)-A\ge c\left(\frac{\eps}{\mu}A+
             \min\{A,\sqrt A\}+\nu_{\mathcal B}(D)\right)-C F_D .
\end{equation}
In particular the middle term in parentheses is $\sqrt A$ for
$A\ge\pi/2$.
\end{lemma}

\begin{proof}
Cut $D$ along the tile
edges as in the proof of Lemma~\ref{lem:weighted}. The pieces are closed
Jordan disks. Their dual multigraph is connected and has cycle rank
$N=N(D)$ by \eqref{eq:cycle}. Each segment of a tile edge in $D$
gives a separate dual edge. The pieces around an interior vertex form
a cycle in their circular order. In particular, no segment incident
to an interior vertex can be removed by deleting leaves.

Fix a sufficiently small absolute $0<\xi\le1/100$. If $F_D\ge\xi$, place $\lceil2F_D/\xi\rceil$ marks
on $\partial D$ at equal intervals of $F$-length. Shift the marks
simultaneously in this parametrization to avoid the finitely many
crossings and corners. If $F_D<\xi$, place no marks. The number $M$
of marks is at most $3F_D/\xi$, and every unmarked arc has $F$-length
at most $\xi$. Repeatedly delete an unmarked piece of degree one and
its unique remaining edge until no such piece remains. Write $G_0$
for the resulting connected graph.

Each component of the deleted forest was attached to $G_0$ by a single
segment $I$. Both endpoints of $I$ belong to $\partial D$ by the cycle
observation above. On either side of this chord the pieces are connected
in the dual graph, and only the edge corresponding to $I$ joins the two
sides. Thus the tree occupies a disk bounded by $I$ and an unmarked arc
$\gamma\subset\partial D$. The disk contains no tile vertex in its
interior. These outer arcs have disjoint interiors for different trees.
Develop the pieces of this disk successively onto the sphere, placing
adjacent pieces on opposite sides of each common chord. Since the dual
graph is a tree and there are no interior vertices, this gives a
consistent oriented development. It preserves the lengths of boundary
arcs even if the images overlap. In particular $I$ develops to a
short great-circle arc of length less than $\pi$. Its endpoints are
joined by the developed image of $\gamma$, so $\ell(I)\le\ell(\gamma)$.
The same comparison applies to every rooted subtree.
For $p(y)=\min\{1,\mu+d(y)\}$ we have $p$ $1$-Lipschitz and $w\ge1/p$.
Thus for every arc $\gamma$ of length $s$ starting at $y$,
\begin{equation}\label{arc}
 F(\gamma)\ge\int_0^s\frac{\dd r}{p(y)+r}
     =\log\left(1+\frac{s}{p(y)}\right),\qquad F(\gamma)\ge s .
\end{equation}

We claim that the total area of the tree is at most $Cs^2$, where
$s=\ell(\gamma)\le\xi$. Direct the tree towards $I$.
Each chord leading to a child is no longer than the outer arc of
the corresponding subtree. For each piece, these arcs and its own
portion of $\gamma$ have disjoint interiors and total length at most
$s$. Including the chord towards the parent gives a perimeter at most
$2s$. On the sphere, the boundary of the piece lies in the cap of
radius $s$ about any of its boundary points. The piece itself lies in
that cap. Otherwise it would contain the entire complement of the cap
and have area greater than $2\pi$.

Every piece meets $\gamma$, since every endpoint of a chord in
the tree lies there. Hence in the development just constructed, each
piece lies within distance $s$ of a point on the developed arc. The
whole image lies in the cap of radius $2s$ about the image of one
endpoint of $\gamma$. With this center as pole, the primitive
in \eqref{eq:form} satisfies
\[
 \omega=(1-\cos r)\,\dd\phi,\qquad |\omega|=\tan(r/2)\le Cs
\]
on the cap. Apply Stokes' formula on each piece. The integrals along
the interior chords cancel, leaving an area bound of
$Cs(\ell(I)+s)\le 2Cs^2$. By \eqref{arc}, $s\le C F(\gamma)$.
Summing over the trees bounds their total area by $C F_D$.

If $G_0$ consists of a single node, then $N=0$. In the presence of a
mark the remaining piece has area at most $2\pi\le C F_D$. If there
are no marks, apply the same tree argument to the whole graph with
any piece as root and with $\partial D$ in place of $\gamma$.
This gives $A\le CL^2\le C F_D$. Thus \eqref{ac} holds in both cases,
since $\min\{A,\sqrt A\}\le A$ and $\eps/\mu\le1$. We may assume that $G_0$ has an edge.

On the boundary of each surviving piece $P$, replace every chord
leading to a deleted tree by the corresponding outer arc. Let $F_P$
be the sum of the $F$-lengths of all the resulting arcs on $\partial D$,
including the original arcs of $P$ there. Then $\sum_{P\in G_0}F_P=F_D$.
Between two consecutive surviving segments the intervening arc, after
replacement, is a single boundary arc, possibly reduced to a point.
Indeed, each crossing on $\partial D$ is the endpoint of exactly
one interior segment. Replacing a chord by the arc on its deleted
side preserves the cyclic order of endpoints. The original boundary
arcs and all replacement arcs have disjoint interiors. Thus the
intervening arc is unmarked if $P$ is unmarked, and its length
before replacement is at most its length afterwards.

Write $d_P$ for the degree of $P$ in $G_0$. Suppose $P$ is unmarked
and $d_P=2$. Choose a vertex $Z$ of the tile incident to the sides
supporting both surviving segments. If the two sides coincide, either
endpoint will do. With pole $Z$, the form $\omega$ vanishes on both
segments. For a nontrivial intervening arc let $y$ be an endpoint on
one of these radial segments, and let $r$ be spherical distance to $Z$.
We have $\pi-r(y)\ge c\,p(y)$. Indeed, on a side of length
at most $\pi-2\delta_0$ this follows from $p\le1$. On a longer
side the other endpoint belongs to $\mathcal B$, so
$d(y)\le\pi-r(y)$ and $\pi-r(y)\ge2\mu$ by the diameter bound.
If the replacement arc has $F$-length $f\le\xi$, then \eqref{arc}
bounds the original length by $(e^f-1)p(y)\le2f p(y)$.
Choosing $2\xi\le c/2$ ensures $\pi-r\ge c\,p(y)/2$ along the
original arc. Thus $|\omega|=\cot((\pi-r)/2)\le C/p(y)$, and its
integral along that arc is bounded in absolute value by $Cf$.
This proves
\begin{equation}\label{deg2}
 |P|\le C F_P .
\end{equation}
For an unmarked piece of degree three, select any surviving segment
$I$ and take the other two as radial segments. Each of the at most
three intervening arcs has an endpoint on a radial segment, so their
total contribution is at most $C\xi$. Since $|\omega|\le1/\mu$ on $I$,
\begin{equation}\label{long}
 |P|\le C\xi+\ell(I)/\mu,\qquad
 |P|\ge\pi\ \Longrightarrow\ \ell(I)\ge\mu
\end{equation}
upon taking $C\xi\le1$. If the three vertices of the tile have
degree six and $|P|\ge\pi$, then in fact $\ell(I)\ge c$.
To see this, each endpoint of $I$ is joined to a radial segment
by an arc of length at most $\xi$, possibly zero. On those segments
$r\le\pi-2\delta_0$. For $\xi\le\delta_0/2$ and
$\ell(I)\le\delta_0/2$ we have $r\le\pi-\delta_0$ along $I$,
giving $|P|\le C\xi+C\ell(I)$. The alternative
$\ell(I)>\delta_0/2$ already gives the assertion.
All restrictions on $\xi$ here are absolute and independent of the
number of marks.

Let $\lambda_1$ count the surviving leaves. They are all marked,
so $\lambda_1\le M$. Put $\mathcal H=\{P\in G_0:d_P\ge3\}$ and
\[
 D_0=\sum_{P\in\mathcal H}(d_P-3),\qquad
 W=D_0+\#\{P\in G_0:d_P=3,\ |P|<\pi\}.
\]
Call a piece good if it is unmarked, has degree three and has area at
least $\pi$. Pruning preserves the cycle rank. Since
$\sum_{P\in G_0}(d_P-2)=2N-2$, we have
\begin{equation}\label{degree}
 \#\mathcal H=2N-2+\lambda_1-D_0,\qquad
 \sum_{P\in\mathcal H}d_P=6N-6+3\lambda_1-2D_0 .
\end{equation}
Each piece of $\mathcal H$ contributes at most $m$, with a saving of
at least $1/2$ for each piece of degree three and area less than $\pi$.
Each unit of $D_0$ reduces the count of pieces by one. Hence
\[
 \sum_{P\in\mathcal H}|P|
 \le m(2N-2+\lambda_1-D_0)-(W-D_0)/2.
\]
The marked pieces outside $\mathcal H$ have total area at most $2\pi M$.
Using \eqref{deg2} and the bound for the deleted forest gives
\begin{equation}\label{save}
 A\le2m(N-1)-W/2+C F_D .
\end{equation}
For $N\le1$ we get $A\le CF_D$. Also
$\nu_{\mathcal B}(D)\le \nu(D)+2\pi N\le C\nu(D)$, proving
\eqref{ac} in this case. Suppose henceforth that $N\ge2$.

For an interior vertex $v$, let $n_v$ be the number of pieces around
$v$ and $k_v$ the number of these in $\mathcal H$. If $k_v=0$, the
entire connected graph $G_0$ would be the cycle around $v$, contrary
to $N\ge2$. A piece of degree two contains at most one interior vertex.
Indeed each such vertex requires two incident surviving segments, and
at most one segment of a given tile can join the two vertices.

For $P\in\mathcal H$ let $h_P$ count the interior vertices belonging
to $P$. Define
\[
 B_0=\sum_{P\in\mathcal H}(d_P-h_P),\qquad
 T_0=\sum_{k_v\ge7}(k_v-6),\qquad u=\#\{v:k_v\le5\}.
\]
At each interior vertex of $P$ there are exactly two incident
surviving segments. Thus $2(d_P-h_P)$ counts, with multiplicity, the
endpoints of surviving segments of $P$ on $\partial D$. In particular
$B_0\ge0$. Since $\sum_{P\in\mathcal H}h_P=\sum_v k_v$ and $k_v\ge1$,
\eqref{degree} gives
\begin{equation}\label{balance}
 5u\ge\sum_{k_v\le5}(6-k_v)=6-3\lambda_1+2D_0+B_0+T_0 .
\end{equation}
If $k_v=6<n_v$, a piece $P\in\mathcal H$ and a piece of degree two
are consecutive around $v$. Their shared segment must end on
$\partial D$, since otherwise the piece of degree two would contain
two interior vertices. The endpoint count therefore gives $d_P>h_P$.
Each $P$ contains at most three such vertices $v$. Consequently
$\#\{v:k_v=6<n_v\}\le3B_0$.

Let $V_g$ consist of the interior vertices with $n_v=k_v=6$ incident
only to good pieces. Put $N_g=\#V_g$ and $N_b=N-N_g$. At most
$3(M+W)$ interior vertices are incident to a marked piece or to a
piece in $\mathcal H$ that is not good. By \eqref{balance},
\begin{equation}\label{countbad}
 N_b\le u+T_0+3B_0+3(M+W)\le C(u+M+W).
\end{equation}

Consider a vertex with $k_v\le5$, excluding the at most $3(M+W)$
vertices just counted. Its pieces of degree two account for an angle
of at least $2\pi q-5\pi\ge\pi/2$ at $v$. Split these pieces into
maximal consecutive strings around $v$. In each piece the boundary
arc complementary to the two radial segments joins their far endpoints.
Both far endpoints are on $\partial D$, since the piece cannot
contain a second interior vertex. Consecutive pieces have the same
far endpoint on their common radial segment. The replacement arcs
therefore concatenate in boundary order without sharing interior
points. A maximal string has a good piece at either end, since
$k_v\ge1$ and we have excluded the vertices incident to a piece of
$\mathcal H$ that is not good.

Let $y$ be the initial point of this arc and $r_0$ its radial distance
from $v$. The first radial segment also belongs to a good piece, so
$r_0\ge\mu$ by \eqref{long}. We claim
\[
 p(y)\le C\min\{r_0,\pi-r_0\}.
\]
The bound by $C(\pi-r_0)$ was proved for radial endpoints above.
If $v\in\mathcal B$, then $p(y)\le\mu+r_0\le2r_0$.
Otherwise the adjacent good piece lies in a tile all of whose
vertices have degree six, so the strengthened version of
\eqref{long} gives $r_0\ge c$. This proves the claim.
If the $F$-length $f$ of the concatenated replacement arcs is at
most a sufficiently small absolute $f_*>0$, their total length before
replacement is bounded by $2f p(y)$ by \eqref{arc}. Radial distance
from $v$ is continuous along the original arcs and varies by at most
their length. Hence
\[
 \min\{r,\pi-r\}\ge\tfrac34\min\{r_0,\pi-r_0\},\qquad
 \sin r\ge\min\{r_0,\pi-r_0\}/\pi .
\]
For the angular variation we use the original arc in each tile.
It joins the two radial sides within the sector at $v$ and avoids
both poles by the preceding bound. Its continuous polar angle thus has
total variation at least the angle at $v$. The polar length element bounds the sum of
the angles over this string by $Cf$. If any string has $f>f_*$,
the total $F$-length at $v$ is at least $f_*$. Otherwise summing gives
a positive absolute lower bound since the angles sum to at least $\pi/2$.
Each piece of degree two belongs to the cycle of at most one interior
vertex. Thus no arc is charged twice, and \eqref{countbad} yields
\begin{equation}\label{nb}
 u\le3(M+W)+C F_D,\qquad N_b\le C(W+F_D).
\end{equation}

Put $E=\nu(D)-2\pi(q-1)N\ge0$ and $Z=W+F_D$. By
\eqref{balance}, \eqref{nb} and $\lambda_1\le M$ we have
$B_0+T_0+N_b\le CZ$. The number of vertices in $D\cap\mathcal B$
outside $V_g$ is at most $N_b$. Each $v\in V_g\cap\mathcal B$ has
a neighbor of degree at least seven. A piece incident to $v$ along
that edge belongs to $\mathcal H$ and either has $h_P<3$ or contains
this neighbor as an interior vertex. There are at most $B_0$ pieces
of the first kind. Indeed, a piece here has degree three, so if $h_P=3$ then its
six segment endpoints, with multiplicity, already occur at the three
interior vertices and it contains the entire shared edge.
The number of the second kind is at most
$\sum_{v\in D,\,n_v\ge7}k_v\le6N_b+T_0$. Each such piece has at
most three vertices. Since $E=\sum_{v\in D}(\Theta_v-2\pi q)$, we get
\[
 \#(D\cap\mathcal B)\le CZ,\qquad
 \nu_{\mathcal B}(D)\le 2\pi q\,\#(D\cap\mathcal B)+E\le CZ+E .
\]

Let $f_0$ count the pieces of $\mathcal H$ containing three vertices
of $V_g$. Counting incidences with $V_g$ gives
$6N_g\le2\#\mathcal H+f_0$, so by \eqref{degree}
\[
 \begin{gathered}
 f_0\ge2N_g-4N_b+4-2\lambda_1+2D_0,\\
 \#\mathcal H-f_0\le CZ,\qquad N\le C(f_0+Z).
 \end{gathered}
\]
Each of the $f_0$ pieces is good and has $d_P=h_P=3$. All its
surviving segments therefore have both endpoints at tile vertices.
They form the entire triangular boundary, which is already a Jordan
curve, so this piece is the full tile. Across each boundary edge
of the union of these tiles the adjacent piece belongs to
$\mathcal H$ since it meets $V_g$. It is not counted by $f_0$.
The number $b_0$ of boundary edges thus satisfies
$b_0\le3(\#\mathcal H-f_0)\le CZ$.

We give a direct count for the full tiles, using only $n_v\ge6$.
For any finite union of tiles the boundary edges have even degree at
every vertex. Split them into edge-disjoint simple circuits, allowing
initially two distinct parallel edges. Each circuit encloses a finite
triangulated disk by local finiteness on the topological plane.
These disks cover the selected tile interiors. Indeed, modulo two the
sum of their face chains has the same boundary as the selected tiles.
The difference is a finite two-cycle, hence zero by connectedness of
the dual graph and noncompactness.

A disk bounded by a simple circuit of $b$ edges contains at most $b^2/6$
tiles. To see this, let $i$ be the number of interior vertices and $f$
the number of tiles. Euler's formula gives $f=2i+b-2$. The number of
incidences of boundary vertices with tiles of the disk is at least $b$
and at most $3f-6i=3b-6$. Thus $b\ge3$, ruling out parallel edges.
If $b=3$, each boundary vertex belongs to just one tile of the disk,
so the disk is a single triangle.

We now induct on $f$. A chord splits the disk into two smaller disks
with $b_1+b_2=b+2$ and $b_j\ge3$. For $b=4$ these are two triangles.
For $b\ge5$ use $b_1^2+b_2^2\le9+(b-1)^2\le b^2$.
Without a chord, if the disk is not a single triangle, exactly $b$ tiles
have two boundary vertices. If $r$ tiles have one, then
$2b+r\le3b-6$, so $r\le b-6$. Delete all tiles touching the boundary.
Every new boundary edge lies opposite the sole boundary vertex of
a deleted tile. Hence the remaining tiles have at most $r$ boundary
edges in total. Their boundary circuits lie strictly inside the original
disk. Applying the covering argument and induction to those circuits gives
\[
 f\le b+r+r^2/6\le b^2/6 .
\]
Applying this bound to the circuits of the $f_0$ tiles, of lengths $l_j$
in edges, yields $f_0\le\sum_j l_j^2/6\le b_0^2/6\le CZ^2$.
It follows from \eqref{save} that $A\le C(N+F_D)\le C(Z^2+Z)$.
For $Z\le1$ use $A\le CZ$, and for $Z\ge1$ use $\sqrt A\le CZ$.
Thus $\min\{A,\sqrt A\}\le CZ$.

We retain the dependence on the radius gap by a second count.
Each of the $f_0$ tiles retains its three full angles.
The sum of the three deficits from $\pi$ is therefore
$2\pi-|T|\ge2\pi-m=\pi\eta+(q-1)\eps$.
At any vertex of $V_g$ the sum of the six deficits is at most
$6\pi-2\pi q=2\pi\eta$. All deficits are nonnegative, so
\[
 2\pi\eta N_g\ge
 \bigl(\pi\eta+(q-1)\eps\bigr)(2N_g-4N_b-2\lambda_1).
\]
Canceling $2\pi\eta N_g$ gives
$(q-1)\eps N_g\le(\pi\eta+(q-1)\eps)(2N_b+\lambda_1)$.
Since $q-1\ge7/4$, \eqref{mu} and \eqref{nb} imply
\begin{equation}\label{epsN}
 \eps N\le C(\eta+\eps)(N_b+\lambda_1)\le C\mu(W+F_D).
\end{equation}
Since $A\le C(N+F_D)$, this gives $(\eps/\mu)A\le CZ$.
Finally \eqref{save} yields
\[
 \nu(D)-A\ge E+W/2-C F_D .
\]
The three terms in parentheses in \eqref{ac} have sum at most
$C(W+F_D)+E$. Choosing $c$ sufficiently small and increasing the
boundary constant proves \eqref{ac}.
\end{proof}

\section{Inner parallel sets and isoperimetric inequalities}
\label{sec:parallels}

Write $k\in\{0,1\}$ for the curvature of the faces and
$\nu=\sum_v(\Theta_v-2\pi)\delta_v$ for the nonnegative measure of
angle excess. We say that \eqref{eq:curv-bound} holds if it holds for
every finite nonempty union $U$ of transverse polygonal Jordan disks
with pairwise disjoint closures.
Here $A$ denotes area, $L$ denotes total boundary length,
$0<\delta\le 2\pi$, $a>0$, and $b\ge 2$. The constant $2\pi-\delta$
occurs once for the entire union. This matters because an inner
parallel set of a disk can have several components.

\begin{proposition}\label{prop:parallel}
Assume $\nu\ge0$ and \eqref{eq:curv-bound}. Let $\alpha,\beta>0$ satisfy
$\alpha\beta=a$ and $\beta-\alpha=b$. For every relatively compact
Jordan disk $D$ with rectifiable boundary, set $A=A(D)$, $L=L(D)$
and $r=\max_{x\in\overline D}d_S(x,\partial D)$. Then
\begin{align}
 L&\ge \alpha A+\frac{\delta}{\beta}(1-e^{-\beta r}),
       \label{eq:parallel-linear}\\
 L^2&\ge 4\pi A-k A^2,\label{eq:parallel-bol}\\
 A&\le L\,\frac{e^{\beta r}-1}{\beta}.\label{eq:parallel-collar}
\end{align}
In particular,
\begin{equation}\label{eq:parallel-large}
 A\ge\pi\quad\Longrightarrow\quad L\ge\alpha A+\frac{\delta}{2\beta}.
\end{equation}
The quadratic bound \eqref{eq:parallel-bol} holds under the sole
angle condition $\nu\ge0$, independently of \eqref{eq:curv-bound}.
\end{proposition}

\Needspace{12\baselineskip}
\subsection{Approximation by transverse polygons}

\begin{lemma}\label{lem:parallel-approx}
Every disk $D$ as in Proposition~\ref{prop:parallel} admits transverse
polygonal Jordan disks $D_j$ whose closures and boundaries converge
in Hausdorff distance to $\overline D$ and $\partial D$, respectively,
with
\[
 A(D_j)\longrightarrow A(D),\qquad
 r(D_j)\longrightarrow r(D),\qquad
 \limsup_{j\to\infty}L(D_j)\le L(D).
\]
If $\partial D$ avoids the original vertices, then
$D_j\cap V(\mathcal T)=D\cap V(\mathcal T)$ and hence
$\nu(D_j)=\nu(D)$ for all large $j$. For finitely many disks with disjoint closures the
approximations can also be taken with disjoint closures.
\end{lemma}

\begin{proof}
The simply connected noncompact surface $S$ without boundary is
homeomorphic to the plane. By the Jordan--Schoenflies theorem
\cite{Thom} choose a homeomorphism
$\Phi:\C\to S$ taking $\D$ onto $D$. For $0<\eta<1/2$ work in the
annulus $\Phi(\{1-\eta<|z|<1+\eta\})$. We construct a closed
polygonal path there of winding number one about $\Phi(0)$, measured
in the $\Phi$ coordinates, and of length at most $L(D)+\eta$.

Only finitely many vertices lie on $\partial D$. Around each of them
replace a sufficiently short subarc by a detour in a punctured cone
chart. Two short radial segments and part of a small concentric circle
have arbitrarily small total length since each cone angle is finite.
The replacements take place in disks contained in the annulus and
preserve the winding number. Subdivide the resulting curve into at least four arcs in small
convex regular charts with compact closure in the vertex-free part
of the annulus. Join successive endpoints by geodesic chords there.
The charts can be chosen so small that the chords minimize distance
also in $S$, by first working in larger regular charts. These chords do not
increase length. Move each node in a small disk contained in the
overlap of its two adjacent charts. The chords move continuously
in their respective convex charts, giving a homotopy in the annulus
that preserves the winding number. By continuity of length, we can
use the remaining length allowance to ensure that the nodes avoid the
edges, the segments avoid the vertices and cross the edges transversely,
and self-intersections are transverse double points off the edges.
To see the density of such choices, cover the original chords by
finitely many smaller regular charts and subdivide their parameter
intervals so that each subarc stays in its chart under small variations.
After development, the supporting lines in Euclidean or central projection
coordinates vary with their endpoints. Coincidence of two lines,
incidence with a nonadjacent node, and concurrence of three lines
away from the prescribed nodes are proper incidence conditions, since
moving one free endpoint breaks each incidence. Only finitely many
local comparisons are necessary, by compactness of the parameter
intervals and local finiteness of the tiling. The resulting transverse
crossings are isolated and finite.

Split the path at its crossings into simple polygonal cycles. Their
winding numbers add to one, so at least one cycle surrounds $\Phi(0)$.
Its length is at most the length of the path. Its interior contains
$\Phi(\{|z|\le 1-\eta\})$ and lies in $\Phi(\{|z|<1+\eta\})$.
Each radial segment across the annulus meets the cycle. Thus as
$\eta\downarrow0$ both Hausdorff convergences follow from uniform
continuity of $\Phi$ on $\{|z|\le 2\}$. Write $D_j$ for the resulting disks along a
sequence $\eta_j\downarrow0$, and denote Hausdorff distance by $d_{\rm H}$.
The triangle inequality gives
$|d_S(x,\partial D_j)-d_S(y,\partial D)|\le d_S(x,y)+d_{\rm H}(\partial D_j,\partial D)$.
In each closed disk take a point maximizing the distance to its
boundary and a nearest point to it in the other closed disk. This gives
\[
 |r(D_j)-r(D)|
 \le d_{\rm H}(\overline D_j,\overline D)+d_{\rm H}(\partial D_j,\partial D).
\]
The annuli have area tending to zero since a
rectifiable curve has zero area. If the boundary avoids vertices,
the annuli eventually contain none by local finiteness. Finally,
the enlarged disks for a finite family with disjoint closures have
disjoint closures for sufficiently small $\eta$.
\end{proof}

Let $U$ be a finite union of rectifiable Jordan disks with disjoint
closures, with $\partial U$ disjoint from the original vertices.
Apply Lemma~\ref{lem:parallel-approx} to the components and denote the
union of the approximating disks by $U_j$. Then $\nu(U_j)=\nu(U)$ for
all large $j$. Adding the areas and perimeters over the finitely many
components gives $A(U_j)\to A(U)$ and $\limsup_j L(U_j)\le L(U)$.
Applying \eqref{eq:curv-bound} to $U_j$ and taking the upper limit gives
\[
 kA(U)-\nu(U)\le 2\pi-\delta-aA(U)+b\limsup_j L(U_j)
 \le 2\pi-\delta-aA(U)+bL(U).
\]

The same approximation extends \eqref{ac} in Lemma~\ref{charge} to
rectifiable Jordan disks with boundary disjoint from $V$.
Parametrize the approximating boundaries at constant speed on $[0,1]$.
By equicontinuity and compactness, a subsequence converges uniformly.
By Hausdorff convergence, the limiting curve has image $\partial D$,
so its length is at least $L$. By lower semicontinuity of length,
\[
 L\le\len(\gamma)\le\liminf_jL(D_j)\le\limsup_jL(D_j)\le L
\]
along this subsequence, where $\gamma$ denotes the limiting parametrization.
Since $\Lip(\gamma)\le L$, the speed is $L$ almost everywhere.
The length formula in regular charts then gives multiplicity one
almost everywhere on $\partial D$.
Writing $\gamma_j$ for the parametrizations, we have by continuity of the weight
\[
 F_{D_j}=L(D_j)\int_0^1w(\gamma_j(s))\,\dd s
 \ \longrightarrow\ L\int_0^1w(\gamma(s))\,\dd s=F_D .
\]
The areas converge and both vertex sums $\nu,\nu_{\mathcal B}$ are eventually unchanged.
Passing to the limit in \eqref{ac} along this subsequence suffices.

\subsection{Polyhedral approximation and inner parallel sets}

\begin{proof}[Proof of Proposition~\ref{prop:parallel}]
Fix a transverse polygonal Jordan disk $D$. We use the method of
inner parallel curves \cite{Fiala} and the results of Burago and
Zalgaller on equidistants in a Euclidean polyhedral disk
\cite[Lemmas~3.2.2--3.2.3]{BZ}, in the form recorded by Topping
\cite[pp.~28--29, Lemma~1 and the two preceding paragraphs]{Top}.
We use the polyhedral equidistant estimates directly. We construct
our own approximations to keep track of the original cone points.

Cut $D$ along the original edges. The pieces are polygonal Jordan
disks by the argument in Lemma~\ref{lem:weighted}. Triangulate each
piece by geodesic diagonals, retaining all subdivision points on shared
sides. In the spherical case central projection onto the chord plane of
the original tile reduces this step to triangulating a simple plane
polygon. Collinear boundary nodes may first be suppressed and then
reinserted by joining them to the opposite vertex of the incident
triangle. Lift the triangulation back to the sphere. The resulting
finite triangulation includes every original vertex in $D$.

For $k=1$, now take the chord triangle of each initial spherical
triangle separately, using its three unit vectors as vertices. Divide
its sides into $n$ equal parts, draw parallels to obtain $n^2$
congruent triangles, and project them radially back to the sphere.
In terms of the endpoints $P,Q$ of a common side, its point with chord parameter $u$ is
\[
X(u)=\frac{(1-u)P+uQ}{|(1-u)P+uQ|},\qquad 0\le u\le1.
\]
The two representations of the endpoints differ by an orthogonal transformation. Reversing their order replaces $u$ by $1-u$, so the nodes $X(j/n)$ agree from the two sides.

Replace each small triangle $\tau$ by the Euclidean comparison triangle with the same side lengths. Denote the interior of the resulting disk by $D_n$ and equip $\overline D_n$ with the intrinsic length metric $d_n$. Project $\tau$ centrally onto its own chord triangle and then apply the affine map matching its vertices to the comparison vertices. For each subdivided edge $PQ$ with comparison endpoints $P',Q'$ this gives
\[
X(u)\longmapsto (1-u)P+uQ\longmapsto (1-u)P'+uQ'.
\]
Thus the two maps agree pointwise on each common edge and give a homeomorphism of $\overline D$ onto $\overline D_n$. For $k=0$ use the ordinary Euclidean subdivision and the identity map.

The constants here may depend on the fixed triangulation of $D$. Suppose $k=1$. On each initial chord triangle $F(X)=X/|X|$ has bounded second derivatives. Its differential restricted to the plane is injective since that plane misses the origin. Compactness bounds the two singular values above and away from zero. Let $u_i$ be the two edge vectors from a vertex $X$ of a small plane triangle and $v_i$ the corresponding chords after radial projection. By similarity, $|u_i|\asymp_D n^{-1}$ and $|u_1\times u_2|\asymp_D n^{-2}$. Taylor expansion gives
\[
\begin{aligned}
v_i&=F(X+u_i)-F(X)=DF(X)u_i+O_D(n^{-2}),\\
v_1\times v_2&=DF(X)u_1\times DF(X)u_2+O_D(n^{-3}).
\end{aligned}
\]
Hence $|v_i|\asymp_D n^{-1}$ and $|v_1\times v_2|\asymp_D n^{-2}$. The area of the chord triangle is $|v_1\times v_2|/2$, so its circumradius is
\[
\sin R(\tau)=\frac{|v_1|\,|v_2|\,|v_1-v_2|}{2|v_1\times v_2|}
=O_D(n^{-1}).
\]
Taking the spherical radius less than $\pi/2$ gives $R(\tau)=O_D(n^{-1})$. By \cite[Lemma~2.4]{BE}, central projection is bilipschitz with constant at most $\sec R(\tau)=1+O_D(n^{-2})$.

Let $G,\widetilde G$ be the Gram matrices of the two edge vectors before and after the affine step. Replacing a chord length $s$ by $2\arcsin(s/2)=s+O(s^3)$ changes its square by $O_D(n^{-4})$. Since $2G_{12}=|v_1|^2+|v_2|^2-|v_1-v_2|^2$, every entry changes by $O_D(n^{-4})$. Moreover,
\[
\lambda_{\min}(G)\ge\frac{\det G}{\operatorname{tr}G}
=\frac{|v_1\times v_2|^2}{|v_1|^2+|v_2|^2}\ge c_D n^{-2}.
\]
Thus for every nonzero $\xi\in\mathbb R^2$,
\[
\left|\frac{\xi^{\mathsf T}\widetilde G\xi}{\xi^{\mathsf T}G\xi}-1\right|
\le\frac{C_D n^{-4}|\xi|^2}{c_D n^{-2}|\xi|^2}=O_D(n^{-2}).
\]
Taking square roots and reciprocals gives the same bilipschitz bound for the affine map. The same bounds hold for the intrinsic metrics of the closed disks.
Indeed, for each point $x$, every sufficiently close $y$ can be joined
to $x$ by a minimizing segment in a common closed face. This follows
from the local disk, cone or sector model centered at $x$, in which
the radial segment minimizes length. Thus a common facewise Lipschitz
constant bounds the distance ratio for all such pairs. Along a path
parametrized by arclength this gives the same bound from its starting
point up to any time, by the triangle inequality. In detail, the
supremum of the times up to which the bound holds is attained by
continuity and can be extended to the right unless it is the final
time. Taking infima over paths in both directions gives a bilipschitz
constant $\Lambda_n\to1$, even for paths crossing edges infinitely often. The maximum diameter $h_n$ of the comparison triangles is $O_D(n^{-1})$. For $k=0$ we have $\Lambda_n=1$, and the diameter bound follows by similarity.

Let $d_{\overline D}$ be the intrinsic metric of $\overline D$.
Let $\sigma$ be a subarc of a rectifiable curve in $\overline D$.
If $x,y$ are its endpoints, then
$d_S(x,y)\le d_{\overline D}(x,y)\le\len_S(\sigma)$.
Summing over a partition and taking the supremum over all partitions
shows that the two metrics give the same length to the curve.
They agree locally in $D$, and the polygonal boundary has zero area
in both metrics. Hence the area measures also agree on $\overline D$.

Identify the two disks by the above homeomorphism. For every measurable
set $V\subset\overline D$ and rectifiable curve $\gamma$ in $\overline D$,
the bilipschitz bound gives
\[
\begin{aligned}
\Lambda_n^{-2}A(V)&\le\Area_{D_n}(V)\le\Lambda_n^2 A(V),\\
\Lambda_n^{-1}\len(\gamma)&\le\len_{D_n}(\gamma)\le\Lambda_n\len(\gamma).
\end{aligned}
\]
Truncating a path at its first contact with the boundary shows that distance to $\partial D$ computed within $\overline D$ agrees with that in $S$. Taking the infimum over boundary points and then the supremum over interior points gives $\Lambda_n^{-1}r\le r_n\le\Lambda_n r$ for the inradius $r_n$ of $D_n$.

Write $\rho_n(x)=d_n(x,\partial D_n)$. For $t\ge0$ put
\[
\begin{aligned}
U_t&=\{x\in D_n:\rho_n(x)>t\},\\
A_n(t)&=\Area_{D_n}(U_t),\qquad L_n(t)=\len_{D_n}(\partial U_t).
\end{aligned}
\]
We take boundaries in $\overline D_n$ and set $U_t=D_n$ for $t<0$. The quantities $A(U_t),L(U_t)$ refer to the original metric. Let $\omega_n$ be the curvature measure in the interior of the polyhedral disk. At a vertex $v$ of $\tau$ write $\theta_{\tau v},\widetilde\theta_{\tau v}$ for the original and Euclidean comparison angles. Their differences $e_{\tau v}=\theta_{\tau v}-\widetilde\theta_{\tau v}$ satisfy
\begin{equation}\label{eq:angles}
e_{\tau v}\ge0,\qquad \sum_{v\in\tau}e_{\tau v}=kA(\tau).
\end{equation}
For $k=0$ the angle differences vanish. For $k=1$ take the two vectors in exponential coordinates at $v$ representing the other vertices, of lengths $s_1,s_2<\pi$. The segment between their tips lies in the open disk of radius $\pi$. Since $\sin r\le r$, the exponential map does not increase its length. The opposite side length $s_3$ therefore satisfies
\[
s_1^2+s_2^2-2s_1s_2\cos\widetilde\theta_{\tau v}
=s_3^2\le s_1^2+s_2^2-2s_1s_2\cos\theta_{\tau v}.
\]
Thus $\widetilde\theta_{\tau v}\le\theta_{\tau v}$. The spherical excess formula gives the sum of the three differences as $\pi+A(\tau)-\pi=A(\tau)$.

Set $\Theta_v=2\pi$ at each new interior vertex. At every interior vertex,
\[
\omega_n(\{v\})=2\pi-\sum_{\tau\ni v}\widetilde\theta_{\tau v}
=-(\Theta_v-2\pi)+\sum_{\tau\ni v}e_{\tau v}.
\]
If a vertex $v$ of $\tau$ lies in $U_t$, then every $x\in\tau\cap D_n$ satisfies
\[
\rho_n(x)\ge\rho_n(v)-d_n(x,v)>t-h_n.
\]
Denote the set of the three vertices of $\tau$ by $V(\tau)$. Grouping the angle differences by triangle before using \eqref{eq:angles} gives
\[
\begin{aligned}
\omega_n(U_t)+\nu(U_t)
&=\sum_\tau\sum_{v\in V(\tau)\cap U_t}e_{\tau v}\\
&\le k\sum_{\tau:\,V(\tau)\cap U_t\ne\varnothing} A(\tau)
\le k A(U_{t-h_n}).
\end{aligned}
\]
Even if all three vertices belong to $U_t$, the area of the triangle occurs only once. We obtain
\begin{equation}\label{eq:parallel-error}
\omega_n(U_t)\le-\nu(U_t)+kA(U_t)+E_n(t),
\end{equation}
where $E_n(t)=k\bigl(A(U_{t-h_n})-A(U_t)\bigr)\ge0$. Write $B(t)=A(U_t)$. Since $B(t)=A(D)$ for $t<0$, a change of variables gives
\[
\begin{aligned}
\|E_n\|_1&=\int_0^{r_n}E_n(t)\,\dd t
= k\left(\int_{-h_n}^{r_n-h_n}B(t)\,\dd t-\int_0^{r_n}B(t)\,\dd t\right)\\
&=k\left(h_nA(D)-\int_{r_n-h_n}^{r_n}B(t)\,\dd t\right)
\le kh_n A(D)\longrightarrow0 .
\end{aligned}
\]

Each level $\{\rho_n=t\}$ has zero area. For $t=0$ this follows from the polygonal boundary. If $t>0$ and $x$ is a flat point of this level, compactness of the length space $\overline D_n$ gives a unit speed shortest path $\gamma$ from $x$ to the boundary \cite{BBI}. Along this path,
\[
t-s=\rho_n(x)-d_n(x,\gamma(s))\le \rho_n(\gamma(s))\le t-s
\qquad (0\le s\le t).
\]
For all sufficiently small $0<r<t$, the ball $B_n(x,r)$ is a Euclidean disk. Setting $y=\gamma(r/2)$, we have
\[
B_n(y,r/4)\subset B_n(x,r)\cap\{\rho_n<t\},\qquad
\frac{\Area_{D_n}(B_n(y,r/4))}{\Area_{D_n}(B_n(x,r))}=\frac1{16}.
\]
Thus $x$ is not a density point of the level. Excluding the finitely many vertices and applying the Lebesgue density theorem \cite{Stein} in flat charts proves the assertion. The area comparison gives the same conclusion in the original metric. As $s\to t$, the functions $\mathbf1_{U_s}$ converge almost everywhere to $\mathbf1_{U_t}$. Dominated convergence now gives continuity of $A_n,B,E_n$, and $A_n(r_n)=0$.

To apply the results on equidistants, glue two copies of $\overline D_n$
isometrically along their boundaries. The resulting polyhedral surface
has no boundary. Folding it onto the first copy is isometric on each
face and hence does not increase lengths. Since the fold fixes the
first copy, distances within that copy are unchanged by doubling.
Thus $\rho_n$ is also the distance to the boundary in the double.
The common boundary is a simple polygon of shortest arcs after a
finite subdivision. Near a boundary vertex its edges are radial
segments in a cone, and the remaining compact portions of the edges
are covered by finitely many flat charts. This verifies the polygon
hypothesis in the equidistant estimates.

By \cite[p.~29, the two paragraphs preceding Lemma~1]{Top}, outside a finite set of exceptional values in $(0,r_n]$, the level $\{\rho_n=t\}$ equals $\partial U_t$ and consists of finitely many pairwise disjoint piecewise smooth Jordan curves. Include $r_n$ and the distances of all interior mesh vertices to the boundary among the exceptional values.

Fix a regular value $0<t<r_n$ and one such curve $C$. Its interior is the open disk bounded by $C$ on the side away from $\partial D_n$. Suppose an interior point $x$ satisfies $\rho_n(x)\le t$. A unit speed shortest path $\gamma$ from $x$ to $\partial D_n$ satisfies, by the distance identity above,
\[
\rho_n(\gamma(s))=\rho_n(x)-s<t\qquad(0<s\le\rho_n(x)).
\]
The path must cross $C$ at a positive time, contradicting $\rho_n=t$ on $C$. Thus the interior of $C$ lies in $U_t$ and contains no other level curve. Since the curves are disjoint and none is nested inside another, their closed disks are pairwise disjoint.

The complement of these closed disks in $\overline D_n$ is connected. Indeed, the curves have disjoint exterior annular neighborhoods. Given two points in the complement, enlarge the disks slightly within those neighborhoods, keeping them disjoint and avoiding the two points. In a path joining the points replace the portion from the first to the last contact with each enlarged disk by an arc of its boundary. The complement contains $\partial D_n$ and has no point at distance $t$, so $\rho_n<t$ throughout it. The open disks are therefore precisely the components of $U_t$.

Pulling the components back by the bilipschitz homeomorphism preserves disjointness of their closures. Their boundaries are rectifiable and avoid the original vertices. For $x\in U_t$ we also have
\[
 d_S(x,\partial U_t)\ge \Lambda_n^{-1}(\rho_n(x)-t).
\]
Indeed, truncate any path to $\partial U_t$ at its first contact.
This initial segment stays in $\overline D$, where its image has
length at least $\rho_n(x)-t$ by the $1$-Lipschitz property of $\rho_n$.
This observation will be used in Proposition~\ref{prop:oh-single}.

Let $P_t=\{x\in D_n:\rho_n(x)<t\}$. Since the levels have zero area, $f_n(t)=\Area_{D_n}(P_t)=A_n(0)-A_n(t)$. By Topping \cite[p.~29, Lemma~1, (8)]{Top}, at regular values,
\[
f_n'(t)=L_n(t),\qquad
f_n''(t)\le-\omega_n(P_t)-\operatorname{turn}(\partial D_n),
\]
where the turn of the positively oriented boundary is computed from
the $D_n$ side. A boundary vertex of interior angle $\theta$ contributes
$\pi-\theta$ to this turn. Since $\omega_n$ is restricted to the open disk,
it excludes the curvature on the common boundary. Gauss--Bonnet gives
$\operatorname{turn}(\partial D_n)=2\pi-\omega_n(D_n)$.
As the regular level contains no mesh vertices, we have
$\omega_n(D_n)=\omega_n(P_t)+\omega_n(U_t)$ and therefore
\[
-\omega_n(P_t)-\operatorname{turn}(\partial D_n)
=-2\pi+\omega_n(D_n)-\omega_n(P_t)=-2\pi+\omega_n(U_t).
\]
Since $A_n'=-f_n'$ and $L_n'=f_n''$, we have
\begin{equation}\label{eq:parallel-fiala}
A_n'=-L_n,\qquad L_n'\le -2\pi+\omega_n(U_t).
\end{equation}

At $t=0$ we have $U_0=D_n$. Each comparison edge has the length
of the original arc, so $L_n(0)=\len_{D_n}(\partial D_n)=L(D)$.
The exceptional values in \cite[Lemma~1]{Top} are positive, and
the right derivative of $f_n$ at zero equals $L_n(0)$.
For clarity, the limit through positive regular values follows
already from this derivative and the upper bound for $L_n'$ below.
At each interior exceptional value $s$ the same lemma gives
\[
L_n(s-)=f_n'(s-)\ge f_n'(s+)=L_n(s+),
\]
where $f_n'(s\pm)$ denote the one-sided limits of the derivative through regular values. Only these limits enter the integrations below. We do not assume that the left limit at $r_n$ vanishes.

By \eqref{eq:parallel-error}, \eqref{eq:parallel-fiala} and $\nu\ge0$,
\[
L_n'\le-2\pi-\nu(U_t)+kA(U_{t-h_n})\le kA(D).
\]
Thus $L_n(t)-ktA(D)$ is nonincreasing on each regular interval
and its jumps are nonpositive. In particular $L_n(0+)$ exists in the
extended sense. On the first interval the mean value theorem gives
$L_n(\xi_t)=(f_n(t)-f_n(0))/t$ for some $0<\xi_t<t$. Hence
$L_n(0+)=f_n'(0+)=L(D)$. The lower bound $-kr_n A(D)$ for the
monotone function on the last interval gives a finite limit
$L_n(r_n-)\ge0$. We conclude that
\[
 L_n(t)\le L(D)+ktA(D),\qquad
 A_n(t)\ge A_n(0)-tL(D)-\tfrac12kt^2A(D).
\]
The first inequality holds at regular values and for one-sided limits.
The second holds on $[0,r_n]$ by piecewise integration of $A_n'=-L_n$
and continuity of $A_n$. These bounds and the description of $U_t$
require only $\nu\ge0$ and the local geometry of the triangulation.

Now assume \eqref{eq:curv-bound}. The approximation following
Lemma~\ref{lem:parallel-approx} extends it to the pullback of $U_t$,
with the same constant term even if $U_t$ is disconnected.
Applying \eqref{eq:curv-bound} to the whole of $U_t$ and using the area and length comparisons yields
\[
\begin{aligned}
L_n'&\le-2\pi+kA(U_t)-\nu(U_t)+E_n\\
&\le-\delta-aA(U_t)+bL(U_t)+E_n\\
&\le-\delta-\frac{a}{\Lambda_n^2}A_n+b\Lambda_n L_n+E_n.
\end{aligned}
\]
In short,
\begin{equation}\label{eq:parallel-ode}
L_n'\le-\delta-a_n A_n+b_n L_n+E_n,\qquad
a_n=a/\Lambda_n^2,\qquad b_n=b\Lambda_n .
\end{equation}

To integrate this inequality, list the exceptional values together with zero as $0=t_0<t_1<\dots<t_p=r_n$. Suppose $F$ is differentiable on each open interval with finite one-sided limits at the ends, and $F'\le g$, where $g$ is continuous on each open interval and integrable on $(0,r_n)$. Assume $F(t_i+)\le F(t_i-)$ at each interior division point. On a compact subinterval subtract a primitive of $g$ from $F$ and apply the mean value theorem to obtain $F(v)-F(u)\le\int_u^v g(t)\,\dd t$. Letting $u\downarrow t_{i-1}$ and $v\uparrow t_i$ and summing gives
\[
\begin{aligned}
F(r_n-)-F(0+)
&=\sum_{i=1}^p\bigl(F(t_i-)-F(t_{i-1}+)\bigr)\\
&\quad+\sum_{i=1}^{p-1}\bigl(F(t_i+)-F(t_i-)\bigr)
\le\int_0^{r_n}g(t)\,\dd t .
\end{aligned}
\]
The same estimate holds with any regular value as the upper endpoint.

Take $\beta_n=(b_n+\sqrt{b_n^2+4a_n})/2$ and $\alpha_n=a_n/\beta_n$, so $\alpha_n\beta_n=a_n$ and $\beta_n-\alpha_n=b_n$. Put $W_n=L_n-\alpha_n A_n$. By \eqref{eq:parallel-fiala} and \eqref{eq:parallel-ode},
\[
W_n'=L_n'+\alpha_n L_n
\le-\delta-a_nA_n+(b_n+\alpha_n)L_n+E_n
=-\delta+\beta_n W_n+E_n .
\]
Hence
\begin{equation}\label{eq:factor}
\bigl(e^{-\beta_n t}W_n(t)\bigr)'
\le e^{-\beta_n t}(-\delta+E_n(t)).
\end{equation}
Since $A_n$ is continuous, each jump of the function in parentheses equals $e^{-\beta_n t}$ times the corresponding jump of $L_n$, hence is nonpositive. Using $A_n(r_n)=0$ and integrating as above gives
\[
\begin{aligned}
0&\le e^{-\beta_n r_n}L_n(r_n-)\\
&\le L(D)-\alpha_n A_n(0)
-\frac{\delta}{\beta_n}(1-e^{-\beta_n r_n})
+\int_0^{r_n}e^{-\beta_n t}E_n(t)\,\dd t .
\end{aligned}
\]
Rearranging and using $0<e^{-\beta_n t}\le1$ yields
\[
L(D)\ge\alpha_n A_n(0)+
\frac{\delta}{\beta_n}(1-e^{-\beta_n r_n})-\|E_n\|_1 .
\]

By \eqref{eq:parallel-ode} and $b_n\le\beta_n$, we also have $(e^{-\beta_n t}L_n(t))'\le e^{-\beta_n t}E_n(t)$. Integrating up to a regular value $t$ gives
\[
e^{-\beta_n t}L_n(t)\le L(D)+\int_0^t e^{-\beta_n s}E_n(s)\,\dd s
\le L(D)+\|E_n\|_1.
\]
By continuity of $A_n$ and the identity $-A_n'=L_n$ on the regular intervals,
\[
\begin{aligned}
A_n(0)&=\sum_{i=1}^p\bigl(A_n(t_{i-1})-A_n(t_i)\bigr)
=\int_0^{r_n} L_n(t)\,\dd t\\
&\le\bigl(L(D)+\|E_n\|_1\bigr)\frac{e^{\beta_n r_n}-1}{\beta_n}.
\end{aligned}
\]

For the quadratic inequality we return to \eqref{eq:parallel-fiala}
and drop $-\nu(U_t)$ in \eqref{eq:parallel-error}, without using
\eqref{eq:curv-bound}. The area term now has a nonnegative coefficient, so $A(U_t)\le\Lambda_n^2 A_n(t)$ gives
\[
L_n'\le-2\pi+k\Lambda_n^2 A_n+E_n .
\]
Using $A_n'=-L_n$ and $L_n\ge0$, we obtain
\begin{equation}\label{eq:quad}
\begin{aligned}
\bigl(L_n^2-4\pi A_n+k\Lambda_n^2 A_n^2\bigr)'
&=2L_n\bigl(L_n'+2\pi-k\Lambda_n^2 A_n\bigr)\\
&\le 2L_n E_n .
\end{aligned}
\end{equation}
Since $L_n$ is nonnegative, squaring preserves the sign of each jump. Piecewise integration, the left limit at the terminal level and the perimeter bound give
\[
\begin{aligned}
L(D)^2-4\pi A_n(0)+k\Lambda_n^2 A_n(0)^2
&\ge L_n(r_n-)^2-2\int_0^{r_n}L_n(t)E_n(t)\,\dd t\\
&\ge -2\bigl(L(D)+kr_n A(D)\bigr)\|E_n\|_1.
\end{aligned}
\]

For the fixed transverse polygonal disk $D$ we have $\Lambda_n^{-2}A(D)\le A_n(0)\le\Lambda_n^2 A(D)$. Since $\Lambda_n\to1$ and $h_n\to0$, the estimates above and the formulas for the positive roots give
\[
A_n(0)\to A(D),\qquad r_n\to r,\qquad
(\alpha_n,\beta_n)\to(\alpha,\beta),\qquad \|E_n\|_1\to0.
\]
Letting $n\to\infty$ proves \eqref{eq:parallel-linear}--\eqref{eq:parallel-collar}. For a general rectifiable Jordan disk use the approximations $D_j$ of Lemma~\ref{lem:parallel-approx}. The three estimates no longer involve $\nu$, so $\partial D$ may pass through vertices. Using $\limsup_j L(D_j)\le L(D)$ and convergence of area and inradius, we obtain
\[
\begin{aligned}
\alpha A+\frac{\delta}{\beta}(1-e^{-\beta r})&\le \liminf_j L(D_j)\le L,\\
4\pi A-kA^2&\le\liminf_j L(D_j)^2\le L^2,\\
A&\le \frac{e^{\beta r}-1}{\beta}\limsup_j L(D_j)
\le L\,\frac{e^{\beta r}-1}{\beta}.
\end{aligned}
\]

Finally, if $\beta r\ge\log2$, then $1-e^{-\beta r}\ge1/2$, so \eqref{eq:parallel-linear} implies \eqref{eq:parallel-large}. Otherwise \eqref{eq:parallel-collar} gives $\beta A\le L(e^{\beta r}-1)\le L$. For $A\ge\pi$, using $\beta=\alpha+b\ge2$ and $\delta\le2\pi$ gives
\[
L-\alpha A\ge(\beta-\alpha)A=bA\ge2\pi\ge\frac{\delta}{2\beta}.
\]
This proves \eqref{eq:parallel-large}.
\end{proof}

\subsection{Dependence of the isoperimetric constants on the radius gap}

Set
\begin{equation}\label{eq:roots}
 \beta=\frac{b+\sqrt{b^2+4a}}2,\qquad \alpha=\frac{a}{\beta}.
\end{equation}
Then $\alpha\beta=a$, $\beta-\alpha=b$ and $\beta\le b+\sqrt a$.

\begin{proof}[Proof of the isoperimetric inequalities in Theorem~\ref{thm:general}]
Take $k=1$ and the constants in \eqref{eq:choice}. Since $d>2m$
and $\Delta<d+2\pi$, both $a$ and $\delta$ are positive.
Apply Proposition~\ref{prop:parallel} to \eqref{eq:curv-bound} to
obtain \eqref{eq:general} and \eqref{eq:parallel-large}. Equations
\eqref{eq:H}, \eqref{eq:trace}, \eqref{eq:total}, \eqref{eq:choice}
and \eqref{eq:roots} give the stated dependence of the constants.
\end{proof}

\begin{proof}[Proof of \eqref{eq:main} and the upper bound in \eqref{ison}]
First let $0<\eps\le1/10$. For $\mu\ge 1/100$ we can take
$\Rs=(\pi/2-1/100)<\pi/2$. By Lemma~\ref{lem:trianglearea} and
\eqref{eq:kappa}, the area of each tile is at most
$m=\kappa\pi(q-1)$. Taking $d=2\pi(q-1)$ and $\Lambda=\Delta=0$
gives $d>2m$ and $\delta=2\pi$. By \eqref{eq:total} we have
$C_*=5\tan (\pi/2-1/100)$. Since $d/(2m)=1/\kappa$, \eqref{eq:choice}
gives
\begin{equation}\label{eq:parameters}
 a=\frac{\eps}{\pi-\eps},\qquad
 b=\max\{2,5\tan (\pi/2-1/100)/\kappa\}.
\end{equation}
Now $\kappa\ge1/2$ and $\eps/\pi\le a<1$, so \eqref{eq:roots}
yields $\beta\le C$ and $\alpha\ge c\eps$.

For $\mu<1/100$, \eqref{lipmu} implies $q>11/4$, so we use Lemma~\ref{charge}. Sum \eqref{ac} over
a finite family of transverse polygonal disks with pairwise disjoint
closures. There is no constant term, and $F_D\le 2L(D)/\mu$, so their
union $U$ satisfies
\[
 A(U)-\nu(U)\le-c\frac{\eps}{\mu}A(U)+\frac{C}{\mu}L(U).
\]
Increasing $C$ if necessary, we may assume $C\ge2$. Thus
\eqref{eq:curv-bound} holds with $\delta=2\pi$, $a=c\eps/\mu$ and
$b=C/\mu$. As $\eps\le\mu<1$,
\[
 \beta\le\frac{C}{\mu}+\sqrt{\frac{c\eps}{\mu}}
 \le\frac{C+\sqrt c}{\mu},\qquad
 \alpha\ge\frac{c\eps}{C+\sqrt c}.
\]
In both ranges Proposition~\ref{prop:parallel} gives
\eqref{eq:parallel-linear} and \eqref{eq:parallel-bol}, with
$\alpha\ge c_1\eps$ and $\beta\le C_1/\eps$. For an arbitrary
admissible $\eps$ apply these estimates with
$\eps'=\min\{\eps,1/10\}$. Since $\eps<\pi/2$ we have
$\eps'\ge\eps/(5\pi)$, so the same bounds hold for $\eps$ after
adjusting the absolute constants. Finally,
\[
 \frac{1-e^{-\beta r}}{\beta}=\int_0^r e^{-\beta s}\,\dd s .
\]
Thus decreasing $\alpha$ or increasing $\beta$ preserves the lower
bound for $L$. We may take $\alpha=c\eps$ and $\beta=C/\eps$
simultaneously for all $q$. This proves \eqref{eq:main}, and hence
$I(\eps)\le 1/(c\eps)$.
\end{proof}

\begin{proof}[Proof of Theorem~\ref{thm:flat}]
Use $k=0$, $m=2R_0^2$, $C_*=5R_0$, $d=2\pi(q-1)$ and $\Delta=0$.
Then $\delta=2\pi$, $a=\pi(q-1)/(2R_0^2)$ and
$b=\max\{2,5\pi(q-1)/(2R_0)\}$. With $\alpha,\beta$ given by
\eqref{eq:roots}, the first two conclusions of
Proposition~\ref{prop:parallel} give \eqref{eq:flat}.
\end{proof}

\begin{remark}
For Euclidean tilings the linear inequality $A\le C L$ also follows from the implication
\textup{(i)}$\Rightarrow$\textup{(iii)} in the main theorem of
\cite{BEH}. Indeed, the Euclidean cone surface is open, simply connected and of
nonpositive integral curvature, as required there. Completeness is
unnecessary. Consider any relatively compact open ball of radius
$3R_0$. A face containing its center has diameter at most $2R_0$, so
its vertices lie in the ball. The faces are flat and each vertex
contributes curvature $2\pi-\Theta_v\le-2\pi(q-1)$. Hence the integral
curvature of the ball is at most $-2\pi(q-1)<-\pi(q-1)$.

For $q=2,3$, the linear part of \eqref{eq:main} also follows by
combining the bilipschitz deformation of \cite[pp.~568--569]{BE}
with \cite{BEH}. The deformed faces have uniformly bounded diameter
and the total angles are uniformly larger than $2\pi$. The same ball
argument applies, and the linear inequality transfers under the
bilipschitz map.
\end{remark}

\subsection{Inner parallels in a conformally weighted metric}

In Section~\ref{sec:polar} we will measure the directions of rays
entering $D$ from exterior vertices. A ray can meet $\partial D$
arbitrarily close to its origin. Passing to an inner boundary a
distance at least $c\mu$ from $\partial D$ avoids this difficulty.
We need to control both its weighted length and the weighted area
discarded in passing to it.

\begin{lemma}[Weighted inner collar]\label{lem:collarW}
In the spherical case let $0<\mu\le1/100$ and $\nu\ge0$. With $w$
as in \eqref{F}, suppose that for one absolute constant $C_0$ every
transverse polygonal disk $E$ satisfies
$A(E)-\nu(E)\le C_0 F_E$, where $F_E=\int_{\partial E}w\,\dd s$.
This follows in our setting from \eqref{ac}.
For every transverse polygonal disk $D$ there is an open set
$U\subset D$, possibly empty, which is a finite union of rectifiable
Jordan disks with pairwise disjoint closures and boundaries avoiding
the original vertices, such that
\[
 \int_{D\setminus U}w^2\,\dd A+\int_{\partial U}w\,\dd s\le C F_D,
 \qquad
 \dist_S(\partial U,\partial D)\ge c\mu\quad(U\ne\varnothing).
\]
The constants are absolute.
\end{lemma}

\begin{proof}
First smooth $w^{-1}$ on a neighborhood of $\overline D$.
It is $1$-Lipschitz and takes values in $[\mu/(1+\mu),1]$.
In disjoint cone disks about the finitely many vertices, interpolate
between its value at the center and the function itself by a radial
cutoff on radii $[s,2s]$. The derivative of the cutoff is $O(1/s)$
and the oscillation is at most $4s$, so the Lipschitz bound stays
absolute and the uniform error can be made arbitrarily small.
On the remaining compact regular part use a finite cover by
$2$-bilipschitz charts, convolution in the charts and a smooth
partition of unity. The differentiated partition contributes at most
the maximum local approximation error times the sum of the norms of
the cutoff gradients, since their sum as vectors is zero. Choose this
error sufficiently small after fixing the cover, leaving smaller
constant cone neighborhoods unchanged. Taking the reciprocal gives
a positive function $W$, smooth on the regular part and constant
near each vertex, with
\[
 \tfrac12 w\le W\le2w,\qquad |\nabla\log W|\le C W .
\]

Write $\dd s_W=W\,\dd s$, $\dd A_W=W^2\,\dd A$ and let $K_W$ be the
regular curvature. Cone angles are unchanged. For any finite union
$E$ of Jordan disks in $D$ with disjoint closures and piecewise smooth
boundaries avoiding the vertices, the conformal curvature formula,
the divergence theorem \cite{Evans} and the assumed bound give
\[
 \begin{aligned}
 \int_E K_W\,\dd A_W-\nu(E)
 &=A(E)-\nu(E)-\int_{\partial E}\partial_{\mathbf n}\log W\,\dd s\\
 &\le C\int_{\partial E} W\,\dd s .
 \end{aligned}
\]
Here $\mathbf n$ is the original outward unit normal. The bound for
$A-\nu$ extends to each component by the weighted approximation after
Lemma~\ref{lem:parallel-approx} and adds without a constant term.
Small disks about the cone points may be excised since the boundary
flux there vanishes.

We verify the inner parallel argument for this metric, allowing
$K_W$ to have either sign. Use the spherical mesh in the proof of
Proposition~\ref{prop:parallel}, with $h=1/n$. In the approximation
estimates below the subscript $D$ allows dependence on the fixed
mesh before subdivision and on $W$. All sides are comparable to $h$
and all angles are bounded away from $0$ and $\pi$, with these
dependencies. To each edge assign the length of the short
$\dd s_W$-geodesic joining its endpoints. In the constant cone
neighborhoods use the original arcs. More precisely, faces meeting
smaller concentric cone disks lie entirely in the constant regions
for large $n$. All other faces lie in a fixed compact regular part
where short geodesics are unique in convex normal neighborhoods.
The choices agree on shared edges.

For a face $\tau$ the three auxiliary geodesics bound a small
triangle $\tau^*$ with the same vertices. Indeed, in regular
coordinates both the original and the new arcs parametrized at
constant speed on $[0,1]$ have velocity $O_D(h)$ and acceleration
$O_D(h^2)$ by the geodesic equations. With the endpoints fixed,
the positions and first derivatives therefore differ by $O_D(h^2)$.
The angles change by $O_D(h)$, as the metrics are conformal.
The arcs meet only at their prescribed endpoints by local uniqueness,
and the order of all incident rays at an interior vertex is unchanged.
The area of the symmetric difference of $\tau$ and $\tau^*$ is
$O_D(h^3)$, since it lies in strips of width $O_D(h^2)$ along the
three sides. In a constant cone region $\tau^*=\tau$.

Keep the original faces as parameter domains and replace each by
the Euclidean triangle of the three assigned lengths, using central
projection followed by the vertex-matching affine map as before.
Thus no displacement of the boundary of $D$ is required. For any
$x\in\tau$ each assigned length equals the original side length
times $W(x)(1+O_D(h))$, by the arc estimates. The uniform angle
bounds ensure nondegeneracy. After dividing by $W(x)^2$, the entries
of the new Gram matrix differ from those of the chord triangle by
$O_D(h^3)$, whereas the smaller eigenvalue of the latter is at least
$c_Dh^2$. The argument in Proposition~\ref{prop:parallel} therefore
gives a homeomorphism to a polyhedral disk $D_n$ with bilipschitz
constant $\Lambda_n=1+O_D(h)$ relative to $\dd s_W$.
In particular, the edge maps still agree pointwise. To pass to path
lengths, at each point $x$ of a fixed mesh use the radial segments
of the original metric to sufficiently close points in the same closed
face. Their lengths in the weighted metric differ from $W(x)$ times
their original lengths by a relative $o(1)$ as the endpoints tend to
$x$. The same is true for the local distances, by continuity and
positivity of $W$. This gives the forward local estimate even on the
edges. For the inverse, use radial segments in $D_n$. The path
argument of Proposition~\ref{prop:parallel} applies in both directions.

Let $e_{\tau v}$ be the angle of $\tau^*$ at $v$ minus the corresponding
Euclidean comparison angle. In normal coordinates for $\dd s_W$ at
a regular vertex the metric on the triangle is $I+O_D(h^2)$.
Consequently the opposite distance differs from the Euclidean
distance in these coordinates by $O_D(h^3)$. The cosine law and
the angle bounds give $|e_{\tau v}|\le C_D h^2$. In a constant cone
region the same calculation takes place in the developed spherical
sector. Gauss--Bonnet on the triangle gives
\[
 \sum_{v\in\tau}e_{\tau v}=\int_{\tau^*}K_W\,\dd A_W
 =\int_\tau K_W\,\dd A_W+O_D(h^3).
\]
Since the auxiliary angles around each interior vertex sum to its
original cone angle, the polyhedral curvature there equals the sum
of the incident $e_{\tau v}$ minus its original angle excess.

Use $U_t,A_n,L_n,\rho_n,r_n,\omega_n$ as in
Proposition~\ref{prop:parallel}, identifying $U_t$ with its pullback.
For $0<t<r_n$ put
\[
 E_n(t)=C_D h+C_Dh^2\sum_\tau
 \mathbf1_{\{\min_\tau\rho_n\le t\le\max_\tau\rho_n\}} .
\]
Summing first over faces contained in $U_t$ and bounding each face
meeting the level by $C_Dh^2$ in absolute value gives
\[
 \omega_n(U_t)\le-\nu(U_t)+\int_{U_t}K_W\,\dd A_W+E_n(t).
\]
There are $O_D(h^{-2})$ faces and the oscillation of $\rho_n$ on
each is $O_D(h)$. Hence $\int_0^{\min(2,r_n)} E_n(t)\,\dd t=O_D(h)$.

For fixed $n$ we include the finitely many endpoints of the
indicator intervals defining $E_n$ among the exceptional values.
For a regular level the pulled-back boundary is piecewise smooth,
since in the flat faces the arcs are straight or circular
\cite[p.~29]{Top} and the face maps are smooth up to their edges.
Indeed, a compact regular arc avoiding the mesh vertices can be
partitioned into finitely many subarcs in flat charts with straight
edges. Each subarc has finitely many edge crossings or runs along
an edge. The components bound disks with disjoint closures as before.
Thus the curvature estimate for $E=U_t$ and
\eqref{eq:parallel-fiala} give, for $\Lambda_n\le2$,
\[
 L_n'(t)\le C L_n(t)+E_n(t),\qquad -A_n'(t)=L_n(t).
\]
To identify the initial value independently of this differential
inequality, use $\nu\ge0$ and the angle errors above. At regular levels,
\[
 L_n'(t)\le-2\pi+\omega_n(U_t)\le\omega_n^+(D_n)
 \le\sum_\tau\sum_{v\in\tau}|e_{\tau v}|\le C_D .
\]
Here $\omega_n^+$ denotes the positive part. Thus $L_n(t)-C_Dt$ is
nonincreasing on the first regular interval. Its right limit at zero
exists in the extended sense. With $f_n(t)=A_n(0)-A_n(t)$ the mean
value theorem gives $L_n(\xi_t)=f_n(t)/t$ for some $0<\xi_t<t$ in
this interval. By \cite[Lemma~1]{Top},
$L_n(0+)=f_n'(0+)=\len_{D_n}(\partial D_n)\le 2\int_{\partial D}W\,\dd s$,
and the interior jumps of $L_n$ are nonpositive. Integrating with the factor
$e^{-Ct}$ up to regular $t\le\min(2,r_n)$ gives
$L_n(t)\le C F_D+O_D(h)$. Choose $n$ so large that the error is
at most $F_D$. If $r_n\le1$, take $U=\varnothing$. Otherwise take
$U=U_t$ at any regular $1<t<\min(2,r_n)$. Integrating $-A_n'=L_n$
up to $r_n$ in the first case and $t$ in the second, and using both
metric comparisons, proves the integral bound. Finally, a path
from $\partial U$ to $\partial D$ up to first contact has
$\dd s_W$-length at least $t/\Lambda_n$. Since $W\le C/\mu$,
its original length is at least $c\mu$.
\end{proof}

\section{Quantitative uniformization}\label{sec:unif}

We first deduce hyperbolic type and a finite Lipschitz bound from the
isoperimetric inequalities. For $\mu\le1/100$ we combine the weighted
collar with \eqref{ac} to estimate the circular mean of the logarithmic
density over the entire range of intermediate areas. For $\mu\ge1/100$
the Euclidean comparison in Theorem~\ref{mob:main} has uniformly bounded
distortion. We write $\log^+x=\max\{0,\log x\}$.

\subsection{Uniformization from the isoperimetric inequalities}

We use the area method of Ahlfors and Dufresnoy
\cite{Ahlfors,Dufresnoy}. For a related argument on nonpositively
curved surfaces see \cite{BEH}. The quadratic perimeter bound controls
small disks. The inradius term improves the bound for disks of area at
least $\pi$ through \eqref{eq:parallel-large}.

\begin{proposition}\label{prop:unif}
Suppose $S$ is a spherical cone surface as in Section~\ref{sec:intro},
with $\Theta_v\ge2\pi$, and satisfies \eqref{eq:parallel-bol} for $k=1$
and \eqref{eq:parallel-large}. Then $S$ is conformally equivalent to
$\D$ and every conformal embedding $g:\D\to S$ satisfies
\begin{equation}\label{eq:lip-bound}
 \Lip(g)\le\mathcal L,\qquad
 \mathcal L=\frac1{\sqrt3}
 \exp\left(\frac{2\pi}{\alpha(\alpha\pi+\delta/(2\beta))}\right).
\end{equation}
\end{proposition}

\begin{proof}
Let $g:\D\to S$ be any conformal embedding.
Its pullback metric is $\rho(z)|\dd z|$, with continuous density.
Indeed, near a cone of angle $2\pi\lambda$, $\lambda\ge1$, a local
conformal coordinate $w$ gives the length element
$2\lambda|w|^{\lambda-1}|\dd w|/(1+|w|^{2\lambda})$
\cite[pp.~555--556]{BE}. Thus $\rho$ vanishes only at preimages of
vertices with $\lambda>1$. For $t<0$, the map $g$ is univalent on a
neighborhood of $\{|z|\le e^t\}$. The image of the open subdisk is
relatively compact and its boundary is the Jordan curve $g(\{|z|=e^t\})$.
This curve meets only finitely many vertices by local finiteness.
Computing lengths on the intervening arcs and using continuity at their
endpoints gives a rectifiable boundary. In polar coordinates the area
and perimeter of the image disk are
\[
 \begin{aligned}
 A(t)&=\int_0^{e^t}\int_0^{2\pi}\rho(ue^{i\theta})^2 u\,\dd\theta\,\dd u,\\
 L(t)&=\int_0^{2\pi}e^t\rho(e^{t+i\theta})\,\dd\theta>0 .
 \end{aligned}
\]
Differentiating the first identity and applying Cauchy--Schwarz to the
second gives
\begin{equation}\label{eq:CS}
 2\pi A'(t)=2\pi\int_0^{2\pi}e^{2t}\rho(e^{t+i\theta})^2\,\dd\theta
 \ge L(t)^2.
\end{equation}
In particular $A'(t)\ge L(t)^2/(2\pi)>0$.
Applying \eqref{eq:parallel-bol} and \eqref{eq:parallel-large} to
the image disk yields $2\pi A'(t)\ge P(A(t))$, where
\begin{equation}\label{eq:profile}
 P(x)=\begin{cases}
  x(4\pi-x),&0<x<\pi,\\
  (\alpha x+\delta/(2\beta))^2,&x\ge\pi .
 \end{cases}
\end{equation}
Suppose $\rho(0)>0$. Since $A'(t)>0$, we may change variables from
$t$ to $A(t)$, splitting the interval at $A=\pi$ if necessary. Thus
for $t<s<0$,
\[
 s-t=\int_{A(t)}^{A(s)}\frac{\dd x}{A'(A^{-1}(x))}
 \le\int_{A(t)}^{A(s)}\frac{2\pi}{P(x)}\,\dd x .
\]
Let $s\uparrow0$. The integrand is positive, so we may extend the upper
limit to infinity even if the image has finite area. Using
\[
 \frac{2\pi}{x(4\pi-x)}
 =\frac12\left(\frac1x+\frac1{4\pi-x}\right),\qquad
 \frac{\dd}{\dd x}\frac{-2\pi}{\alpha(\alpha x+\delta/(2\beta))}
 =\frac{2\pi}{(\alpha x+\delta/(2\beta))^2},
\]
we obtain, for $A(t)<\pi$,
\begin{equation}\label{eq:integral}
\begin{aligned}
 -t&\le \int_{A(t)}^\pi\frac{2\pi}{x(4\pi-x)}\,\dd x
       +\int_\pi^\infty\frac{2\pi}{(\alpha x+\delta/(2\beta))^2}\,\dd x\\
   &=\frac12\log\frac{4\pi-A(t)}{3A(t)}
      +\frac{2\pi}{\alpha(\alpha\pi+\delta/(2\beta))}.
\end{aligned}
\end{equation}
By continuity, $A(t)\sim\pi\rho(0)^2 e^{2t}$ as $t\to-\infty$.
Adding $t$ to both sides of \eqref{eq:integral} and using
\[
 \lim_{t\to-\infty}
 \left(t+\frac12\log\frac{4\pi-A(t)}{3A(t)}\right)
 =\frac12\log\frac{4}{3\rho(0)^2},
\]
we get $\log(\sqrt3\,\rho(0)/2)\le 2\pi/[\alpha(\alpha\pi+\delta/(2\beta))]$.
Hence $\rho(0)\le2\mathcal L$, which also holds if $\rho(0)=0$.

If a conformal homeomorphism $h:\C\to S$ existed, we could arrange
that $h(0)$ is a regular point. The density at the origin for
$z\mapsto h(nz)$ on $\D$ would then tend to infinity. This contradicts
the bound just obtained. By the uniformization theorem
\cite[\S27]{Forster}, $S$ is conformally equivalent to $\D$.

For any conformal embedding $g:\D\to S$, apply the bound at the
origin to $g\circ\varphi_z$, where
$\varphi_z(\zeta)=(z+\zeta)/(1+\bar z\zeta)$. Since
$\varphi_z'(0)=1-|z|^2$, we have
\[
 (1-|z|^2)\rho(z)\le 2\mathcal L .
\]
Take the hyperbolic geodesic segment $\sigma$ joining $z_1,z_2\in\D$.
Splitting it at the finitely many preimages of vertices it meets, we get
\[
 d_S(g(z_1),g(z_2))\le\int_\sigma\rho(z)|\dd z|
 \le\mathcal L\int_\sigma\frac{2|\dd z|}{1-|z|^2}
 =\mathcal L d_{\D}(z_1,z_2).
\]
This proves \eqref{eq:lip-bound}.
\end{proof}

\begin{proof}[Proof of uniformization in Theorems~\ref{thm:general} and~\ref{thm:BE}]
For Theorem~\ref{thm:general} apply Proposition~\ref{prop:unif}
to \eqref{eq:general} and \eqref{eq:parallel-large} as obtained in
Section~\ref{sec:parallels}. For Theorem~\ref{thm:BE} use
\eqref{eq:main} and the same proposition. Indeed, the large-area
estimate from Proposition~\ref{prop:parallel} still holds after
decreasing $\alpha$ and increasing $\beta$. The resulting Lipschitz
bound depends only on $\eps$.
\end{proof}

\subsection{A weighted area estimate near the endpoint}\label{sec:polar}

Assume $\mu\le1/100$. Then $q>11/4$ by \eqref{lipmu}, so we can
use Lemma~\ref{charge}.
Fix an absolute $0<r_0<1/10$ so small that the $2r_0$-neighborhood
of $\mathcal B$ contains no vertex outside $\mathcal B$. The uniform
star estimate in Section~\ref{sec:graph} permits this choice. Write
\begin{equation}\label{mass}
 d_{\mathcal B}(x)=\dist(x,\mathcal B),\qquad
 \psi(x)=\frac{\mathbf1_{\{d_{\mathcal B}(x)<r_0\}}}{\mu+d_{\mathcal B}(x)},
 \quad Y(D)=\int_D\psi^2\,\dd A,\quad P=\log(e/\mu).
\end{equation}
If $\mathcal B$ is empty, we take $\psi=0$. In all cases $w\le C+\psi$.

\begin{lemma}\label{lem:polar}
For every rectifiable Jordan disk $D$ whose boundary misses the
vertices,
\begin{equation}\label{polar-bound}
 Y(D)\le CP\bigl(\nu_{\mathcal B}(D)+F_D\bigr).
\end{equation}
Consequently, for $A(D)\ge\pi$,
\begin{equation}\label{joint}
 \nu(D)-A(D)\ge c\left(\sqrt{A(D)}+\frac{Y(D)}P\right)-C F_D .
\end{equation}
\end{lemma}

\begin{proof}
First let $D$ be a transverse polygonal disk. Choose $U$ by
Lemma~\ref{lem:collarW}. The integral over $D\setminus U$ is at most
$C F_D$ since $\psi\le w$. Take $x\in U$ with
$0<d_{\mathcal B}(x)<r_0$. Completeness and local compactness give
a minimizing segment to a nearest $v\in\mathcal B$
\cite[Proposition~2.5.22 and Theorem~2.5.23]{BBI}. Only finitely many possible $v$ occur,
by properness and local finiteness. No vertex occurs in the open
segment. Indeed, a vertex in $\mathcal B$ would be closer to $x$,
and any other vertex would violate the choice of $r_0$.

Use polar coordinates $(\theta,r)$ along rays from $v$, stopping
each ray at its first further vertex or at $r_0$. Write $\Omega_v$
for the open radial range from the origin to the stopping point in each direction,
and $E_v$ for the polar map. The angular variable runs on a circle
of length $\Theta_v$. Spherical development gives the pullback metric
$\dd r^2+\sin^2r\,\dd\theta^2$ even across tile edges. Starting in a
cone chart, continuous dependence along regular segments shows that
$\Omega_v$ is open. The angular Jacobi field has length $\sin r>0$,
so local inverse charts exist. To allow for overlaps we restrict to
\[
 G_v=\{(\theta,s)\in\Omega_v:E_v(\theta,s)\in U,\ 
                  d_{\mathcal B}(E_v(\theta,s))=s\}.
\]
The images cover the required part of $U$. The area formula
\cite{EG} gives an upper bound on its integral by counting every
preimage in the sets $G_v$. Each direction contributes at most
\begin{equation}\label{radialcost}
 \int_0^{r_0}\frac{\sin r}{(\mu+r)^2}\,\dd r
 \le \log(1+r_0/\mu)\le P .
\end{equation}
Thus all $v\in D$ together contribute at most $P\nu_{\mathcal B}(D)$.

For each exterior vertex $v\notin D$ put
\[
 C_v=\{(\theta,r)\in\Omega_v:E_v(\theta,r)\in\partial U,\ 
            (\theta,s)\in G_v\ \text{for some }s>r\}.
\]
The sets $G_v$, $C_v$ and their angular projections are countable
unions of compact sets. Indeed the defining open and closed conditions
for $G_v$ and for the triples $(\theta,r,s)$ above give locally closed
sets in locally compact second countable spaces. Projection preserves
$\sigma$-compactness. Each ray represented in $G_v$ crosses $\partial U$
before reaching its endpoint in $U$, so
$\operatorname{pr}_\theta G_v\subseteq\operatorname{pr}_\theta C_v$.

For $(\theta,r)\in C_v$ let $y=E_v(\theta,r)$ and take the corresponding
$x=E_v(\theta,s)$. The segment to $y$ is the unique shortest segment
from $\mathcal B$ to $y$. Otherwise, appending the tail from $y$ to
$x$ to another minimizer would also give a shortest segment from
$\mathcal B$ to $x$. There can be no corner at the regular point $y$.
Uniqueness for the reversed geodesic, with no intermediate vertex on
either segment, forces the two initial segments to coincide. Thus the
maps $E_v$ together are injective on the disjoint union of the $C_v$.
In particular,
\[
 r(y)=d_{\mathcal B}(y)\ge\dist_S(y,\partial D)\ge c\mu .
\]
On the inverse polar chart of this ray,
$|\dd\theta|\le\dd s/\sin r\le C w\,\dd s$ at $y$.
Partition each $C_v$ into countably many Borel sets, each in an
injectivity chart of $E_v$. Their images in $\partial U$ are Borel
and pairwise disjoint even for different exterior vertices. The
one-dimensional area formula on rectifiable curves \cite{EG} gives
\[
 \sum_{v\notin D}|\operatorname{pr}_\theta G_v|
 \le\sum_{v\notin D}\int_{E_v(C_v)}
             \frac{\dd s}{\sin d_{\mathcal B}}
 \le C\int_{\partial U}w\,\dd s\le C F_D .
\]
Multiple crossings on a single ray can only increase the middle
quantity. Combining this bound with \eqref{radialcost} proves
\eqref{polar-bound}.

For general $D$, use Lemma~\ref{lem:parallel-approx} and the
weighted perimeter convergence proved after it. The vertex sums
are eventually unchanged and $Y$ converges by the bound
$\psi^2\le\mu^{-2}$ and convergence in area of the symmetric
difference. For $A(D)\ge\pi$ the approximating areas are eventually
at least $\pi/2$. The strengthened inequality of Lemma~\ref{charge}
therefore passes to the limit as well. Substitute
$\nu_{\mathcal B}(D)\ge Y(D)/(CP)-F_D$ in that inequality to get
\eqref{joint}.
\end{proof}

\subsection{The conformal density on logarithmic annuli}

For this subsection take $0<\eps\le1/10$. We first normalize the
map for all $q$ and then treat $\mu\le1/100$ using \eqref{joint}.
Let $g:\D\to S$ be a conformal homeomorphism and write
$g^*\dd s=\lambda(z)|\dd z|$. In the coordinates $\zeta=t+i\varphi$,
$z=e^\zeta$, $-\infty<t<0$, put
\[
 h(t,\varphi)=e^t\lambda(e^\zeta),\qquad u(t,\varphi)=\log h(t,\varphi),\qquad
 m(t)=\frac1{2\pi}\int_0^{2\pi}u(t,\varphi)\,\dd\varphi .
\]
Here $m$ denotes the circular mean. Write $A(t),L(t),\nu(t)$ for
the area, perimeter and total angle excess of
$D_t=g(\{|z|<e^t\})$. By \eqref{eq:CS}, the linear bound proved
above and Proposition~\ref{prop:parallel}, we have
\begin{equation}\label{basics}
 A'=\int_0^{2\pi}h^2\,\dd\varphi\ge\frac{L^2}{2\pi},
 \qquad L\ge c\eps A,\qquad L^2\ge A(4\pi-A).
\end{equation}

The curvature is one at regular points, so $\Delta u=-h^2$ there.
At $z_v=g^{-1}(v)$, the logarithm of the density $\lambda$ has
singular part $(\Theta_v/(2\pi)-1)\log|z-z_v|$. Since
$\Delta\log|z|=2\pi\delta_0$, we obtain on the cylinder, in the
sense of distributions,
\begin{equation}\label{liou}
 \Delta u=-h^2+\sum_{g(e^{t_v+i\varphi_v})=v}
       (\Theta_v-2\pi)\delta_{(t_v,\varphi_v)} .
\end{equation}
Each nonzero $z_v$ is counted once per period. On a neighborhood
of any compact subdisk, subtracting the finitely many logarithmic
terms from $\log\lambda$ leaves a $C^2$ function. Indeed, in the
cone coordinate used in Proposition~\ref{prop:unif}, the remaining
factor $1+|w|^{\Theta_v/\pi}$ is $C^2$ since $\Theta_v\ge2\pi$. On circles avoiding
the $z_v$, integration of $\Delta\log\lambda$ over $|z|<e^t$
and differentiation of the term $t$ in $u$ give
\begin{equation}\label{flux}
 m'(t)=1+\frac{\nu(t)-A(t)}{2\pi}.
\end{equation}
If $g(0)$ is a vertex, its contribution is included in $\nu(t)$.
By the mean value formula \cite{Ran}, the circular mean of $\log|z-z_v|$ equals
$\max(t,\log|z_v|)$, with value $t$ for $z_v=0$.
Thus $m$ is locally absolutely continuous, including at the
radii of the vertices. On any open annulus free of vertex preimages,
$m''=-A'/(2\pi)\le0$.

The next argument integrates once over the whole range of intermediate
areas. In particular, the cost $P$ in \eqref{polar-bound} will occur
only once. Write $H=\Lip(g)$. We already know from
Proposition~\ref{prop:unif} that $0<H<\infty$, without any sharp
bound. In the notation above,
\begin{equation}\label{normLip}
 H=\sup_{z\in\D}(1-|z|^2)\lambda(z)/2 .
\end{equation}
Indeed, differentiation at regular points gives one inequality,
and integration along hyperbolic geodesics gives the other.
Precompose with a disk automorphism so that $\lambda(0)\ge H$.
This is possible even if the supremum is not attained. In particular
$g(0)$ is regular.

If $A$ reaches $\pi$, let $a$ be its first such time. Otherwise
put $a=0$. The small area integration in \eqref{eq:integral} now gives
\begin{equation}\label{lengthtotal}
 a-t\le\frac12\log\frac{4\pi-A(t)}{3A(t)}\quad(t<a),
 \qquad H\le\lambda(0)\le\frac2{\sqrt3}\,e^{-a}.
\end{equation}
The second estimate follows by adding $t$ and using
$A(t)e^{-2t}\to\pi\lambda(0)^2$. We may therefore assume $a<-1$.
By \eqref{basics}, $A'\ge c\eps^2 A^2$.
Consequently the interval on which $A\ge\eps^{-2}$ has length at most
$C$, by integration of $A'/A^2$. Take $b$ to be the earlier of
$-1$ and the time at which $A$ reaches $\eps^{-2}$, omitting the
latter if it does not exist. Thus $a<b$, $-b\le C$, and
$\pi\le A\le\eps^{-2}$ on $[a,b]$.

\begin{proof}[Uniform estimate for $\mu\le1/100$]
Use $Y(t)=Y(D_t)$, $F(t)=F_{D_t}$, and $M=\log(e/\eps)\ge P$.
The area formula and polar integration show that $Y$ is locally
absolutely continuous, nondecreasing, and
\[
 Y'(t)=\int_0^{2\pi}\psi(g(e^{t+i\varphi}))^2 h(t,\varphi)^2\,\dd\varphi
 \quad\text{for almost every }t .
\]
Thus $w\le C+\psi$ and Cauchy--Schwarz give
$F(t)\le C(\sqrt{A'(t)}+\sqrt{Y'(t)})$ almost everywhere.
The circles through vertices form a locally finite exceptional set.
Equations \eqref{joint} and \eqref{flux} imply on $[a,b]$
\begin{equation}\label{coercive}
 m'\ge Q-C F,\qquad
 Q(t)=1+c\left(\sqrt{A(t)}+Y(t)/P\right)
\end{equation}
almost everywhere. Here $Q$ is nondecreasing, absolutely continuous
and $Q(a)\ge 1+c\sqrt\pi>1$. In particular,
\begin{align}
 \int_a^b\frac{F^2}{Q^2}\,\dd t
 &\le C\int_a^b\frac{A'}{A}\,\dd t
       +C\int_a^b\frac{Y'}{(1+cY/P)^2}\,\dd t\notag\\
 &\le C\log(\eps^{-2}/\pi)+
       \frac{CP}{c}\left[\frac1{1+cY(a)/P}-\frac1{1+cY(b)/P}\right]
 \le C'M .\label{singlecost}
\end{align}

It remains to control the signed term $m'/Q$ without losing a factor
depending on $H$. By \eqref{normLip}, $h\le 2H e^t/(1-e^{2t})$
for $t<0$. Hence $m(t)\le U:=\log H+C_0$ for $t\le-1$, with
an absolute $C_0$. At the other end,
$m(t)-t\to\log\lambda(0)$ as $t\to-\infty$. Since $\nu\ge0$,
\eqref{flux} gives
\[
 m(a)\ge a+\log\lambda(0)-\frac1{2\pi}\int_{-\infty}^a A(t)\,\dd t
 \ge a+\log H-C .
\]
For the last inequality we used $A'\ge3A/2$ while $A\le\pi$,
so the integral is at most $2\pi/3$.
Integration by parts, with $Q'\ge0$, now gives
\begin{equation}\label{signedmean}
 \int_a^b\frac{m'}Q\,\dd t
 =\frac{m(b)-U}{Q(b)}-\frac{m(a)-U}{Q(a)}
   +\int_a^b\frac{(m-U)Q'}{Q^2}\,\dd t
 \le\frac{-a+C}{1+c\sqrt\pi}.
\end{equation}
In particular the coefficient of $-a$ is strictly less than one.
Dividing \eqref{coercive} by $Q$ and applying \eqref{singlecost}
and \eqref{signedmean}, we find, for $T=b-a$,
\[
 T\le\frac{T+C}{1+c\sqrt\pi}+C\sqrt{TM}.
\]
With $\delta=1-(1+c\sqrt\pi)^{-1}>0$, the last term is at most
$\delta T/2+C^2M/(2\delta)$. Hence $T\le C'M$, so
$-a=T-b\le C''M$. By \eqref{lengthtotal},
$\log^+H\le C\log(e/\eps)$, uniformly even when $\mu/\eps$
is unbounded.
\end{proof}

\subsection{The optimal angle ratio and deformation of the surface}\label{mob:flatsec}

\begin{proof}[Proof of \eqref{mob:opt} in Theorem~\ref{mob:main}]
Take $q=q_0$ in \eqref{mob:cut}. Then $1<q_0<3$ and $b(q_0)=R_0$.
Lemma~\ref{mob:truncate} and Proposition~\ref{mob:critical} give the lower bound $1/q_0$.
Every transformation of side lengths takes the equilateral triangle of circumradius $R_0$
to a Euclidean equilateral triangle. The respective angles are $\pi q_0/3$ and $\pi/3$,
which proves optimality even if monotonicity is relaxed to nondecreasing.
The derivative at zero was computed after \eqref{mob:cut}, and
Lemma~\ref{mob:truncate} gives the stated equality case.
\end{proof}

Set $R_0=b(q)-\eps>0$, so $q_0<q$ even if $q=3$. In the transformation above
use $q_0$ as parameter, so $h=\cos R_0=\sin\mu$ and $B=\sin R_0$,
with $k,d$ chosen accordingly. Here $h$ is a constant, independent
of the cylindrical coordinates used above. Following \cite[pp.~568--569]{BE}, replace the tiles
of $S$ by the corresponding Euclidean triangles and glue along matching sides by
arclength. Denote the resulting surface by $S_0$.

\begin{lemma}\label{mob:distortion}
There is a homeomorphism $\Phi:S\to S_0$ satisfying
\begin{equation}\label{mob:bilip}
 \Lip(\Phi)\le C h^{-2},\qquad \Lip(\Phi^{-1})\le C h^{-2},
 \qquad \|D\Phi\|^2\le C h^{-2}J_\Phi\quad\text{a.e.}
\end{equation}
Here $J_\Phi$ is the area Jacobian and $C$ is absolute.
Every relatively compact rectifiable Jordan disk in $S_0$ satisfies $L^2\ge4\pi A$.
\end{lemma}
\begin{proof}
Project each tile from the center of the sphere onto its chord triangle and map
the latter affinely onto the new triangle, preserving the correspondence of vertices.
The inverse projection is $X\mapsto X/|X|$. The chord plane has distance
$H=\cos R\ge h$ from the origin, so the singular values of this inverse are
$1/|X|$ and $H/|X|^2$. Since $H\le|X|\le1$, the norms in both directions
are bounded by $1/h$ and the ratio of the singular values is at most $1/h$.
On a common side of length $\ell$, the point at distance $r$ from its initial
endpoint projects to the fraction $\sin r/(\sin r+\sin(\ell-r))$ of the chord.
The affine map preserves this fraction, so the maps agree along edges.
The inverse maps agree as well. Local finiteness now gives a homeomorphism.

Order the sides by $s_1\le s_2\le s_3$. Write $u=x_2$ and $v=\widehat\alpha_2$
for the middle angles of the chord and transformed triangles. Normalize the longest
side of each triangle to one and denote the remaining sides in increasing order by
$a,b$ and $a',b'$. Then $a'\ge a$, $b'\ge b$ and
$v\ge\min(u,\pi/4)$ by \eqref{mob:middle}. Let $t=\sin R/B\le1$.
If $s_3\le d$, the affine map is a similarity with ratio $(1+kd)^{-1}$,
bounded above and below by absolute positive constants.
Otherwise $\sin x_3=\sin(x_1+u)\le x_1+u\le2u$, so
\[
 2u\ge \sin x_3=s_3/t\ge s_3>d=\gamma h .
\]
Each side is scaled by a factor in $[(1+k)^{-1},1]$, with $1+k\le C/h$.
For $s_3>d$, put
\[
 m=\frac{a'}a=\frac{1+ks_3}{1+k\max\{s_1,d\}},\qquad
 1\le m\le1+2ku\le C u/h .
\]
Divide the linear part of the affine map by the scale factor of the longest side
and take that side along the first axis. The resulting matrix is
\[
 M=\begin{pmatrix}1&(m\cos v-\cos u)/\sin u\\0&m\sin v/\sin u\end{pmatrix}.
\]
Consequently
\begin{equation}\label{mob:matrix}
 \frac{\|M\|^2}{\det M}\le
 \frac{\operatorname{tr}(M^{\mathsf T}M)}{\det M}
 =\frac{m+m^{-1}-2\cos u\cos v}{\sin u\sin v}.
\end{equation}
The same numerator controls the inverse, since
\[
 \|M^{-1}\|^2
 \le\frac{\operatorname{tr}(M^{\mathsf T}M)}{(\det M)^2}
 =\frac{m+m^{-1}-2\cos u\cos v}{m\sin^2 v}.
\]
For $v\ge\pi/4$, the numerator is at most $2m$, so
\eqref{mob:matrix} is at most $Cm/u\le C/h$ and $\|M^{-1}\|\le C$.
If $v<\pi/4$, then $u\le v$, and $a'\le b'$ and $(a')^2+(b')^2<1$
give $a'\le1/\sqrt2$. Hence
\[
 \cos v=\frac{a'}2+\frac{1-(b')^2}{2a'}
 \le\frac{\cos u}m+\frac{a'}2(1-m^{-2}),\qquad
 1-\cos v\ge(1-1/\sqrt2)(1-m^{-1}).
\]
It follows that $m+m^{-1}-2=m(1-m^{-1})^2\le Cmv^4$
and $1-\cos u\cos v\le v^2$. The numerator is therefore at most $Cmv^2$.
Again $\|M^{-1}\|\le C$, and \eqref{mob:matrix} is at most $Cmv/u\le C/h$.

Restoring the longest side scale $(1+ks_3)^{-1}$ bounds the inverse
affine norm by $C(1+k)\le C/h$. For the forward norm, the two unit
side vectors meeting at angle $u$ are mapped to vectors of length at
most one. The coefficients in this basis of any unit vector have
absolute value at most $1/\sin u\le C/h$. Thus the two affine norms
and the affine singular value ratio are each bounded by $C/h$, also
in the similarity case. Composition with the projection proves
\eqref{mob:bilip} on each tile. The intrinsic gluing metrics are infima
of lengths of chains of tile segments, so the Lipschitz bounds hold
globally. The edges form an area-zero set.

We verify that the new tiles are isometrically embedded for the
intrinsic distance of $S_0$. By \eqref{mob:bilip} and completeness of
$S$, the length space $S_0$ is complete. The homeomorphism $\Phi$
preserves simple connectivity, noncompactness and local finiteness of
the triangulation. Unfolding across an open edge gives a flat chart.
At a vertex, Lemma~\ref{mob:truncate} gives a Euclidean cone whose link
is a circle of length at least $2\pi q/q_0>2\pi$. Such a circle is
$\operatorname{CAT}(1)$, since a geodesic triangle of perimeter less
than $2\pi$ lies in a proper arc and is degenerate. The cone criterion
\cite[Theorem~II.3.14]{BH} gives local $\operatorname{CAT}(0)$ at the
vertex. The Cartan--Hadamard theorem \cite[Theorem~II.4.1]{BH} now
gives global $\operatorname{CAT}(0)$.

A straight segment in a closed tile is a local geodesic, including
when it lies along an edge, by unfolding. A vertex can occur only at
an endpoint, where the radial segment minimizes distance in the cone.
Every local geodesic in a $\operatorname{CAT}(0)$ space is minimizing
\cite[Proposition~II.1.4]{BH}. Thus distances between all pairs of
points of the tile agree with their Euclidean distances.

It remains to bound the circumradii. The normalized sides adjacent to
the largest angle do not decrease,
so $\pi/3\le\widehat\alpha_3\le x_3$. Hence
$\sin\widehat\alpha_3\ge(\sqrt3/2)\sin x_3$. The longest side is at most
the chord length $2\sin R\sin x_3$, so all new circumradii are at most
$2/\sqrt3$. Theorem~\ref{thm:flat} with angle parameter $q/q_0>1$
now gives the quadratic isoperimetric inequality.
\end{proof}

Since $h\ge2\mu/\pi$ and the ratio of the singular values is
$\|D\Phi\|^2/J_\Phi$ almost everywhere, \eqref{mob:bilip}
proves \eqref{mob:best} and completes the proof of
Theorem~\ref{mob:main}.

\begin{proof}[Completion of the proof of \eqref{lipn}]
Suppose first that $0<\eps\le1/10$. For the full range $1<q\le3$,
let $g:\D\to S$ be a conformal homeomorphism, $D_t=g(\{|z|<e^t\})$
and $A(t)=\Area(D_t)$ for $t<0$. The inequalities in \eqref{basics}
follow from \eqref{eq:CS} and Theorem~\ref{thm:BE} throughout this range.
Write
$\widetilde A(t),\widetilde L(t)$ for the area and perimeter of $\Phi(D_t)$.
By \eqref{mob:bilip},
\[
 c h^4 A(t)\le\widetilde A(t)\le C h^{-4}A(t).
\]
Apply the area formula tile by tile to
$\widetilde g(t,\varphi)=\Phi(g(e^{t+i\varphi}))$ in logarithmic coordinates.
The continuous pullback density of $g$ and \eqref{mob:bilip} make $\widetilde g$
locally Lipschitz, including at vertex preimages. Edge preimages away
from vertices are smooth arcs and therefore have area zero.
On one period, $\widetilde g$ is one-to-one apart from the seam, so for $s<t<0$
\[
 \widetilde A(t)-\widetilde A(s)
 =\int_s^t\int_0^{2\pi}J_{\widetilde g}(\tau,\varphi)\,\dd\varphi\,\dd\tau .
\]
Thus $\widetilde A$ is locally absolutely continuous. Conformal
precomposition preserves the singular value ratio, so
$|\partial_\varphi\widetilde g|^2\le Ch^{-2}J_{\widetilde g}$ almost everywhere. By Fubini's theorem,
for almost every $t$ the edge preimages have angular measure zero and
\begin{equation}\label{mob:area}
 4\pi\widetilde A\le\widetilde L^2
 \le 2\pi\int_0^{2\pi}|\partial_\varphi\widetilde g|^2\,\dd\varphi
 \le C h^{-2}\widetilde A'.
\end{equation}
Integrating on the interval where $\pi\le A(t)\le\eps^{-2}$ gives
\[
 \big|\{t:\pi\le A(t)\le\eps^{-2}\}\big|
 \le C h^{-2}\log(C h^{-8}\eps^{-2})
 \le C\mu^{-2}\log(e/\eps),
\]
since $h=\sin\mu\ge2\mu/\pi$ and $\mu\ge\eps$.
Where $A\ge\eps^{-2}$, \eqref{basics} gives $A'\ge c\eps^2 A^2$,
so this interval has bounded length. Thus the time $-a$ in
\eqref{lengthtotal} is at most $C\mu^{-2}\log(e/\eps)+C$ for the
normalized map, giving the same bound for $\log^+\Lip(g)$.
For $\mu\ge1/100$ this is at most $C'\log(e/\eps)$, with an
absolute constant. The preceding subsection gives that conclusion
for $\mu\le1/100$. For $\eps>1/10$ the same surface satisfies
\eqref{eq:hyp} with gap $1/10$. Increasing the absolute prefactor
since $\eps<\pi/2$ proves \eqref{lipn} in the entire range.
By Schwarz--Pick the same bound applies to every holomorphic
map $\D\to S$.
\end{proof}

\Needspace{12\baselineskip}
\section{Critical radii, lower bounds and counterexamples}\label{sec:examples}

In all the constructions below we glue nondegenerate spherical triangles
along corresponding short sides of a locally finite triangulation of the
plane. The length metric induces the plane topology. Indeed, near each
point finitely many sectors give a round or conical disk, and a path from
the center exiting that disk has length at least its radius. We verify
separately that global paths cannot shorten distances within a tile.

\subsection{The weighted criterion and the critical equilateral tiling}

\begin{example}\label{ex:large}
There is a complete spherical cone surface satisfying the hypotheses of
Theorem~\ref{thm:general} with infinitely many faces of area greater
than $m$ and with no positive lower bound on the individual angles.
Its triangulation fails \eqref{eq:hyp} for every $1<q\le3$.
\end{example}

\begin{proof}
Take the combinatorics of the regular hyperbolic tessellation $\{3,9\}$,
whose existence follows from the usual regular tessellation criterion
$1/3+1/9<1/2$ \cite{Coxeter}. Give each edge length $\pi/2$ initially.
Use the edge graph of the tessellation to measure combinatorial distance.
Choose faces and single edges alternately, requiring every vertex of
the new face or edge to be at distance greater than two from all the
vertices previously chosen. Each step excludes only finitely many
vertices and their incident edges and faces, so infinitely many choices
of each kind are possible. The closed star of a vertex is the union of
the closed faces containing it. Two intersecting closed stars have a
vertex in common, so their centers have combinatorial distance at most
two. Thus the unions of the closed stars of the vertices of distinct
chosen faces or edges are pairwise disjoint.

On each chosen face change all
three lengths to $\ell=\arccos(-2/5)<2\pi/3$. Change the chosen single edges
to lengths $s_j\in(0,\pi/2)$ tending to zero. Use spherical triangles
with these lengths and glue by arclength.

Let $\gamma$ be the angle of a large equilateral face. By the
spherical cosine law,
\[
 \cos\gamma=\frac{\cos\ell-\cos^2\ell}{\sin^2\ell}
             =\frac{\cos\ell}{1+\cos\ell}=-\frac23 .
\]
Hence $2\pi/3<\gamma<3\pi/4$. Each other tile
has sides $\pi/2,\pi/2,t$ with $t$ equal to $\pi/2,\ell$ or $s_j$.
Its base angles are right angles and its apex angle and area are $t$.
For each tile, $\cos R$ is the distance from the origin to the
plane of the three unit vectors representing its vertices.
For a large triangle their average is the foot of the perpendicular,
so $\cos^2 R=(3+6\cos\ell)/9=1/15$. For the other triangles take
the vectors $(0,0,1)$ and $(\cos(t/2),\pm\sin(t/2),0)$.
Their plane has equation $x+z\cos(t/2)=\cos(t/2)$, whence
\[
 \cos R=\frac{\cos(t/2)}{\sqrt{1+\cos^2(t/2)}}\ge\sqrt{3/13}.
\]
Thus all circumradii are bounded away from $\pi/2$.

The three neighbors of a large face have distinct vertices opposite
their respective shared edges. Indeed, if the neighbors of $ABC$ across
$AB$ and $AC$ had the same opposite vertex $P$, the faces $ABC,ABP,ACP$
would give a three-cycle $BCPB$ in the link of $A$, which is a
nine-cycle. Together with the separation of the closed stars this shows
that at most one angle at any vertex differs from a right angle.
At the endpoints of a short edge the total angle is still $9\pi/2$,
and at each vertex opposite that edge it is $8\cdot\pi/2+s_j=4\pi+s_j$.
The total angles at the vertices of a large face and at the three opposite
vertices are $4\pi+\gamma$ and $4\pi+\ell$, respectively. All other
vertices retain $9\pi/2$.
Thus $\inf_v\Theta_v=4\pi$ and the infimum of the face angles is zero.
The angle condition in \eqref{eq:hyp} would force $q\le2$.
By \eqref{eq:threshold}, this would give $M(b(q))\le\pi$, whereas
a large face has area $3\gamma-\pi>\pi$.

Group each large face with its three neighbors and leave all other
tiles as singletons. A four-face group has mean area
\begin{equation}\label{eq:group}
 \frac{3\gamma-\pi+3\ell}{4}<\frac{13\pi}{16}<m=\frac{7\pi}{8}.
\end{equation}
For a finite family $\mathcal F$ only partially selected groups can
make a positive contribution to its excess. Since $\ell<m$, a positive contribution requires
that $\mathcal F$ contain the large face and omit at least one of its
neighbors. If $j$ neighbors are selected, the contribution is
\[
 (3\gamma-\pi-m)+j(\ell-m)\le 3\gamma-\pi-m .
\]
The dual edge joining the large face to an omitted neighbor belongs to
$\partial\mathcal F$ and has weight $\min\{3\gamma-\pi,\ell\}=\ell$.
Choose one such edge for each group with positive contribution. The
chosen edges are distinct, so summation gives \eqref{eq:cut} with
$\Lambda=(3\gamma-\pi-m)/\ell$. Take $d=2\pi>2m$. Since
$\Theta_v\ge4\pi$, we have $\Delta=0$ and \eqref{eq:deficit} holds.

\Needspace{10\baselineskip}
It remains to verify that each tile embeds isometrically and that the
surface is complete. Partition the vertices into blocks, one triple
for each large face, one pair for each short edge and a singleton for
each remaining vertex. Denote this partition by $\mathcal B$. For each
$B\in\mathcal B$ take a real Euclidean space $H_B$ of dimension $|B|$
and form the Hilbert direct sum
\[
 \mathcal H=\bigoplus_{B\in\mathcal B} H_B .
\]
Assign unit vectors in $H_B$ to the vertices of $B$, with pairwise
inner products $-2/5$ for a triple and $\cos s_j$ for a pair. Such vectors
exist since the corresponding Gram matrices have positive eigenvalues
$1/5,7/5,7/5$ and $1\pm\cos s_j$, respectively. Vectors from different
blocks are orthogonal. Hence the inner product of the vectors at the
ends of any edge is the cosine of its length.

Map each tile isometrically onto the spherical triangle spanned by its
three vectors in the unit sphere of $\mathcal H$. Adjacent maps agree
on the common short arc and thus define a map $F$. Write $d_{\angle}$
for angular distance on the unit sphere. Applying the triangle inequality
along each chain of paths in successive tiles and then taking the infimum
of the lengths gives
\[
 \|F(x)-F(y)\|=2\sin\!\left(\frac{d_{\angle}(F(x),F(y))}{2}\right)
 \le d_{\angle}(F(x),F(y))\le d_S(x,y).
\]
If $x,y$ lie in a common tile, the short arc in that tile realizes
the angular distance. Thus gluing preserves distances within each tile.

For any intrinsic Cauchy sequence $(x_n)$, the preceding inequality
implies that $F(x_n)$ converges in norm to a unit vector $u\in\mathcal H$.
As $\sum_{B\in\mathcal B}\|\operatorname{proj}_{H_B}u\|^2=1$, the
projection of $u$ onto $H_B$ is nonzero for some fixed $B$. By continuity,
$\operatorname{proj}_{H_B}F(x_n)\ne0$ for all sufficiently large $n$.
A tile with no vertex in $B$ maps into $H_B^\perp$. It follows that the
tail lies in the union of the closed stars of the vertices in $B$.
This is a finite union of compact tiles, so $(x_n)$ has a convergent
subsequence. The Cauchy property gives convergence of the entire sequence.
\end{proof}

\begin{example}\label{ex:critical}
For every $1<q<3$ there is a complete spherical cone surface
conformally equivalent to $\C$ such that
\begin{equation}\label{eq:critical}
 \Theta_v=2\pi q\quad\text{at every vertex},\qquad
 R(T)=b(q)\quad\text{on every face}.
\end{equation}
\end{example}

\begin{proof}
Replace each face of the regular triangular tiling of the plane by
a spherical equilateral triangle of circumradius $b(q)$. By
Lemma~\ref{lem:trianglearea} and \eqref{eq:threshold} its area is $\pi(q-1)$, so each angle is
$\pi q/3$. Six faces meet at each vertex, giving \eqref{eq:critical}.

Choose a lattice basis at angle $\pi/3$ and color $(i,j)$ by
$i+2j\bmod 3$. The differences between adjacent lattice points are
$\pm(1,0),\pm(0,1),\pm(1,-1)$, so adjacent vertices have different
colors and every triangle has all three colors. Fold each face
isometrically onto the same model triangle according to these colors.
The maps agree on common sides. The resulting map is $1$-Lipschitz
for the glued metric, as is seen by comparing lengths of chains of
segments in the faces. Thus distances within a face cannot decrease
under the gluing.

Two independent lattice translations generate a free, properly
discontinuous action by orientation-preserving isometries. The quotient
is a compact topological torus and the projection is a local isometry.
For completeness, the projection of a Cauchy sequence converges on
the torus. Take an evenly covered ball about the limit. Eventually
the projected terms lie in the concentric ball of half the radius,
and any two terms upstairs can be joined by a path shorter than
half the radius. Its projection stays in the larger ball, so the
tail lies in a single sheet and converges. The projection is locally
conformal also in cone coordinates. The quotient is thus a compact
Riemann surface of genus one, whose universal cover is conformally
the plane \cite{Forster}.

We can also check directly that the linear isoperimetric inequality fails.
Write $s$ for the length of a spherical edge. A triangular region with
$n$ lattice edges on each side has $2j-1$ faces in row $j$ and hence
$\sum_{j=1}^n(2j-1)=n^2$ faces. For the corresponding disk we have
\[
 \frac{A}{L}=\frac{n^2\pi(q-1)}{3ns}
 =\frac{n\pi(q-1)}{3s}\longrightarrow\infty .
\]
\end{proof}

\subsection{A parabolic surface with small tile areas}

The equilateral triangle in Example~\ref{ex:critical} degenerates as
$q$ tends to $3$. To treat the endpoint we use triangles in a spherical
lune. Varying the lengths of their two meridional sides will allow us to
prescribe a sequence of short separating curves while keeping the surface
complete.

Let $p\ge4$ be even and $k\ge3$ an integer such that $1/p+1/k<1/2$.
Start with the regular tessellation $\{p,k\}$ of the hyperbolic plane
by $p$-gons, with $k$ polygons at each vertex \cite{Coxeter}. We use the
hyperbolic metric only to specify the combinatorics and to select finite
regions. The edge graph is bipartite. Indeed, each simple edge cycle
bounds finitely many polygons. Counting their sides with multiplicity
gives an even number, and each interior edge occurs twice. Thus every
simple cycle has even length. Join the center of each polygon to all its
vertices to obtain a locally finite triangulation of the plane.

Fix $0<\theta<\pi$ and $t_0=1/10$. Let $N$ and $P=-N$ be the north
and south poles of the unit sphere, and choose equatorial unit vectors
$U_0,U_1$ making an angle $\theta$. Assign a number $0<t_v\le t_0$ to
each original vertex $v$. If $v$ has color $i\in\{0,1\}$, assign to it
the point
\[
 V_v=N\cos t_v+U_i\sin t_v .
\]
Assign $P$ to every polygon center. The triangle formed by an original
edge $vw$ and the center of either incident polygon is modeled on
$PV_vV_w$. Glue these triangles by isometries of corresponding sides
according to the triangulation. Vertices with the same spherical image
remain distinct.

\begin{lemma}\label{tile}
Each closed tile is isometrically embedded in the resulting surface.
Its angle at the polygon center is $\theta$, both base angles exceed
$\theta$, and its area is less than $2\theta$. With $a_v=\cot(t_v/2)$
and $a_w=\cot(t_w/2)$, its circumradius satisfies
\begin{equation}\label{rad}
 \cot R(T)=\frac{\sin\theta}
 {\sqrt{a_v^2+a_w^2-2a_va_w\cos\theta}} .
\end{equation}
\end{lemma}

\begin{proof}
The absolute determinant of $P,V_v,V_w$ is
$\sin t_v\sin t_w\sin\theta>0$. Hence the three linear equations
requiring a vector to have scalar product one with each of these vectors
have a unique solution. After normalization this vector has the same
positive scalar product with all three vertices. They thus lie in an open
hemisphere. Take their spherical convex hull, consisting of the normalized
nonzero linear combinations with nonnegative coefficients. In particular
$N=-P$ is excluded, since the three vectors are linearly independent.

The isometries onto the model triangles agree on the common short arcs
and define a continuous map $F:S\to\Sph$. By comparing lengths along
finite chains of segments in the tiles and taking the infimum, we obtain
\[
 d_{\Sph}(F(x),F(y))\le d_S(x,y).
\]
For $x,y$ in the same tile, the shorter spherical arc joining their
images lifts to that tile, so equality holds.

The two meridians meet at angle $\theta$. The triangle lies in the
corresponding lune of area $2\theta$ and omits a neighborhood of $N$
in that lune. Write $\beta_v$ for the base angle at $V_v$. Project
$V_w$ orthogonally onto the tangent plane at $V_v$. Its components
along the unit tangent $-\sin t_v\,N+\cos t_v\,U_i$ pointing toward $P$
and the transverse unit tangent pointing into the lune are
\[
 -\sin t_v\cos t_w+\cos t_v\sin t_w\cos\theta,
 \qquad \sin t_w\sin\theta .
\]
Taking their ratio gives
\[
 \cot\beta_v-\cot\theta
 =\frac{(\cos t_v-1)\cos\theta-\sin t_v\cot t_w}{\sin\theta}
 \le \frac{\sin t_v}{\sin\theta}
       \left(\tan(t_v/2)-\cot t_w\right)<0.
\]
Here $1-\cos t_v=\sin t_v\tan(t_v/2)$ and both colatitudes are at
most $1/10$. Thus $\beta_v>\theta$, and interchanging the vertices
gives $\beta_w>\theta$. The total angle is $p\theta$ at each polygon
center and greater than $2k\theta$ at each original vertex.

Let $Z=-N\cos R+Y\sin R$ be the unit normal to the plane of the
circumcircle with $Z\cdot P=\cos R>0$, where $Y$ is an equatorial
unit vector. From $Z\cdot V_v=Z\cdot P$ we get
\[
 Y\cdot U_i=\cot R\,\frac{1+\cos t_v}{\sin t_v}=a_v\cot R .
\]
In equatorial coordinates with $U_i=(1,0)$ and
$U_{1-i}=(\cos\theta,\sin\theta)$, the two scalar products give
\[
 1=|Y|^2=\cot^2R\,\left(a_v^2+
          \frac{(a_w-a_v\cos\theta)^2}{\sin^2\theta}\right).
\]
This proves \eqref{rad}. In particular, for $t_v=t_w=t$ we have
\begin{equation}\label{equal}
 \cot R=\cos(\theta/2)\tan(t/2).
\end{equation}
\end{proof}

The function $\rho(x)=d_{\Sph}(N,F(x))$ is $1$-Lipschitz and agrees
with colatitude on each model triangle. When $t_v=t_w=t$, the base
lies in the convex cap $\rho\le t$. Its chord has length
$2\sin t\sin(\theta/2)$, so the base has length
\begin{equation}\label{base}
 s(t)=2\arcsin(\sin t\sin(\theta/2))\le2t.
\end{equation}
If $t_v,t_w\ge b>0$, then throughout the tile
\begin{equation}\label{belt}
 \rho\ge a(b):=\arctan(\cos(\theta/2)\tan b)>0.
\end{equation}
Indeed, for $U=(U_0+U_1)/|U_0+U_1|$, each $X\in\{P,V_v,V_w\}$
satisfies $U\cdot X\ge\cos(\theta/2)\tan b\,(N\cdot X)$. This
inequality is preserved by nonnegative linear combinations and
normalization. In the northern hemisphere it gives
$\sin\rho\ge U\cdot X\ge\cos(\theta/2)\tan b\cos\rho$, as required.

\begin{proof}[Proof of Theorem~\ref{negative}]
Choose $0<\theta<\min(\pi/2,m/2)$ and then choose $p$ even and $k$
large enough that $p\theta\ge6\pi$, $2k\theta\ge6\pi$ and
$1/p+1/k<1/2$. For every choice of the colatitudes, Lemma~\ref{tile}
gives
\[
 \Theta_v\ge6\pi,\qquad \angle_v T\ge\theta,\qquad
 \sup_T |T|\le2\theta<m .
\]

In the original edge graph choose pairwise disjoint simple cycles
$C_1,C_2,\ldots$ bounding strictly nested disks that exhaust the plane.
To see that this is possible, fix a base point off the edge graph.
Take all the closed polygons that meet a closed hyperbolic ball centered
there. There are only finitely many. In the sum of their positively
oriented boundaries all interior edges cancel. The remaining edges are
disjoint from the ball, since both polygons incident to an edge meeting
the ball were selected. The resulting chain has winding number one about
the base point. At each vertex the indegree equals the outdegree, so
the chain decomposes into directed simple cycles. At least one encloses
the base point and hence the entire ball. At the next step take a ball
containing the preceding closed disk in its interior, and let the radii
tend to infinity. This determines the cycles before any spherical lengths
are assigned.

Give the vertices on the even cycles and all original vertices on none
of the cycles the value $t_0$. Let $D_j$ be the open disk bounded by
$C_{2j-1}$ and put
\[
 M_j=\#\{T\in\mathcal T:\operatorname{int}T\subset D_j\}.
\]
This counts all tiles on the inside, including those with a side
or a vertex on the cycle. The number is finite, positive and
determined before the metric is chosen. On $C_{2j-1}$
give every vertex the common colatitude $\tau_j$, where
\begin{equation}\label{tchoice}
 a=a(t_0),\qquad \tau_j=a\exp(-j^2 M_j).
\end{equation}
By the cap property and \eqref{belt}, we have $\rho\le\tau_j$ on
$C_{2j-1}$ and $\rho\ge a$ on $C_{2j}$. Along any path from the base
point to the exterior of $C_{2n}$, the first hitting times of the
cycles are strictly increasing by nesting. The portion
from each odd cycle to the next even cycle has length at least
$a-\tau_j\ge a(1-e^{-1})$. Thus every bounded ball about the base point
is contained in a compact disk made of finitely many closed tiles. Every
Cauchy sequence converges, proving completeness. By \eqref{equal}, each
tile adjacent to an edge of $C_{2j-1}$ satisfies
$\cot R=\cos(\theta/2)\tan(\tau_j/2)\to0$, whereas \eqref{rad} gives
$R<\pi/2$ on every tile.

Each cycle is a Jordan curve. Each edge of $C_{2j-1}$ belongs to at
least one of the $M_j$ tiles on its inner side, so there are at most
$3M_j$ such edges. By \eqref{base},
\begin{equation}\label{length}
 L(D_j)\le6M_j\tau_j\longrightarrow0,\qquad A(D_j)\ge A(D_1)>0 .
\end{equation}
Here $xe^{-j^2x}\le e^{-j^2}$ for $x\ge1$. Thus no finite linear
isoperimetric constant exists.

To determine the conformal type, fix a neighborhood $K$ of the base
point with compact closure in $D_1$. Since every closed tile avoids
$N$, we may fix $0<b<\min_{\overline K}\rho$. For $\tau_j<b$, put
\[
 u_j(x)=
 \begin{cases}
 \displaystyle\max\left\{0,\min\left\{1,
 \frac{\log(\rho(x)/\tau_j)}{\log(b/\tau_j)}\right\}\right\},&x\in D_j,\\[3pt]
 0,&x\notin D_j.
 \end{cases}
\]
The traces agree on $\partial D_j$ since $\rho\le\tau_j$ there. Thus
$u_j$ is continuous, compactly supported and equal to one on $K$.
Write $\en(u)=\int_S|\nabla u|^2\,\dd A$. In polar coordinates
$(\rho,\phi)$ about $N$, each tile has angular width at most
$\theta$, with $|\nabla\rho|=1$ almost everywhere and area element
$\sin\rho\,\dd\rho\,\dd\phi$. Hence for all sufficiently large $j$,
\begin{equation}\label{energy}
 \en(u_j)\le
 \frac{M_j\theta}{\log^2(b/\tau_j)}
 \int_{\tau_j}^{b}\frac{\sin r}{r^2}\,\dd r
 \le\frac{M_j\theta}{j^2M_j+\log(b/a)}
 \le\frac{2\theta}{j^2}.
\end{equation}
Only the tiles inside the odd cycle enter this estimate.

We apply the capacity criterion \cite{AS} directly. The functions are Lipschitz on each tile and agree along shared edges.
Near a cone point of angle $2\pi\lambda$, the coordinate
$z=\tan(r/2)^{1/\lambda}e^{i\phi/\lambda}$ in terms of the spherical
radius and cone angle gives length density
$2\lambda|z|^{\lambda-1}/(1+|z|^{2\lambda})$. It is locally bounded
since $\lambda\ge1$. Thus $u_j$ is locally Lipschitz in conformal
coordinates, and the density cancels in the Dirichlet integral.

If $S$ were conformally equivalent to $\D$, we could normalize the map
so that the image of $K$ contains a closed disk $|z|\le r_0$ for some
$0<r_0<1$. For any locally Lipschitz function $u$ compactly supported
in $\D$ and equal to one on this disk, the Cauchy--Schwarz inequality
along almost every radius gives
\[
 1\le\left(\int_{r_0}^{1}|\partial_r u|^2r\,\dd r\right)
          \left(\int_{r_0}^{1}\frac{\dd r}{r}\right).
\]
Integration in the angular variable yields
$\en(u)\ge2\pi/\log(1/r_0)>0$, contradicting \eqref{energy}.
By the uniformization theorem $S$ is conformally equivalent to $\C$.
The same argument excludes a quasiconformal homeomorphism onto $\D$.
Indeed, a quasiconformal change of variables increases Dirichlet energy
by at most its dilatation \cite{LV}. The resulting continuous compactly
supported Sobolev functions are absolutely continuous on almost every
radius between $r_0$ and $1$, by applying the slicing theorem in polar
coordinates on a compact annulus containing the transition region.
\end{proof}

For both cases of the area variant of \cite[Remark~3]{BE}, it suffices
to take $(p,k,\theta)=(18,9,\pi/3)$. Then $\sup_T|T|\le2\pi/3<\pi$.
For any fixed $1<q\le3$ we can instead choose $2\theta<\pi(q-1)$.
For $1<q<3$, Example~\ref{ex:critical} shows that the non-strict
condition $R(T)\le b(q)$ does not suffice. At $q=3$ the present
construction shows more. Even if $R(T)<b(3)$ on every tile, the
conclusion can fail when $\sup_T R(T)=b(3)$.

\subsection{Lower bounds from nested annuli}

We now construct a family with $q=3$ and a positive radius gap $\eps$.
The same family gives the lower bounds in \eqref{ison} and \eqref{lip3}.
We use two isosceles triangles with a common base length. Set
$\theta=6\pi/7$ and
\begin{equation}\label{scale}
 t=2\arctan\!\left(\frac{\tan\eps}{\cos(\theta/2)}\right),\qquad
 s=2\arcsin(\sin t\sin(\theta/2)).
\end{equation}
Put
\[
 \gamma_0=\frac{4\pi}{5},\qquad \gamma=\gamma_0+t,\qquad
 \tau=\arcsin\!\left(\frac{\sin t\sin(\theta/2)}{\sin(\gamma/2)}\right),
 \qquad \ell=\pi-\tau .
\]
For sufficiently small $\eps$, we have
$\gamma_0<\gamma<\theta$, $0<t<\tau<t_0$ and
$\tau\asymp t\asymp\eps$. Use Lemma~\ref{tile} to form two models. In the first take
apex angle $\theta$ and equal sides of length $\pi-t$. In the second
take apex angle $\gamma$ and equal sides of length $\ell$. Both bases
have length $s$ by \eqref{base}. By \eqref{equal}, the first model
has circumradius $\pi/2-\eps$. The second satisfies
\[
 \cot R=\cos(\gamma/2)\tan(\tau/2)>
 \cos(\theta/2)\tan(t/2)=\tan\eps .
\]

Starting at a central vertex $o$, construct successive simple polygonal
cycles $C_1,C_2,\ldots$ surrounding $o$. Each cycle edge has length $s$.
The edges from $o$ to $C_1$ have length $\pi-t$ and all other edges
between consecutive cycles have length $\ell$. The first cycle has
seven vertices, each joined to $o$. Once $C_j$ has been constructed,
call the neighbors of $v\in C_j$ in the previous layer its parents,
with $o$ the unique parent of each vertex of $C_1$. Each vertex will
have either one or two parents. Write their number as $1+a_v$.

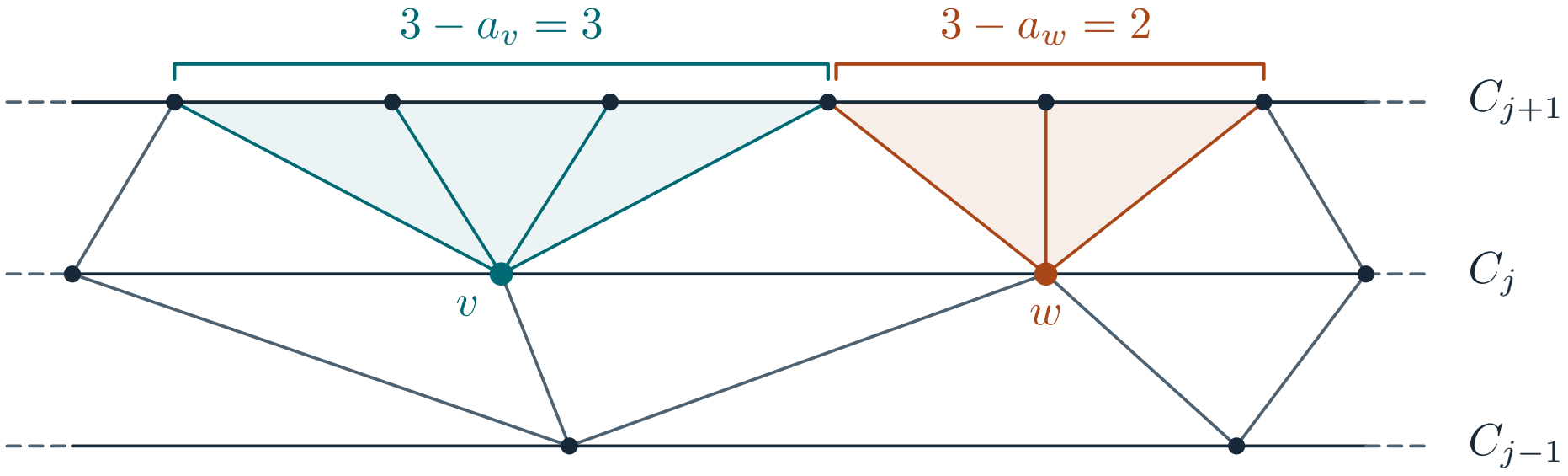
\begin{figure}[htbp]
\centering
\begin{tikzpicture}[x=1.07cm,y=1cm,line cap=round,line join=round,
 font=\small, every path/.style={line width=.7pt}]
\fill[Qone!8] (0,1.35)--(4.8,1.35)--(2.4,0)--cycle;
\fill[Qtwo!9] (4.8,1.35)--(8,1.35)--(6.4,0)--cycle;
\draw[Qrule] (-.75,0)--(0,1.35) (8.75,0)--(8,1.35)
 (-.75,0)--(2.9,-1.35)--(2.4,0)
 (2.9,-1.35)--(6.4,0)--(7.8,-1.35)--(8.75,0);
\foreach \x in {0,1.6,3.2,4.8} \draw[Qone] (2.4,0)--(\x,1.35);
\foreach \x in {4.8,6.4,8} \draw[Qtwo] (6.4,0)--(\x,1.35);
\foreach \y/\nm in {-1.35/{j-1},0/{j},1.35/{j+1}} {
 \draw[Qink] (-.75,\y)--(8.75,\y);
 \draw[densely dashed,Qrule] (-1.23,\y)--(-.75,\y) (8.75,\y)--(9.23,\y);
 \node[anchor=west,text=Qink] at (9.37,\y) {$C_{\nm}$};
}
\foreach \x in {0,1.6,3.2,4.8,6.4,8} \fill[Qink] (\x,1.35) circle (1.9pt);
\foreach \x in {-.75,8.75} \fill[Qink] (\x,0) circle (1.9pt);
\foreach \x in {2.9,7.8} \fill[Qink] (\x,-1.35) circle (1.9pt);
\fill[Qone] (2.4,0) circle (2.6pt);
\fill[Qtwo] (6.4,0) circle (2.6pt);
\node[text=Qone,below left=1pt] at (2.4,0) {$v$};
\node[text=Qtwo,below=3pt] at (6.4,0) {$w$};
\draw[Qone,thick] (0,1.53)--(0,1.65)--(4.8,1.65)--(4.8,1.53);
\draw[Qtwo,thick] (4.86,1.53)--(4.86,1.65)--(8,1.65)--(8,1.53);
\node[above,text=Qone] at (2.4,1.66) {$3-a_v=3$};
\node[above,text=Qtwo] at (6.4,1.66) {$3-a_w=2$};
\end{tikzpicture}
\caption{Two successive fans. The vertices $v$ and $w$ have one and two parents, respectively, so their fans use three and two edges on the outer cycle. Only the incidences are shown.}
\label{fig:fans}
\end{figure}

For each edge of $C_j$ add a new exterior vertex and join it to the two
endpoints. At each $v\in C_j$, join the new vertices corresponding to
the two incident cycle edges by a polygonal path of $3-a_v$ edges. Its
$2-a_v$ intermediate vertices are new and distinct for different paths.
Join all of them to $v$. Concatenating the paths in the cyclic order of
$C_j$ gives $C_{j+1}$. Each old edge and its new vertex bound a triangle.
Each polygonal path and its vertex $v$ form a fan of triangles. In this
way we obtain a triangulated closed annulus between $C_j$ and $C_{j+1}$.
Gluing the successive annuli to the initial disk gives a locally finite
triangulation of the plane. The new vertex over an old edge has two
parents, and each intermediate vertex has one, as in Figure~\ref{fig:fans}.

Let $n_j$ be the number of vertices on $C_j$ and put $n_0=0$.
For $j\ge2$ exactly $n_{j-1}$ vertices of $C_j$ have two parents.
Consequently,
\[
 n_1=7,\qquad n_{j+1}=\sum_{v\in C_j}(3-a_v)=3n_j-n_{j-1},
 \qquad n_2=21,\quad n_3=56,\quad n_4=147 .
\]
There are $n_j+n_{j+1}$ triangles in the annulus. Every cycle vertex
has degree $2+(1+a_v)+(4-a_v)=7$. Use the first model inside $C_1$ and
the second everywhere else, gluing by isometries along sides. The total
angle at $o$ is $7\theta=6\pi$. At any cycle vertex, the two incident
cycle edges each contribute two base angles. The remaining three angles
are apex angles.

For a triangle with apex angle $\xi$ and equal sides of length $\pi-h$,
the tangential components in the proof of Lemma~\ref{tile} give
\[
 \cot\beta=\frac{\cos h(\cos\xi-1)}{\sin\xi}=-\cos h\tan(\xi/2),
 \qquad \beta=\frac{\pi}{2}+\arctan(\cos h\tan(\xi/2))
\]
for either base angle $\beta$. Since $\arctan$ has derivative at most
one and $1-\cos h\le h^2/2$,
\[
 0\le\frac{\pi+\xi}{2}-\beta\le\frac{h^2}{2}\tan(\xi/2)
 \le\frac{\tau^2}{2}\tan(\theta/2).
\]
At each cycle vertex we therefore have
\[
 \Theta_v\ge 4\left(\frac{\pi+\gamma}{2}
            -\frac{\tau^2}{2}\tan(\theta/2)\right)+3\gamma
 =6\pi+5t-2\tau^2\tan(\theta/2)>6\pi
\]
for all sufficiently small $\eps$.

To verify that distances within a tile are preserved by the gluing, fix
a tile $T$ with base on $C_j$. We construct a $1$-Lipschitz map from
$S$ to $\Sph$ that is an isometry on $T$. On the sphere choose a short
arc $UV$ of length $s$. On this common base take two model triangles
with apices $P_-$ and $P_+$. The inner triangle, with apex $P_-$, is of
the first kind for $j=1$ and of the second kind for $j>1$. The outer
triangle, with apex $P_+$, is always of the second kind. Map the base
endpoints of $T$ to $U,V$, respectively, and all other vertices of
$C_j$ to $U$. Send all vertices strictly inside $C_j$ to $P_-$ and all
vertices strictly outside $C_j$ to $P_+$.

If the three vertex images of a tile are distinct, use the isometry
onto the corresponding model. If the images coincide, use the constant
map. In the remaining cases the base endpoints have a common image at
distance $d$ from the image of the apex, where $d$ is the length of
each equal side of this tile. Indeed the tile lies in one of the two
layers incident to $C_j$. This also covers a base mapped to $P_-$ or
$P_+$ and an apex mapped to $U$ or $V$. Let $r$ be the distance to the
apex in the tile. On the short arc from the image of the apex to the
image of the base, take the point at arclength $\min(r,d)$ from the
former. This map is $1$-Lipschitz. By the cap property preceding
\eqref{base}, $r\ge d$ on the base, so the base collapses to a point
and the two equal sides map isometrically to the same arc. On every
shared side the two maps agree, since both are constant or both follow
the short arc between the given images at unit speed. Comparison along
finite chains of segments now gives the claimed $1$-Lipschitz map. Its
restriction to $T$ rules out any shortening of distances in $T$.

For fixed $\eps$ there are only two models and the degrees are bounded.
For each closed tile, the union of all closed tiles sharing at least one
vertex with it is a compact neighborhood. Its boundary is disjoint from
the given tile, and their distance in the neighborhood is positive.
There are only finitely many isometry types of such neighborhoods with
a distinguished tile, since the number of tiles and hence the number
of gluing patterns are bounded. The distance thus has a uniform positive
lower bound. A path leaving the neighborhood first reaches its boundary,
so the tail of every Cauchy sequence lies in one such compact neighborhood.
This proves completeness.

Let $Q$ be the closed disk bounded by $C_1$. In each of its triangles
write $r$ for distance from $o$. The base lies in $r\ge\pi-t$, so
each radial segment in the sector stays inside the triangle until at
least $r=\pi-t$. The radial sectors therefore form a coordinate disk
$0\le r<\pi-t$ with $0\le\phi<6\pi$ and length element given by
$\dd s^2=\dd r^2+\sin^2 r\,\dd\phi^2$. Only the metric tensor on this
disk is used here. Taking the interior of $Q$ as our Jordan disk,
we obtain from \eqref{base}
\[
 A(Q)\ge6\pi\int_0^{\pi/2}\sin r\,\dd r=6\pi,\qquad
 L(Q)=7s\le14t .
\]
Since $t\asymp\eps$, this gives $I_3(\eps)\ge c/\eps$.

\begin{proposition}\label{low}
For every conformal homeomorphism $g:\D\to S$ onto the surface just
constructed, $\Lip(g)\ge c\eps^{-\sigma}$, where
\[
 \sigma=\frac13+5\sum_{j=1}^\infty\frac{1}{n_j+n_{j+1}}
 >\frac13+\frac5{28}+\frac5{77}+\frac5{203}>\frac35 .
\]
\end{proposition}

\begin{proof}
We first estimate the energy on $Q$ and on each annulus separately.
Let $E\subset Q$ be the closed cone disk $r\le\pi/2$, and put
$H=\log(\ell/(2\tau))$ and $H_0=\log(\pi/(2t))\ge H$. On $Q$ set
\[
 v_0(r)=\max\left\{0,\min\left\{1,\frac{\log((\pi-r)/t)}{H_0}\right\}\right\}.
\]
This function is one on $E$ and zero on $C_1$. Substituting $y=\pi-r$
gives
\[
 \en_Q(v_0)=\frac{7\theta}{H_0^2}\int_t^{\pi/2}\frac{\sin y}{y^2}\,\dd y
 \le\frac{7\theta}{H_0}\le\frac{7\theta}{H}.
\]

On the closed annulus $A_j$ between $C_j$ and $C_{j+1}$ we construct a
function equal to zero on the inner cycle and one on the outer cycle.
Define
\[
 F(x)=\frac1{2H}\int_0^x
 \frac{\mathbf1_{\{\tau<y<\ell-\tau\}}}{\min(y,\ell-y)}\,\dd y
 \qquad(0\le x\le\ell)
\]
and put $F(x)=1$ for $x\ge\ell$. Since
$2\int_\tau^{\ell/2}\dd y/y=2H$ and the integrand is symmetric,
we have $F(\ell-x)=1-F(x)$ for $0\le x\le\ell$. In each tile let $r$
denote distance from the apex. Put $v_j=F(r)$ if the apex lies on the
inner cycle and $v_j=1-F(r)$ if it lies on the outer cycle. On an edge
joining the cycles, write $x$ for arclength from its inner endpoint.
An incident tile gives $F(x)$ if its apex is the inner endpoint,
and $1-F(\ell-x)=F(x)$ otherwise. Thus the traces agree even when
the two incident tiles have the same apex. On each base, $r\ge\ell$, giving the required boundary values.

For a single tile $T$ we have
\[
\begin{aligned}
 \en_T(v_j)
 &\le\frac{\gamma}{4H^2}\left(
 \int_\tau^{\ell/2}\frac{\sin r}{r^2}\,\dd r+
 \int_{\ell/2}^{\ell-\tau}\frac{\sin r}{(\ell-r)^2}\,\dd r\right)\\
 &=\frac{\gamma}{4H^2}\int_\tau^{\ell/2}
          \frac{\sin y+\sin(\tau+y)}{y^2}\,\dd y
 \le\frac{\gamma}{4H^2}(2H+1).
\end{aligned}
\]
In the second integral we used $y=\ell-r$ and $\ell=\pi-\tau$.
The last step follows from $\sin y+\sin(\tau+y)\le2y+\tau$ and
$\int_\tau^{\ell/2}\tau\,\dd y/y^2\le1$.

Set
\[
 b_0=\frac1{7\theta},\qquad b_j=\frac{2}{\gamma(n_j+n_{j+1})}\quad(j\ge1),
 \qquad B_m=\sum_{j=0}^m b_j .
\]
Summing over the tiles gives $\en_Q(v_0)\le1/(Hb_0)$ and
$\en_{A_j}(v_j)\le(1+1/(2H))/(Hb_j)$. For $m\ge1$ define
\[
 u_m=
 \begin{cases}
 1-b_0(1-v_0)/B_m &\text{on } Q,\\
 1-(B_{j-1}+b_jv_j)/B_m &\text{on } A_j,\quad 1\le j\le m,\\
 0 &\text{outside } C_{m+1}.
 \end{cases}
\]
The values agree on each common cycle. Thus $u_m$ is continuous,
piecewise Lipschitz, compactly supported and equal to one on $E$.
The drop across the $j$th region is $b_j/B_m$, giving
\begin{equation}\label{resist}
 \en(u_m)\le \frac{1+1/(2H)}{H}\sum_{j=0}^m
        \frac{(b_j/B_m)^2}{b_j}=\frac{1+1/(2H)}{H B_m}.
\end{equation}

By Theorem~\ref{thm:BE} the surface admits such a conformal map $g$.
Precompose $g$ with an orientation-preserving hyperbolic isometry so that
$\psi=g^{-1}$ satisfies $\psi(o)=0$. This leaves $\Lip(g)$ unchanged. On the cone disk use the conformal coordinate
\[
 z=\tan(r/2)^{1/3}e^{i\phi/3},\qquad
 0\le\phi<6\pi,\qquad
 \dd s=\frac{6|z|^2}{1+|z|^6}|\dd z|.
\]
In this coordinate $E$ is the closed unit disk. Write $f$ for the
coordinate expression of $\psi$. It is univalent in a neighborhood of
the closed disk. By the Koebe quarter theorem \cite{Duren},
$B(0,|f'(0)|/4)\subset\psi(E)$. Since $\psi(E)$ is compact, this
inclusion also holds for the closed ball. Applying the radial energy lower bound
from the proof of Theorem~\ref{negative} to $u_m\circ g$ and using
\eqref{resist} gives
\[
 \frac{2\pi}{\log(4/|f'(0)|)}\le\frac{1+1/(2H)}{H B_m}.
\]
The recurrence and $n_0=0$ give $n_{j+1}\ge2n_j$ by induction. Hence
$\sum b_j$ converges, and the tail of the series for $\sigma$ after
term $j$ is at most $10/(n_{j+1}+n_{j+2})$. For instance, summing
through $j=18$ and using $n_{19}=273617183$, $n_{20}=716339085$
gives $0.61667653<\sigma<0.61667655$. Moreover,
\[
 2\pi\lim_{m\to\infty} B_m
 =\frac13+\frac{4\pi}{\gamma}\sum_{j=1}^\infty\frac1{n_j+n_{j+1}}
 \ge\sigma-Ct ,
\]
since $4\pi/\gamma_0=5$ and
$4\pi/\gamma_0-4\pi/\gamma=4\pi t/(\gamma_0\gamma)$.
For each $m$ the inequality involves the same derivative $f'(0)$.
Thus we can take the limit of the scalar bounds with $t$ fixed,
without taking a limit of the test functions. Since $tH=O(1)$ and
$H-H/(1+1/(2H))=H/(2H+1)<1/2$, we obtain
\[
 \log(4/|f'(0)|)\ge\frac{(\sigma-Ct)H}{1+1/(2H)}
 \ge\sigma H-C',\qquad
 |f'(0)|\le4e^{C'}(2\tau/\ell)^\sigma .
\]

The spherical length density vanishes at the cone point. We therefore
compare the two metrics at the regular point $z=1/2$. The Schwarz lemma
and the Koebe distortion theorem \cite{Duren} yield
\[
 |f(1/2)|\le1/2,\qquad
 |f'(1/2)|\le\frac{1+1/2}{(1-1/2)^3}|f'(0)|=12|f'(0)|.
\]
Consequently,
\[
 \Lip(g)\ge
 \frac{6(1/2)^2}{1+(1/2)^6}
 \frac{1-|f(1/2)|^2}{2|f'(1/2)|}
 \ge\frac{3}{65|f'(0)|}\ge c'\eps^{-\sigma}.
\]
\end{proof}

The disk bounded by the first cycle gives the matching lower bound in
\eqref{ison}. Proposition~\ref{low} and the upper bounds in Section~\ref{sec:unif} now complete
the proof of Theorem~\ref{rate}. In particular,
\[
 \log B_3(\eps)\asymp\log(1/\eps)\qquad(\eps\downarrow0).
\]
The sharp powers of $B_3(\eps)$ and $B(\eps)$ remain undetermined,
as does the question of whether their optimal exponents agree.

\subsection{Independence of Oh's regularity conditions in positive curvature}

Return to the parabolic surface in Theorem~\ref{negative} with
$(p,k,\theta)=(18,9,\pi/3)$. Oh \cite[Theorem~1.5 and the discussion after Example~1.6]{Oh}
partitions the tiles into clusters with connected interiors. For curvature bounded above by one,
his hypotheses require constants $\eta>0$ and $M\in\mathbb N$ such that each cluster has
at most $M$ tiles (M1) and angular curvature sum at most $-\eta\pi$ (M2),
each angle is at least $\eta$ (R1), and every tile has perimeter at most $2\pi-\eta$ (R2).
He asked whether either of the last two conditions could be omitted.

\begin{remark}
In the original triangulation all angles are at least $\pi/3$.
By \cite[(1.4)]{Oh}, the angular curvature of each tile satisfies
\[
 K(T)=2\pi\sum_{v\in V(T)}\frac{\angle_v T}{\Theta_v}-\pi
 \le\frac{\pi+|T|}{3}-\pi\le-\frac{4\pi}{9}.
\]
Taking each tile as a separate cluster gives (M1), (M2) and (R1)
with cluster size bound one and common parameter $1/3$.
The link of a spherical cone point is a circle of length at least
$2\pi$, so the local curvature is bounded above by one by the link
criterion \cite{BH}. Each closed tile is isometrically embedded and
convex in its spherical model. Any three points $x,y,z$ in the model
have perimeter less than $2\pi$. Indeed,
$d(y,z)\le d(y,-x)+d(-x,z)=2\pi-d(x,y)-d(x,z)$,
and equality would place $-x$ on the short arc $yz$ in the same open
hemisphere as $x$. Thus all geodesic subtriangles have perimeter
less than $2\pi$ and zero spherical comparison excess, as required in
\cite[Definitions~2.2 and 2.3, Remark~4.17]{Oh}.
However, the perimeter of a tile based on an edge of $C_{2j-1}$ is
$2(\pi-\tau_j)+s(\tau_j)\to2\pi$. Thus (R2) fails, and the other three
conditions alone do not imply hyperbolic type.
\end{remark}

\begin{proposition}[Clusters of at most two triangles]\label{prop:oh-two}
The same complete parabolic surface admits a spherical triangulation
satisfying \textup{(M1)}, \textup{(M2)} and \textup{(R2)} of
\cite[Theorem~1.5]{Oh} with $M=2$ and common parameter $1/10$.
The infimum of the angles of the new triangles is zero.
\end{proposition}

\begin{proof}
Keep $(p,k,\theta)=(18,9,\pi/3)$.
In each original triangle $T=PV_vV_w$, label the endpoints of the base by their two colors.
On $PV_v$ and $PV_w$ take points $X$ and $Y$, respectively, at distance $\pi/4$ from $P$.
Draw the shorter arcs $XY$ and $XV_w$. In central projection to
the chord plane these are the segment cutting off the apex and a
diagonal of the remaining convex quadrilateral. Each shared
meridional side has the same center endpoint $P$ in both incident
tiles, and a shared base is left intact. Thus the subdivisions match
and give a locally finite triangulation of the same surface.
Each new tile is a convex spherical triangle isometrically embedded in its original tile
and hence in the surface. Take $PXY$ as one cluster and $XYV_w$ and $XV_vV_w$ together
as a second cluster. The latter two share the side $XV_w$, so their union has connected interior. See Figure~\ref{fig:ohcut}.

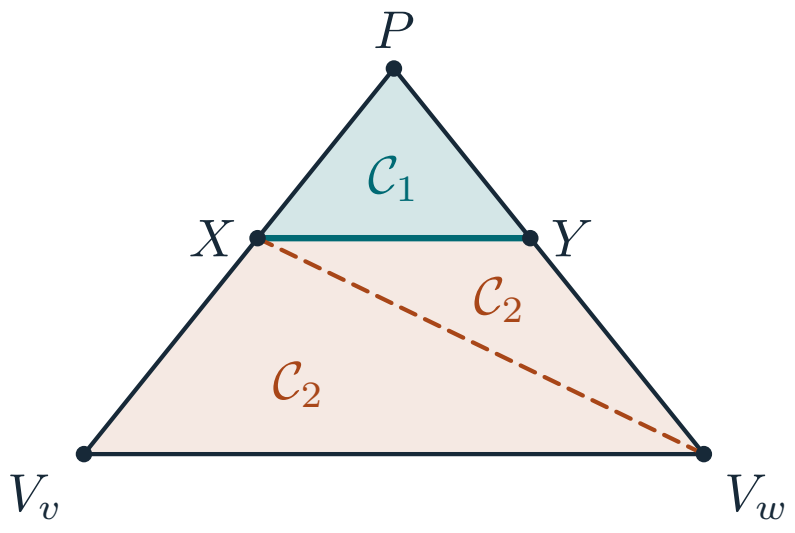
\begin{figure}[htbp]
\centering
\begin{tikzpicture}[x=1cm,y=1cm,font=\small,line cap=round,line join=round]
\coordinate (p) at (0,2.55);
\coordinate (a) at (-2.05,0);
\coordinate (b) at (2.05,0);
\coordinate (x) at ($(p)!.44!(a)$);
\coordinate (y) at ($(p)!.44!(b)$);
\fill[Qone!17] (p)--(x)--(y)--cycle;
\fill[Qtwo!12] (x)--(a)--(b)--(y)--cycle;
\draw[Qink,thick] (p)--(a)--(b)--cycle;
\draw[Qone,very thick] (x)--(y);
\draw[Qtwo,thick,densely dashed] (x)--(b);
\node[Qone] at (0,1.82) {$\mathcal C_1$};
\node[Qtwo] at (0.70,1.02) {$\mathcal C_2$};
\node[Qtwo] at (-0.63,.46) {$\mathcal C_2$};
\foreach \p/\dir/\txt in {p/above/P,x/left/X,y/right/Y,a/below left/V_v,b/below right/V_w}
 {\fill[Qink] (\p) circle(1.55pt) node[\dir] {$\txt$};}
\end{tikzpicture}
\caption{Schematic subdivision of a tile. The edge $XY$ separates the two clusters. The dashed edge $XV_w$ is internal to the second cluster.}
\label{fig:ohcut}
\end{figure}

The spherical law of cosines gives $\cos d(X,Y)=(1+\cos\theta)/2$, so $d(X,Y)\le\pi/3$.
Also $d(X,V_v),d(Y,V_w)\le3\pi/4$ and $d(V_v,V_w)\le t_v+t_w\le1/5$.
Consequently $d(X,V_w)\le3\pi/4+1/5$. The perimeter of $PXY$ is at most $5\pi/6$,
and those of the other two triangles are at most
\[
 3\pi/2+\pi/3+1/5\quad\text{and}\quad 3\pi/2+2/5,
\]
respectively. Both bounds are less than $2\pi-1/10$, proving \textup{(R2)}.

The new vertices $X,Y$ are regular. At each, the angles within $T$ sum to $\pi$.
The angles at the old vertices are additive under subdivision.
Thus the two new vertices contribute $2\pi$ to the sum of the normalized angles,
which cancels the two additional terms $-\pi$ in the angular curvatures. Hence
\[
 K(PXY)+K(XYV_w)+K(XV_vV_w)=K(T).
\]
Since $\Theta_P=6\pi$, the spherical excess formula gives
$K(PXY)=|PXY|-2\theta/3$.
The triangle $PXY$ lies in a sector of angle $\theta$ and radius $\pi/4$ about $P$,
by convexity of the spherical cap. Therefore
\[
 -\frac{2\pi}{9}<K(PXY)
 \le \theta(1-\cos(\pi/4))-2\theta/3<-\frac{\pi}{10}.
\]
Since $K(T)\le-4\pi/9$, the second cluster has angular curvature less than $-2\pi/9$.
This proves \textup{(M2)}. On an edge of $C_{2j-1}$ the base length $s(\tau_j)$ tends to zero,
whereas $d(X,V_v)$ and $d(X,V_w)$ both tend to $3\pi/4$.
By the spherical law of cosines the angle at $X$ in $XV_vV_w$ tends to zero.
The metric and conformal structure are unchanged, so the surface remains parabolic.
\end{proof}

It follows that (R1) cannot be omitted for $M\ge2$. For $M=1$
we prove the opposite conclusion within the class of spherical
cone surfaces considered here. Negative angular curvature on each
tile limits the number of vertices that can remain far from the
boundary of a disk.

\begin{proposition}[Angular curvature of individual tiles]\label{prop:oh-single}
Let $S$ be a spherical cone surface as in Section~\ref{sec:intro}, with $\Theta_v\ge2\pi$.
Suppose that for some $0<\eta<1$ every triangle $T$ satisfies
\begin{equation}\label{eq:oh-single}
 K(T):=2\pi\sum_{v\in V(T)}\frac{\angle_v T}{\Theta_v}-\pi
 \le-\eta\pi,\qquad \len(\partial T)\le 2\pi-\eta .
\end{equation}
Then there is a constant $C$ depending only on $\eta$ such that every disk satisfies
\[
 A\le C L,\qquad L^2\ge4\pi A-A^2 .
\]
Moreover, there is a conformal homeomorphism $g:\D\to S$ whose Lipschitz constant is bounded in terms of $\eta$ alone.
\end{proposition}

\begin{proof}
Let $U$ be a finite union of transverse polygonal disks with pairwise disjoint closures. Put
\[
 N_U(h)=\#\{v\in V(\mathcal T)\cap U:d_S(v,\partial U)>h\}.
\]
We first show that for $0<h\le1$,
\begin{align}
 A(U)&\le C_0\bigl(N_U(0)+L(U)\bigr),\label{eq:oh-mass}\\
 N_U(h)&\le(1-\eta)N_U(0)+C_0 L(U)/h .\label{eq:oh-deep}
\end{align}
All constants in the proof depend only on $\eta$.
For a point in one component the distance to $\partial U$ equals the distance to the boundary
of that component, since any path to another component must first cross this boundary.
By summing over the components we may assume that $U$ is connected.

Cut $U$ along the tile edges and form the dual graph of the pieces as in the proof of Lemma~\ref{charge}.
This time we place marks on $\partial U$ at equal intervals of arclength.
For $\xi=1/100$, use $\lceil 2L(U)/\xi\rceil$ marks if $L(U)\ge\xi$ and no marks otherwise,
avoiding the crossings and corners. The number $M$ of marks is at most $3L(U)/\xi$.
Repeatedly delete unmarked pieces of degree one until none remain.
Every segment incident to an interior vertex lies on the cycle of pieces around that vertex and therefore survives.
As in the proof of Lemma~\ref{charge}, each deleted tree is attached to the remaining graph by a chord
and occupies a disk bounded by this chord and an unmarked outer arc $\gamma$.
The interiors of these arcs are pairwise disjoint.

Write $s=\len(\gamma)\le\xi$. Develop the pieces of the tree onto the sphere,
preserving orientation and matching adjacent pieces along each common chord.
Each chord is a shorter great-circle arc of length less than $\pi$,
so its length is at most that of the outer arc it cuts off away from the root.
In particular, the root chord has length at most $s$.
For any piece the arcs on $\gamma$ and the outer arcs of its children have disjoint interiors.
Thus the total length of its own outer arcs and the chords to its children is at most $s$.
Including the parent chord gives perimeter at most $2s$.
Each piece has a boundary point on $\gamma$, so its boundary lies in the closed spherical cap
of radius $s$ centered at this point. The piece itself lies in the same cap,
since otherwise it would contain the entire exterior of the cap and have area greater than $2\pi$.
All pieces therefore develop into the cap of radius $2s$ about one endpoint of $\gamma$.
Taking this endpoint as pole in \eqref{eq:form} gives a primitive of norm at most $\tan s$.
Apply Stokes' theorem to the individual pieces. The integrals over the interior chords cancel,
so the tree has area at most $2s\tan s\le4s^2$, even if the developed images overlap.
The total area of the deleted trees is at most $4\xi L(U)$.

If the remaining graph consists of a single node, there are no interior vertices.
In the presence of marks the remaining piece has area at most $2\pi\le 2\pi L(U)/\xi$.
Otherwise, $L(U)<\xi$ and the entire dual graph is a tree.
Rooting it at the remaining piece and using all of $\partial U$ in place of $\gamma$,
the same development gives $A(U)\le4L(U)^2$.
We may thus assume that the remaining graph contains an edge.

For each remaining piece $P$, let $l_P$ be the length of its boundary apart from the retained segments.
Replacing the chord of each deleted tree by its outer arc gives $\sum_P l_P\le L(U)$.
By \eqref{degree} at most $2N_U(0)-2+M$ pieces have degree at least three, and all leaves are marked.
The diameter of each original triangle is at most $\pi-\eta/2$.
Indeed, the triangle lies in an open hemisphere, so both endpoints of a diameter lie on its boundary,
as otherwise we could extend the shorter arc joining them.
The diameter is thus at most half the perimeter.
For a piece of degree two, use polar coordinates about the common vertex of the sides containing the two retained segments,
choosing either endpoint if they lie on the same side.
The form in \eqref{eq:form} vanishes along both segments and has norm at most $\cot(\eta/4)$.
Stokes' theorem gives $|P|\le\cot(\eta/4)l_P$.
Each other piece has area at most $2\pi$. Summation gives \eqref{eq:oh-mass}.

At each vertex $v$ counted by $N_U(h)$, distribute $2\pi$ among the incident pieces in proportion to their angles,
assigning $2\pi\angle_v T/\Theta_v$ to the piece in $T$.
At each interior vertex the boundary of $U$ misses a whole neighborhood,
so in any incident tile exactly one piece contains the corner and its
entire angle. The corners charged to a given piece are a subset of the
three corners of its tile. By \eqref{eq:oh-single} it therefore receives
at most $(1-\eta)\pi$ in total. We use this bound on pieces of degree
at least three.
A piece of degree two contains at most one interior vertex, since two such vertices would each require
two incident retained segments and could share at most one.
If it contains a vertex $v$ counted by $N_U(h)$, its retained segments start at $v$ and end at
$y,z\in\partial U$. Write $a,b$ for their lengths and $\theta$ for the angle of the original tile at $v$.
Since $h\le a,b\le\pi-\eta/2$ and $\sin u/u$ decreases on $(0,\pi)$,
we have $\sin a,\sin b\ge c_\eta h$ with $c_\eta=\sin(\eta/2)/(\pi-\eta/2)$.
The distance $d$ between $y$ and $z$ in the original tile is at most $l_P$,
as the rest of the boundary of the piece joins them. By the spherical law of cosines,
\[
 2\sin a\sin b\sin^2(\theta/2)
 =\cos(a-b)-\cos d\le 1-\cos d\le l_P^2/2 .
\]
Hence $2\pi\theta/\Theta_v\le\theta\le\pi\sin(\theta/2)\le\pi l_P/(2c_\eta h)$.
No leaf contains an interior vertex, so
\[
 2\pi N_U(h)\le(1-\eta)\pi\bigl(2N_U(0)-2+M\bigr)+C L(U)/h .
\]
The term containing $M$ is $O(L(U)/h)$ since $h\le1$. Dividing
by $2\pi$ proves \eqref{eq:oh-deep}. By Lemma~\ref{lem:parallel-approx} both estimates extend to finite unions of disks
with pairwise disjoint closures and rectifiable boundaries avoiding the original vertices.
Indeed, for the approximating unions $U_j$, local finiteness and the inclusions in that proof give
$N_{U_j}(0)=N_U(0)$ for large $j$. Hausdorff convergence of the boundaries yields
$N_U(h)\le\liminf_j N_{U_j}(h)$. Now use convergence of the areas and $\limsup_j L(U_j)\le L(U)$.

We now obtain estimates at different depths in a fixed transverse
polygonal disk $D$. Write $A=A(D)$, $L=L(D)$, $r=r(D)$ and
$N(t)=N_D(t)$ in the original metric. Use the Euclidean polyhedral
disks $D_n$ and the notation $\Lambda_n,\rho_n,U_t,A_n,L_n,r_n$
from the proof of Proposition~\ref{prop:parallel}. We use only the
comparison and first variation steps of that proof. In particular, we
do not assume \eqref{eq:curv-bound} for $D$ or for its inner sets.

In fact, \eqref{eq:parallel-error} and \eqref{eq:parallel-fiala} with $k=1$ give
on every regular interval
\[
 L_n'\le-2\pi+\omega_n(U_t)
 \le-2\pi-\nu(U_t)+A(U_{t-h_n})\le A .
\]
Here $U_{t-h_n}=D_n$ if $t<h_n$, and $\nu\ge0$.
Thus $L_n(t)-At$ is nonincreasing on each regular interval and has
only downward jumps at the intervening exceptional values.
As $L_n(0+)=L$, we obtain
\begin{equation}\label{eq:oh-inner}
 L_n(t)\le L+At,\qquad A_n(t)\ge A_n(0)-Lt-At^2/2 .
\end{equation}
The first estimate is for regular $t$. For the second, use $A_n'=-L_n$
and continuity of $A_n$ across the finitely many exceptional values to
integrate up to any $t\in[0,r_n]$. In particular, taking $t=r_n$ and
using $A_n(r_n)=0$, $A_n(0)\to A$ and $r_n\to r$ gives
$A\le Lr+Ar^2/2$.

Identify $D$ and $D_n$ by the comparison homeomorphism and set
\[
 N_n(t)=\#\{v\in V(\mathcal T)\cap D:\rho_n(v)>t\}.
\]
Only the original vertices are counted. At regular $0<t<r_n$ the
pullback of $U_t$ is a finite union of Jordan disks with disjoint
closures and rectifiable boundaries avoiding the original vertices,
since we include the distances of all interior mesh vertices among the
exceptional values. Thus $N_{U_t}(0)=N_n(t)$.
For $t<s\le1$ and $\rho_n(v)>s$, truncate any path from $v$ to
$\partial U_t$ at its first contact with that boundary. The initial
segment lies in $\overline D$ and its endpoint has $\rho_n=t$.
Since $\rho_n$ is $1$-Lipschitz in $d_n$, length comparison gives
\[
 d_S(v,\partial U_t)\ge (\rho_n(v)-t)/\Lambda_n>(s-t)/\Lambda_n .
\]
Apply \eqref{eq:oh-mass} and \eqref{eq:oh-deep} in the original metric
with $h=(s-t)/\Lambda_n$. By \eqref{eq:oh-inner},
$A_n(t)\le\Lambda_n^2 A(U_t)$ and $L(U_t)\le\Lambda_n L_n(t)$, we have
\[
\begin{aligned}
 A_n(0)-Lt-At^2/2
 &\le C_0\Lambda_n^2\bigl(N_n(t)+\Lambda_n(L+At)\bigr),\\
 N_n(s)&\le(1-\eta)N_n(t)+C_0\Lambda_n^2\frac{L+At}{s-t}.
\end{aligned}
\]

To take the limit, omit from $(0,\min\{1,r\})$ the countable union of
the exceptional sets for all $n$ and the finitely many original vertex
distances to $\partial D$. Every remaining $t$ is regular for all
sufficiently large $n$. For each original vertex, truncation at first
boundary contact gives
\[
 \Lambda_n^{-1}d_S(v,\partial D)\le\rho_n(v)\le\Lambda_n d_S(v,\partial D).
\]
Thus $N_n(t)=N(t)$ eventually, whereas $N(s)\le\liminf_n N_n(s)$
for every $s>t$, including a vertex distance. Letting $n\to\infty$
and taking $C_1=\max\{1,C_0\}$, we get
\begin{align}
 A-Lt-At^2/2&\le C_1\bigl(N(t)+L+At\bigr),\label{eq:oh-ml}\\
 N(s)&\le(1-\eta)N(t)+C_1\frac{L+At}{s-t}.
 \label{eq:oh-nl}
\end{align}
For arbitrary $0<t<\min\{1,r\}$ and $t<s\le1$, keep $s$ fixed and
approach $t$ from above through the remaining values below $s$.
The strict inequality in the definition of $N$ and finiteness of
the vertex set in $D$ give right continuity, proving both estimates
on this full range.

Set $x=L/A$. We may assume $x\le1$. Then $1\le xr+r^2/2$ gives
$r>1/2$. Choose $t_0\in(0,1/2)$ so that
$t_0+t_0^2/2+2C_1t_0\le1/2$. If $x>t_0$, then $A<L/t_0$.
Otherwise, for $x\le t\le t_0$, \eqref{eq:oh-ml} gives
\[
 C_1N(t)\ge A\bigl(1-xt-t^2/2-C_1(x+t)\bigr)\ge A/2,
 \qquad N(t)\ge c_0 A,\quad c_0=1/(2C_1).
\]

For an upper bound on the same interval, choose $\lambda>1$ with $\lambda(1-\eta)<1$.
Applying \eqref{eq:oh-nl} successively to the pairs $(t/\lambda,t)$, $(t/\lambda^2,t/\lambda)$ and so on gives
\[
 N(t)\le(1-\eta)^j N(t/\lambda^j)
 +\frac{C_1}{\lambda-1}
 \sum_{i=0}^{j-1}(1-\eta)^i\left(A+\lambda^{i+1}\frac L t\right).
\]
All the depths in the iteration are positive. For the fixed
disk $D$, $N(t/\lambda^j)\le N(0)<\infty$, so the first term tends
to zero even though $N(0)$ need not be uniformly bounded.
Let $j\to\infty$ and sum both geometric series. For $x\le t\le t_0$, we have $L/t\le A$, so
\[
 N(t)\le \frac{C_1}{\lambda-1}
 \left(\frac1\eta+\frac{\lambda}{1-\lambda(1-\eta)}\right) A=:C_2 A .
\]

Now choose $H>1$ so large that $2C_1/(H-1)\le\eta c_0/2$.
For $x\le t\le t_0/H$, we have $L\le At$ and \eqref{eq:oh-nl} gives
\[
 N(Ht)\le(1-\eta)N(t)+\frac{2C_1 A}{H-1}
 \le(1-\eta/2)N(t).
\]
Choose an integer $J$ with $(1-\eta/2)^JC_2<c_0$.
If $H^Jx\le t_0$, then
\[
 c_0 A\le N(H^Jx)\le(1-\eta/2)^J N(x)<c_0 A ,
\]
a contradiction. Thus $A\le(H^J/t_0)L$.

Lemma~\ref{lem:parallel-approx} extends the linear isoperimetric inequality to all disks.
The proof of \eqref{eq:quad} and its integration used only the spherical triangulation and $\nu\ge0$,
so $L^2\ge4\pi A-A^2$ still holds.
For $A\le CL$ and $A\ge\pi$ we have $L\ge A/(2C)+\pi/(2C)$.
Increasing $C$ to at least $2$ if needed, this gives \eqref{eq:parallel-large} with
$\alpha=1/(2C)$, $\beta=2C$ and $\delta=2\pi$.
Proposition~\ref{prop:unif} gives the asserted uniformization.
\end{proof}

\Needspace{12\baselineskip}

\begingroup
\linespread{1}\fontsize{9.5}{11}\selectfont

\endgroup

\end{document}